\documentclass[11pt, reqno, twoside, letterpaper]{amsart}

\usepackage[
 letterpaper, twoside,
 inner=1.35in, outer=1.40in,
 top=1.25in,  bottom=1.25in,
 headsep=16pt, footskip=30pt,
]{geometry}
\usepackage{amsmath}

\PassOptionsToPackage{warnings-off={mathtools-colon,mathtools-overbracket}}{unicode-math}
\usepackage{libertinus}
\usepackage{microtype}

\makeatletter
\g@addto@macro\normalsize{%
 \setlength\abovedisplayskip{13pt plus 3pt minus 4pt}%
 \setlength\belowdisplayskip{13pt plus 3pt minus 4pt}%
 \setlength\abovedisplayshortskip{0pt plus 3pt}%
 \setlength\belowdisplayshortskip{9pt plus 3.5pt minus 3pt}%
}
\makeatother

\usepackage{xcolor}
\usepackage{enumitem}
\usepackage{etoolbox}
\usepackage{csquotes}    %

\usepackage{cite}

\usepackage{pdflscape}
\usepackage{array}
\usepackage{booktabs}
\usepackage{ragged2e}
\usepackage{tabularx}
\usepackage{graphicx}
\usepackage{eso-pic}
\usepackage{caption}
\newcolumntype{L}[1]{>{\RaggedRight\arraybackslash}p{#1}}
\newcolumntype{C}[1]{>{\Centering\arraybackslash}p{#1}}
\newcolumntype{Z}{>{\RaggedRight\arraybackslash}X}

\usepackage{fancyhdr}
\fancypagestyle{landscapetable}{%
  \fancyhf{}
  \fancyfoot[C]{\thepage}
  
}

\numberwithin{equation}{section}

\theoremstyle{plain}
\newtheorem{X}{X}[section]
\newtheorem{theorem}[X]{Theorem}
\newtheorem{lemma}[X]{Lemma}
\newtheorem{corollary}[X]{Corollary}
\newtheorem{proposition}[X]{Proposition}
\newtheorem*{theorem*}{Theorem}
\newtheorem{conjecture}[X]{Conjecture}
\newtheorem*{conjecture*}{Conjecture}

\newtheorem*{hypothesis*}{Hypothesis}

\theoremstyle{definition}
\newtheorem{definition}[X]{Definition}
\newtheorem{example}[X]{Example}

\theoremstyle{remark}
\newtheorem{remark}[X]{Remark}
\newtheorem*{remark*}{Remark}

\makeatletter
\pretocmd{\@thm}{%
  \setlength{\parindent}{\z@}%
  \setlength{\parskip}{4pt plus 1pt}%
}{}{\PackageWarning{preamble}{Could not patch \string\@thm}}
\renewcommand{\paragraph}{\@startsection{paragraph}{4}{\z@}%
  {\baselineskip}{-\fontdimen2\font}{\normalfont\itshape}}
\makeatother

\usepackage{footnotehyper}   %

\makeatletter
\newbox\Kept@box
\newdimen\Kept@room
\def\Kept@where{}
\newcommand{\KeepTogether}[1]{%
  \AddToHook{env/#1/before}{\par\Kept@measure\savenotes\setbox\Kept@box\vbox\bgroup}%
  \AddToHook{env/#1/after}{\egroup\Kept@place{#1}\spewnotes}%
}
\def\Kept@measure{%
  \ifinner\else
    \addpenalty\@beginparpenalty
    \ifdim\pagegoal=\maxdimen
      \global\Kept@room=\maxdimen
    \else
      \global\Kept@room=\dimexpr\pagegoal-\pagetotal-\pagedepth\relax
    \fi
    \xdef\Kept@where{%
      \ifx\CurrentFile\@empty\jobname.tex\else
        \ifx\CurrentFilePath\@empty\else\CurrentFilePath/\fi\CurrentFile
      \fi\space
      \the\inputlineno\space\the\c@page}%
  \fi}
\def\Kept@place#1{%
  \ifinner
    \box\Kept@box
  \else
    \edef\Kept@note{\write-1{postdoc kept: #1 \Kept@where\space
      \the\dimexpr\ht\Kept@box+\dp\Kept@box\relax\space\the\Kept@room\space
      \the\textheight\space\the\baselineskip\space\noexpand\the\noexpand\c@page}}%
    \box\Kept@box
    \Kept@note
  \fi}
\makeatother
\KeepTogether{theorem}
\KeepTogether{theorem*}
\KeepTogether{lemma}
\KeepTogether{corollary}
\KeepTogether{proposition}
\KeepTogether{definition}
\KeepTogether{conjecture}
\KeepTogether{conjecture*}
\KeepTogether{hypothesis}
\KeepTogether{hypothesis*}

\makeatletter
\let\@aideclaration\@empty
\newcommand{\aideclaration}[1]{\gdef\@aideclaration{#1}}
\apptocmd{\@adminfootnotes}{%
  \ifx\@empty\@aideclaration\else\@footnotetext{\@aideclaration}\fi
}{}{\PackageWarning{preamble}{Could not patch \protect\@adminfootnotes}}
\makeatother

\allowdisplaybreaks[1]

\renewcommand{\le}{\leqslant}
\renewcommand{\ge}{\geqslant}

\newcommand{\proofstep}[1]{%
 \par\medskip
 \noindent\emph{#1.}%
}

\makeatletter
\apptocmd{\thebibliography}{%
 \raggedright
 \@rightskip=\z@ \@plus 3em
 \rightskip=\@rightskip
 \parfillskip=\z@ \@plus 1fil
 \frenchspacing
}{}{\PackageWarning{preamble}{Could not patch thebibliography}}
\makeatother

\makeatletter
\patchcmd{\@tocline}
 {\hfil}
 {\leaders\hbox{$\m@th\mkern 4.5mu\hbox{.}\mkern 4.5mu$}\hfill}
 {}{\PackageWarning{preamble}{Could not patch \string\@tocline}}
\makeatother

\usepackage{hyperref}
\hypersetup{
 unicode=true,
 pdfstartview={FitH},
 pdfmenubar=false,
 pdffitwindow=false,
 pdfnewwindow=true,
 bookmarksnumbered=true,
 linktoc=all,
 colorlinks=true,
 linkcolor={black},
 citecolor={black},
 filecolor={black},
 urlcolor={black},
}
\newcommand{\DOI}[1]{\href{https://doi.org/#1}{doi:#1}}
\newcommand{\ARXIVabs}[1]{\href{https://arxiv.org/abs/#1}{arXiv:#1}}
\newcommand{\ARXIVdoi}[1]{\href{https://doi.org/10.48550/arXiv.#1}{arXiv:#1}}
\ExplSyntaxOn
\cs_new_protected:Npn \postdoc_arxiv:n #1
  { \regex_match:nnTF { v[0-9]+\Z } {#1} { \ARXIVabs {#1} } { \ARXIVdoi {#1} } }
\cs_new_eq:NN \ARXIVlink \postdoc_arxiv:n
\ExplSyntaxOff

\title[Tuples of sums of two squares]{On the $k$-tuples conjecture for sums of two squares}
\author[T. Freiberg]{Tristan Freiberg}
\hypersetup{pdftitle={On the k-tuples conjecture for sums of two squares}, pdfauthor={Tristan Freiberg}}
\aideclaration{The use of AI in this paper is described in Appendix~\ref{app-ai-declaration}.}
\date{\today}

\begin{document}

\begin{abstract}
We study the $k$-tuples conjecture for sums of two squares: if a finite set $\mathcal{H}$ of $k$ integers is admissible, meaning that no congruence prevents it, then for infinitely many integers $n$ every $n + h$ with $h \in \mathcal{H}$ is a sum of two squares. We show that admissibility is decided by a finite computation at the prime $2$ and at the primes $p \equiv 3 \bmod 4$ with $p \le k/2$, and that the conjecture for all admissible sets follows from a single such $n$ for each. We also give an elementary proof, with a lower bound of order $x^{1/2 - \epsilon}$, of Hooley's theorem that the conjecture holds for $k \le 3$. We then state the quantitative conjecture of Freiberg, Kurlberg and Rosenzweig with a main term given by the singular series times the integral of the $k$-th power of a density $\rho$. We obtain $\rho$ from an integral formula for the number of sums of two squares at most $x$, and $\rho$ corrects an approximation of Ramanujan. Under the Riemann hypothesis for the Dedekind zeta function of $\mathbb{Q}(i)$, the integral of $\rho$ counts the sums of two squares up to $x$ with an error of order at most $x^{1/2 + \epsilon}$, and we conjecture that it falls short by a positive term of order $\sqrt{x}/(\log x)^{3/4}$, which comes from the squares of the primes $p \equiv 3 \bmod 4$: unlike $\pi(x) - \operatorname{li}(x)$, the error should keep one sign. A refinement, with a singular series that accounts for the valuations of the integers $n + h$, gives a main term that should be accurate to within a factor $1 + O_{\mathcal{H}, N}((\log x)^{-N})$ for every $N$. Exact counts up to $10^{12}$ support the singular series, and for pairs their deviations from it decay at the rates the refinement predicts; the counts also bear out the conjectured sign and size of the error.
\end{abstract}

\maketitle

\clearpage
\tableofcontents
\clearpage

\section{Introduction}
\label{sec-introduction}

Let $\mathbb{B}$ be the set of integers of the form $u^{2} + v^{2}$ with $u, v \in \mathbb{Z}$. Given a finite set $\mathcal{H}$ of $k$ integers, we ask whether $n + \mathcal{H} \subset \mathbb{B}$ for infinitely many integers $n$, that is, whether infinitely often every $n + h$ with $h \in \mathcal{H}$ is a sum of two squares. A congruence can prevent it. No integer congruent to $3$ modulo $4$ is a sum of two squares, and one of any four consecutive integers is congruent to $3$ modulo $4$, so $n + \{0, 1, 2, 3\} \subset \mathbb{B}$ for no $n$. We call $\mathcal{H}$ \emph{admissible} if no congruence intervenes in this way: for every integer $q \ge 1$ there is an integer $n$ such that each $n + h$ with $h \in \mathcal{H}$ is congruent modulo $q$ to a sum of two squares. Admissibility is necessary, and we conjecture that it is sufficient.

\begin{conjecture*}
If $\mathcal{H}$ is admissible, then $n + \mathcal{H} \subset \mathbb{B}$ for infinitely many integers $n$.
\end{conjecture*}

This is Conjecture~\ref{conj-qualitative}, stated again in Section~\ref{sec-the-qualitative-conjecture}. Deciding admissibility is a finite computation: in Section~\ref{sec-admissibility} we reduce it to the prime $2$ and the primes $p \equiv 3 \bmod 4$ with $p \le k/2$, and give conditions equivalent to it at each prime. In particular every set of at most three integers is admissible. The conjecture follows from the quantitative conjecture of Freiberg, Kurlberg and Rosenzweig~\cite[Conjecture~1.1]{FKR2017}, an asymptotic formula, with a singular series, for the number of $n \le x$ with $n + \mathcal{H} \subset \mathbb{B}$. We state that conjecture in Section~\ref{sec-the-quantitative-conjecture}, with a main term given by an integral, and refine it in Section~\ref{sec-the-refined-conjecture}.

For $k \le 3$ the conjecture is a theorem of Hooley~\cite{HOO1973b}, who answered a question of Littlewood about sets of three integers; in Section~\ref{sec-the-qualitative-conjecture} we give an elementary proof, with a lower bound for the number of $n$. For pairs much more is known. After lower bounds of Indlekofer and Schwarz~\cite{IS1972,SCH1972}, the sieve showed that the number of $n \le x$ with $n, n + 1 \in \mathbb{B}$ has the order of magnitude $x/\log x$~\cite{RIE1965,HOO1974,IND1974}.

Some cases of the conjecture are easy, which sets it apart from the prime $k$-tuples conjecture, which is not known for any given admissible set of two or more integers (admissible in its own sense: for every prime $p$, the set misses some residue class modulo $p$). If every element of $\mathcal{H}$ is a square, then $n + \mathcal{H} \subset \mathbb{B}$ for every square $n$. If $n - 1$, $n$ and $n + 1$ are sums of two squares, then so are $n^{2} - 1 = (n - 1)(n + 1)$, $n^{2}$ and $n^{2} + 1$; starting from $8$, $9$ and $10$ and repeating, this gives infinitely many triples of consecutive sums of two squares~\cite{CD1987}. Yet the conjecture in general seems deep. For $k \ge 4$ it is known only for special sets, and for $k \ge 2$ a lower bound of the conjectured order for the number of $n \le x$ has been proved only for the pair $\{0, 1\}$ and the pairs that follow from it: the pairs $\{t, t + d\}$ with $d \ge 1$ in $\mathbb{B}$, since $dn$ and $dn + d$ are sums of two squares whenever $n$ and $n + 1$ are.

We consider only finite sets $\mathcal{H}$. For infinite sets the question changes character, and the contrast with the primes is sharper still. If $\mathcal{H}$ is the set of squares, then $n + \mathcal{H} \subset \mathbb{B}$ for every square $n$, so $\mathbb{B}$ contains a sumset of two infinite sets, and Proposition~\ref{prop-translates-of-squares} of Section~\ref{sec-the-qualitative-conjecture} gives more. Admissibility extends to infinite sets word for word, but for them it is far from sufficient, as Remark~\ref{rem-infinite-sets} of Section~\ref{sec-the-qualitative-conjecture} shows. For the primes no set of the values of a nonconstant polynomial can serve, since every translate of such a set contains integers that are not prime. Whether the primes contain a sumset of two infinite sets at all is open; Kra, Moreira, Richter and Robertson state it as a conjecture~\cite{KMRR2025}. It would follow from the prime $k$-tuples conjecture~\cite{GRA1990}, and Tao and Ziegler~\cite{TZ2023} found infinite sets $\{a_{1}, a_{2}, \ldots\}$ and $\{h_{1}, h_{2}, \ldots\}$ of natural numbers with $a_{i} + h_{j}$ prime whenever $i < j$.

\subsection{Background}
\label{subsec-background}

Sums of two squares have a long history, which Dickson recounts~\cite[Chapter~VI]{DIC1920}; we mention only what bears on our question. The criterion that a positive integer is a sum of two squares if and only if every prime $p \equiv 3 \bmod 4$ divides it to an even power goes back to Fermat and Euler. Landau~\cite{LAN1908} proved that the number $B(x)$ of positive integers $n \le x$ in $\mathbb{B}$ satisfies $B(x) \sim K x/\sqrt{\log x}$, with $K$ ($= 0.7642\ldots$) the Landau--Ramanujan constant. Ramanujan asserted, by analogy with the prime number theorem, that $B(x)$ is approximated by $K$ times the integral of $1/\sqrt{\log t}$ with an error very small by comparison~\cite{HAR1940}, of order $\sqrt{x/\log x}$ as he wrote in a second letter; this is false~\cite{STA1928,SHA1964}, and in Section~\ref{sec-the-counting-function} we identify the density that corrects it.

Patterns of sums of two squares were studied long before a general conjecture was stated. Families of triples of consecutive sums of two squares appeared in 1902, in solutions to a question in the Educational Times~\cite{TTC1902}, and are found again in recent work~\cite{CM2024,SKA2025}; pairs have been studied with the sieve since Rieger~\cite{RIE1965}, and triples since Hooley's answer to Littlewood. Given this history it is perhaps surprising that a conjecture for general $\mathcal{H}$, with a singular series, seems to have been formulated in detail only in 2017, by Freiberg, Kurlberg and Rosenzweig~\cite{FKR2017}, in connection with the spectra of toral point scatterers. For pairs the constant had been found earlier by Connors and Keating~\cite{CK1997}, from the spectral correlations of the square billiard.

Our notation is Landau's. He wrote $A(x)$, $B(x)$, $C(x)$ and $D(x)$ for the number of positive integers at most $x$ that are sums of one, two, three and four squares~\cite[p.~305]{LAN1908}, and $B(x)$ has been used for sums of two squares ever since, with $b$ for the indicator function of $\mathbb{B}$; Indlekofer calls the elements of $\mathbb{B}$ the $B$-numbers~\cite[p.~207]{IND1974}. The letter $\mathbb{B}$ for the set is ours.

\subsection{Multiplicative structure and the sieve}
\label{subsec-multiplicative-structure-and-the-sieve}

Unlike the primes, $\mathbb{B}$ is closed under multiplication: it is the set of norms $u^{2} + v^{2} = (u + iv)(u - iv)$ of Gaussian integers. This opens the problem to two kinds of method, which so far have succeeded in different ranges, and the strongest results combine them.

The first is algebraic: one writes down representations. The easy cases noted at the start of this section come from identities. The triples of consecutive integers found in 1902, and Choudhry and Maji's explicit families for every set of three integers~\cite{CM2024}, come from two linear equations with determinant $\pm 1$ or $\pm 2$; their sets of five integers, and Ska{\l}ba's families of triples~\cite{SKA2025}, come from Pell equations; and Hooley's theorem rests on the representation of integers by indefinite ternary quadratic forms. These methods prove existence for special sets of every size, but they produce few $n$: a construction in which one of the integers $n + h$ is $u^{2} + v^{2}$ with $u$ fixed gives $O(\sqrt{x})$ integers $n \le x$, and one through a Pell equation only $O(\log x)$.

The second is the sieve. Membership in $\mathbb{B}$ is a condition on the primes $p \equiv 3 \bmod 4$ alone, so counting the $n \le x$ with $n + \mathcal{H} \subset \mathbb{B}$ is a sieve problem of dimension $k/2$; for $k = 1$ this is the half-dimensional sieve~\cite{IWA1976}. The sieve gives upper bounds of the conjectured order for every $k$, as Nowak showed~\cite{NOW2005}, but a lower bound of that order only for $\{0, 1\}$ and the pairs that follow from it. Nowak's bound holds more generally for norms of ideals in a normal number field, which is the multiplicative structure again.

The two methods meet in the weighted count. Let $r(n)$ be the number of pairs $(u, v) \in \mathbb{Z}^{2}$ with $u^{2} + v^{2} = n$, and write $\mathcal{H} = \{h_{1}, \ldots, h_{k}\}$. Then the sum of $r(n + h_{1}) \cdots r(n + h_{k})$ over $n \le x$ counts the points $(u_{1}, v_{1}, \ldots, u_{k}, v_{k}) \in \mathbb{Z}^{2k}$, in a region that grows with $x$, on the intersection of the $k - 1$ quadrics
\begin{equation*}
u_{j}^{2} + v_{j}^{2} - u_{1}^{2} - v_{1}^{2} = h_{j} - h_{1} \qquad (2 \le j \le k).
\end{equation*}
For $k = 2$ this count is classical: Estermann's asymptotic formula~\cite{EST1932} for the sum of the products $r(n) r(n + 1)$, extended to $n$ and $n + 1$ divisible by given integers, is what Hooley's lower bound for $\{0, 1\}$ rests on, so that a count of lattice points, fed into the sieve, gives the order of magnitude of a sieve problem. For $k = 3$ no asymptotic formula for the weighted sum is known, and Berndt and Moree call it a very challenging problem~\cite[Section~7.3.3]{BM2025}. The proof of the best lower bound for sets of three integers, in an unrefereed preprint of Iyer and Claude~\cite{IC2026}, makes two of the integers sums of two squares by an identity and counts the third with spectral methods from the theory of automorphic forms. So an advance in counting points on intersections of quadrics bears directly on the conjecture, as Estermann's formula did for pairs.

\subsection{Outline of the paper}
\label{subsec-outline-of-the-paper}

Section~\ref{sec-notation-and-conventions} collects our notation. Section~\ref{sec-admissibility} gives the test for admissibility, with the local sets of integers that are sums of two squares modulo every power of a prime. Section~\ref{sec-the-qualitative-conjecture} states the qualitative conjecture, shows that a single $n$ for each admissible set would suffice, and proves the conjecture for sets of translated squares and for sets of at most three integers. Section~\ref{sec-the-counting-function} gives an integral formula for $B(x)$ and the density $\rho$ that corrects Ramanujan's approximation, shows that under the Riemann hypothesis for the Dedekind zeta function of $\mathbb{Q}(i)$ the integral of $\rho$ counts the sums of two squares at most $x$ with an error of order at most $x^{1/2 + \epsilon}$, and conjectures that it falls short by a positive term of order $\sqrt{x}/(\log x)^{3/4}$. Section~\ref{sec-the-quantitative-conjecture} defines the singular series, states the quantitative conjecture with the main term $\mathfrak{S}(\mathcal{H})$ times the integral of $\rho^{k}$, compares it with the known bounds, and derives it heuristically from a random model. Section~\ref{sec-the-refined-conjecture} refines the conjecture with local weights that account for the valuations of the integers $n + h$. Section~\ref{sec-numerical-evidence} reports exact counts up to $10^{12}$ and tests against them the singular series, the refined main term and the conjectured bias of $B(x)$.

\section{Notation and conventions}
\label{sec-notation-and-conventions}

We collect here the notation that the paper uses throughout; notation needed only in one argument is introduced there.

\paragraph{Sums of two squares.}
We write
\begin{equation*}
\mathbb{B} := \{u^{2} + v^{2} : u, v \in \mathbb{Z}\}
\end{equation*}
for the set of sums of two squares, which contains $0 = 0^{2} + 0^{2}$, and $b$ for its indicator function. For $x \ge 1$, $B(x)$ is the number of positive integers $n \le x$ in $\mathbb{B}$, that is,
\begin{equation*}
B(x) = \sum_{1 \, \le \, n \, \le \, x} b(n).
\end{equation*}
We write $r(n)$ for the number of pairs $(u, v) \in \mathbb{Z}^{2}$ with $u^{2} + v^{2} = n$.

\paragraph{Integers and primes.}
The letter $p$ always denotes a prime, and sums and products indexed by $p$ run over primes. For a nonzero integer $x$, $\nu_{p}(x)$ is the exponent of $p$ in $x$; we put $\nu_{p}(0) := \infty$, so that an upper bound for $\nu_{p}(x)$ excludes $x = 0$. For $e \ge 1$ we write $p^{e} \parallel x$ if $\nu_{p}(x) = e$. The greatest common divisor of integers $m$ and $n$ is $\gcd(m, n)$. The Euler--Mascheroni constant is $\gamma = 0.577215\ldots$, and logarithms are natural. We write $\pi(x)$ for the number of primes $p \le x$ and $\operatorname{li}(x)$ for the logarithmic integral. For real $t$, $\lfloor t \rfloor$ is the largest integer at most $t$, $\lceil t \rceil$ the least integer at least $t$, and $\{t\} := t - \lfloor t \rfloor$ is the fractional part of $t$. For integers $x$ and $m \ge 1$ we write
\begin{equation*}
x \equiv \square + \square \bmod m
\end{equation*}
to mean that $x \equiv u^{2} + v^{2} \bmod m$ for some integers $u$ and $v$.

\paragraph{Sets.}
The number of elements of a finite set $S$ is $\# S$. For a set $S$ of integers and integers $m$ and $t$ we put
\begin{equation*}
m S := \{m s : s \in S\}, \qquad t + S := \{t + s : s \in S\}.
\end{equation*}
Thus $2\mathbb{B}$ is the set of doubles of sums of two squares. Except where it is said to be infinite, in Section~\ref{sec-introduction} and in Remark~\ref{rem-infinite-sets}, the letter $\mathcal{H}$ denotes a finite set of $k \ge 1$ integers, written $\mathcal{H} = \{h_{1}, \ldots, h_{k}\}$ when its elements are numbered, and $n + \mathcal{H} \subset \mathbb{B}$ means that $n + h \in \mathbb{B}$ for every $h \in \mathcal{H}$. For $x \ge 1$ we write $B_{\mathcal{H}}(x)$ for the number of integers $1 \le n \le x$ with $n + \mathcal{H} \subset \mathbb{B}$, so that $B(x) = B_{\{0\}}(x)$.

\paragraph{Zeta and \texorpdfstring{$L$}{L}-functions.}
A complex variable $s$ is written $s = \sigma + i\tau$, with $\sigma$ and $\tau$ real. We write $\zeta(s)$ for the Riemann zeta function and $\Gamma$ for Euler's gamma function. The letter $\chi$ always denotes the nonprincipal Dirichlet character modulo $4$, so that
\begin{equation*}
\chi(n) = \begin{cases} 0 & \text{if $n$ is even,} \\[1ex] (-1)^{(n - 1)/2} & \text{if $n$ is odd,} \end{cases}
\end{equation*}
and $L(s, \chi)$ is its Dirichlet $L$-function.

\paragraph{Asymptotic notation.}
Let $f$ and $g$ be functions, with $g$ nonnegative on the range under consideration. Both $f = O(g)$ and $f \ll g$ mean that $|f| \le C g$ on that range for some absolute constant $C > 0$, and $g \gg f$ means the same. Any dependence of the constant is shown by subscripts: $f = O_{k, \epsilon}(g)$ and $f \ll_{k, \epsilon} g$ mean that $|f| \le C g$ with $C$ depending only on $k$ and $\epsilon$. For positive $f$ and $g$, $f \asymp g$ means that $f \ll g$ and $g \ll f$. We write $f = o(g)$ if $f/g \to 0$ and $f \sim g$ if $f/g \to 1$, as the variable that the context names, usually $x$, tends to infinity.

Two further conventions concern the size of variables and of constants. A statement holds \emph{for $x$ large enough in terms of $a$} if it holds for $x \ge x_{0}$, where $x_{0}$ depends only on $a$. A constant introduced in a statement, as in ``there is a constant $c > 0$'', is absolute unless its dependence is shown, and keeps its value through that statement and its proof.

\paragraph{Letters with more than one meaning.}
Some letters are used for different things in different places, but only where there is no chance of confusion: the meanings are in different sections, or one of them always carries its arguments or a subscript, or is local to one proof. The main ones are these. The letter $x$ is a real number, usually large, in every count and asymptotic formula, and an integer where a valuation $\nu_{p}(x)$ or a congruence $x \equiv \square + \square \bmod m$ is in question, as in Section~\ref{sec-admissibility}. The letter $e$ is the value of a valuation, as in $p^{e} \parallel x$, and it is also Euler's number, which carries an exponent except in the proofs of Lemma~\ref{lem-bounds-for-zeta-and-l} and Proposition~\ref{prop-integral-formula-for-b}, where no valuation occurs. The letters $u$ and $v$ are the integers of a representation $u^{2} + v^{2}$; the letter $u$ is also the variable of the integral that defines $\rho$, and in Section~\ref{sec-the-refined-conjecture} the variable of the weights, a single complex number, and of the tilted singular series, a point $u = (u_{1}, \ldots, u_{k})$ of $\mathbb{C}^{k}$. The letter $t$ is a real number greater than $1$ where a density is taken near $t$, as in $\rho(t)$; in Section~\ref{sec-the-counting-function} it is also the variable, between $0$ and $1/2$, of the integrand $g(t)$ of~\eqref{eq-integral-formula-for-b}; and it is an integer in a translate $t + \mathcal{H}$. The letter $c$ is the absolute constant of an error term $O(x e^{-c \sqrt{\log x}})$, and in Section~\ref{sec-the-qualitative-conjecture} an integer, as in $d c^{2} + t$; Landau's coefficients $c_{n}$, the proportions $c_{\alpha}(p)$ in a proof of Section~\ref{sec-the-quantitative-conjecture} and the constants $c_{p}(u)$ of Definition~\ref{def-local-weights} carry an index.

The letter $T$ alone is the height of the contour in Lemma~\ref{lem-perron-for-b} and in the proof of Proposition~\ref{prop-integral-formula-for-b}, while the set $T(\mathcal{H})$ of Section~\ref{sec-the-qualitative-conjecture} and its local analogues $T_{p}(\mathcal{H})$ and $T_{P}(\mathcal{H})$ always carry their arguments. The letter $N$ is the number of terms of an expansion, as in Corollary~\ref{cor-landau-expansion}, an integer in Lemma~\ref{lem-r-two-bound}, a cutoff in the partial summation~\eqref{eq-partial-summation}, and the bound in Iwaniec's theorem in Section~\ref{sec-the-quantitative-conjecture}. The letter $\theta$ is an exponent in the proof of Theorem~\ref{thm-sets-of-three}, and the endpoint of the density $\rho_{\theta}$ in Section~\ref{sec-the-counting-function}, where $\theta(x)$, with its argument, is the remainder in Ramanujan's assertion. The letter $D$ is the largest valuation of a difference of two distinct elements of $\mathcal{H}$, in Sections~\ref{sec-admissibility} and~\ref{sec-the-refined-conjecture}, and $D_{\mathcal{H}}$ and $E_{\mathcal{H}}$, always with their subscript, are the coefficients of Corollary~\ref{cor-expansion-of-the-refined-main-term}; $E(s)$, always with its argument, is an Euler product in Section~\ref{sec-the-counting-function}, and $E_{p}$ is the exponent of Lemma~\ref{lem-a-residue-class-in-the-local-set}, with its subscript.

The letter $L$ is an $L$-function, always with its arguments, and $\log t$ in Lemma~\ref{lem-watson-in-several-variables} and the proof of Corollary~\ref{cor-expansion-of-the-refined-main-term}, where $X$ is $\log x$; in Section~\ref{sec-the-quantitative-conjecture}, $X$ is the bound in Iwaniec's sum. The letter $r$ is the number of representations $r(n)$, always with its argument; alone it is an integer local to an argument, as in Lemma~\ref{lem-coprime-pairs}, and the radius of a circle in the proof of Proposition~\ref{prop-integral-formula-for-b}; $r_{p}(u)$ and $r_{j}$ carry an index. The letter $A$ is an integer in Lemma~\ref{lem-coprime-pairs}, and a set of integers in Remark~\ref{rem-infinite-sets} and in the definition of density in Section~\ref{sec-the-quantitative-conjecture}, while $A_{N}(u)$ in Section~\ref{sec-the-counting-function} and $A_{\alpha}(p)$ in Section~\ref{sec-the-quantitative-conjecture} carry an index. The letter $\phi$ is the analytic function of Lemma~\ref{lem-the-function-g}, and Euler's function in Iwaniec's sum. The letter $\pi$ is the constant, and $\pi(x)$, always with its argument, counts the primes; in the proof of Lemma~\ref{lem-r-two-bound}, $\pi$ and $\bar{\pi}$ are Gaussian primes. The letter $\lambda$ is an exponent in a theorem of Balog and Wooley in Section~\ref{sec-the-counting-function}, and $\lambda_{p}(e)$, always with its index, a density in Section~\ref{sec-the-refined-conjecture}. Finally, $\rho$ is the density of Definition~\ref{def-density-of-s}, $\rho_{\theta}$ the density cut at $\theta$, and $\rho_{z}(n; t)$, always with its arguments, a local density in Section~\ref{sec-the-refined-conjecture}.

\section{Admissibility}
\label{sec-admissibility}

A finite set $\mathcal{H}$ of integers can have $n + \mathcal{H} \subset \mathbb{B}$ for infinitely many $n$ only if no congruence prevents it. In this section we define the corresponding notion, admissibility, and show that deciding it is a finite computation at the prime $2$ and at the primes $p \equiv 3 \bmod 4$ with $p \le k/2$, where $k$ is the number of elements of $\mathcal{H}$. In particular every set of at most three integers is admissible, and for a set of at most five integers only the prime $2$ matters. For prime $k$-tuples, by contrast, every prime $p \le k$ has to be tested.

\begin{definition}
\label{def-admissible}
The set $\mathcal{H}$ is \emph{admissible at $p$} if for every integer $a \ge 1$ there is an integer $n$ such that $n + h \equiv \square + \square \bmod p^{a}$ for every $h \in \mathcal{H}$. It is \emph{admissible} if it is admissible at every prime.
\end{definition}

The integer $n$ may depend on $a$. By the Chinese remainder theorem, $\mathcal{H}$ is admissible if and only if for every integer $q \ge 1$ there is an integer $n$ such that $n + h \equiv \square + \square \bmod q$ for every $h \in \mathcal{H}$. If $n + \mathcal{H} \subset \mathbb{B}$ for a single $n$, then $\mathcal{H}$ is admissible, and so admissibility is necessary for $n + \mathcal{H} \subset \mathbb{B}$ to hold for infinitely many $n$. Admissibility at $p$ is unchanged by translating $\mathcal{H}$: if $n$ serves for $\mathcal{H}$, then $n - t$ serves for $t + \mathcal{H}$. Every set with one element is admissible, since $0$ is a sum of two squares.

\subsection{The admissibility test}
\label{subsec-the-admissibility-test}

The test at $p$ involves the largest power of $p$ dividing a difference of two distinct elements of $\mathcal{H}$, and the set
\begin{equation}
\label{eq-definition-of-s-p}
S_{p} := \{x \in \mathbb{Z} : \text{$x \equiv \square + \square \bmod p^{a}$ for every integer $a \ge 1$}\},
\end{equation}
which we describe explicitly in Lemma~\ref{lem-local-sets}. For $x \ne 0$ we call $x/p^{\nu_{p}(x)}$ the \emph{$p$-free part} of $x$.

\begin{theorem}
\label{thm-admissibility-test}
Let $D$ be the largest $\nu_{p}(h - h')$ over distinct $h, h' \in \mathcal{H}$, with $D := 0$ if $k = 1$.

(i) If $p \equiv 1 \bmod 4$, then $\mathcal{H}$ is admissible at $p$. If $p \equiv 3 \bmod 4$ and some residue class modulo $p$ contains at most one element of $\mathcal{H}$, then $\mathcal{H}$ is admissible at $p$.

(ii) Let $p \equiv 3 \bmod 4$. Then $\mathcal{H}$ is admissible at $p$ if and only if some integer $n$ has
\begin{equation*}
n + h \equiv \square + \square \bmod p^{D + 2}
\end{equation*}
for every $h \in \mathcal{H}$. This is the case if and only if at least one of the following two conditions holds. (A) There is an integer $n$ such that, for every $h \in \mathcal{H}$, $n + h \ne 0$ and $\nu_{p}(n + h)$ is even and at most $D$. (B) There is $h' \in \mathcal{H}$ such that $\nu_{p}(h - h')$ is even for every $h \in \mathcal{H}$ other than $h'$. Whether $n$ satisfies (A) depends only on $n \bmod p^{D + 1}$.

(iii) Let $p = 2$. Then $\mathcal{H}$ is admissible at $2$ if and only if some integer $n$ has
\begin{equation*}
n + h \equiv \square + \square \bmod 2^{D + 3}
\end{equation*}
for every $h \in \mathcal{H}$. This is the case if and only if at least one of the following two conditions holds. (A) There is an integer $n$ such that, for every $h \in \mathcal{H}$, $n + h \ne 0$, $\nu_{2}(n + h) \le D + 1$ and the $2$-free part of $n + h$ is $1 \bmod 4$. (B) There is $h' \in \mathcal{H}$ such that the $2$-free part of $h - h'$ is $1 \bmod 4$ for every $h \in \mathcal{H}$ other than $h'$. Whether $n$ satisfies (A) depends only on $n \bmod 2^{D + 3}$.

In every case, $\mathcal{H}$ is admissible at $p$ if and only if there is an integer $n$ with $n + \mathcal{H} \subset S_{p}$, and then there is one with $n + \mathcal{H} \subset S_{p} \setminus \{0\}$.
\end{theorem}

By Theorem~\ref{thm-admissibility-test}(i), a set fails to be admissible at a prime $p \equiv 3 \bmod 4$ only if each of the $p$ residue classes modulo $p$ contains at least two of its elements. This gives the following criterion.

\begin{corollary}
\label{cor-small-sets}
The set $\mathcal{H}$ is admissible if and only if it is admissible at $2$ and at every prime $p \equiv 3 \bmod 4$ with $p \le k/2$. In particular, a set of at most five integers is admissible if and only if it is admissible at $2$, and every set of at most three integers is admissible.
\end{corollary}

The corollary needs the prime $2$, and its bound $p \le k/2$ cannot be lowered, as two sets show. The first has too few elements for any prime $p \equiv 3 \bmod 4$ to count, and the second has six, so that the corollary tests it at $2$ and at $3$.

\begin{example}
\label{ex-sets-that-are-not-admissible}
The set $\{0, 1, 2, 3\}$ is not admissible at $2$: every integer $n$ has $n + h \equiv 3 \bmod 4$ for some $h \in \{0, 1, 2, 3\}$, and then $n + h \not\equiv \square + \square \bmod 4$.

The set $\mathcal{H} = \{0, 1, 2, 5, 12, 13\}$ is admissible at $2$ but not at $3$. With $n = 8$, the integers $n + h$ are $8$, $9$, $10$, $13$, $20$ and $21$, whose $2$-free parts $1$, $9$, $5$, $13$, $5$ and $21$ are all $1 \bmod 4$; so $\mathcal{H}$ is admissible at $2$. At $p = 3$, the residue classes of $\mathcal{H}$ are $\{0, 12\}$, $\{1, 13\}$ and $\{2, 5\}$, and the differences within them, $12$, $12$ and $3$, have $\nu_{3} = 1$, so $D = 1$. Condition (A) of Theorem~\ref{thm-admissibility-test}(ii) would require every $n + h$ to be prime to $3$, which is impossible since $\mathcal{H}$ meets every residue class modulo $3$; and (B) fails since each $h' \in \mathcal{H}$ lies in a class with another element $h$, for which $\nu_{3}(h - h') = 1$. So $\mathcal{H}$ is not admissible at $3$.
\end{example}

Freiberg, Kurlberg and Rosenzweig~\cite[Section~5]{FKR2017} worked with the same local sets: their Proposition~5.1 describes the sets $S_{p}$, without proof, and the elements $h'$ in (B) of Theorem~\ref{thm-admissibility-test} form the set they call $\mathbf{h}_{p}$. Their Propositions~5.2(b) and~5.3(b) express the density of the integers $n$ with $n + \mathcal{H} \subset S_{p}$ through $\mathbf{h}_{p}$ and the residues satisfying (A). The criterion of Theorem~\ref{thm-admissibility-test}(ii) and~(iii), that this density is positive if and only if (A) or (B) holds, can be read off from those formulas. That a single residue modulo $p^{D + 2}$ or $2^{D + 3}$ already decides admissibility is not in~\cite{FKR2017}. We give a direct proof, which does not need the densities.

\subsection{Sums of two squares modulo prime powers}
\label{subsec-sums-of-two-squares-modulo-prime-powers}

The local condition at an odd prime is invisible modulo $p$ itself: as the proof of Lemma~\ref{lem-two-squares-modulo-prime-powers} shows, $x \equiv \square + \square \bmod p$ for every integer $x$ when $p$ is odd. It appears only modulo higher powers; for instance $3 \not\equiv \square + \square \bmod 9$.

The lifting from $p$ to its higher powers is done by Hensel's lemma~\cite[Chapter~4, Lemma~3.1]{CAS1986}, which allows $p$ to divide the derivative, as is needed at the prime $2$. We state it over the integers, with the congruence between the starting value and the solution that we use, and include the short proof.

\begin{lemma}[Hensel's lemma]
\label{lem-hensel}
Let $f$ be a polynomial with integer coefficients, let $x$ be an integer with $f'(x) \ne 0$, and put $\delta := \nu_{p}(f'(x))$. If $f(x) \equiv 0 \bmod p^{2\delta + 1}$, then for every integer $a \ge 1$ there is an integer $y \equiv x \bmod p^{\delta + 1}$ with $f(y) \equiv 0 \bmod p^{a}$.
\end{lemma}

\begin{proof}
Taylor's formula gives
\begin{equation*}
f(z + w) = f(z) + w f'(z) + w^{2} q(z, w)
\end{equation*}
with $q$ a polynomial with integer coefficients. Suppose that
\begin{equation*}
y_{j} \equiv x \bmod p^{\delta + 1} \quad \text{and} \quad f(y_{j}) \equiv 0 \bmod p^{2\delta + 1 + j}
\end{equation*}
for some $j \ge 0$, as holds for $y_{0} = x$. Then $f'(y_{j}) \equiv f'(x) \bmod p^{\delta + 1}$, so $f'(y_{j}) = p^{\delta} m$ with $p \nmid m$. Choose $t$ with
\begin{equation*}
tm \equiv -\frac{f(y_{j})}{p^{2\delta + 1 + j}} \bmod p
\end{equation*}
and put $y_{j + 1} := y_{j} + t p^{\delta + 1 + j}$. Then $y_{j + 1} \equiv x \bmod p^{\delta + 1}$, and
\begin{equation*}
f(y_{j + 1}) \equiv f(y_{j}) + t p^{2\delta + 1 + j} m \equiv 0 \bmod p^{2\delta + 2 + j},
\end{equation*}
since $2(\delta + 1 + j) \ge 2\delta + 2 + j$. By induction the $y_{j}$ exist for every $j$, and $y = y_{a}$ will do.
\end{proof}

Applied to the polynomial $X^{2} + v^{2} - x$ in $X$, with $v$ an integer, Hensel's lemma decides which integers $x$ are sums of two squares modulo a prime power, except those divisible by a high power of the prime.

\begin{lemma}
\label{lem-two-squares-modulo-prime-powers}
Let $a \ge 1$ be an integer and let $x$ be a nonzero integer.

(i) If $p \equiv 1 \bmod 4$, then $x \equiv \square + \square \bmod p^{a}$.

(ii) If $p \equiv 3 \bmod 4$ and $\nu_{p}(x) < a$, then $x \equiv \square + \square \bmod p^{a}$ if and only if $\nu_{p}(x)$ is even.

(iii) If $p = 2$ and $\nu_{2}(x) \le a - 2$, then $x \equiv \square + \square \bmod 2^{a}$ if and only if the $2$-free part of $x$ is $1 \bmod 4$.
\end{lemma}

\begin{proof}
(i) Since $p \equiv 1 \bmod 4$, there is an integer $s$ with $s^{2} \equiv -1 \bmod p$, and Lemma~\ref{lem-hensel}, applied to $X^{2} + 1$ at $s$ with $\delta = \nu_{p}(2s) = 0$, gives such an $s$ with $s^{2} \equiv -1 \bmod p^{a}$. Let $r$ be an inverse of $2$ modulo $p^{a}$. Then
\begin{equation*}
x \equiv \left(r(x + 1)\right)^{2} + \left(s r (x - 1)\right)^{2} \bmod p^{a}.
\end{equation*}

(ii) Write $x = p^{e} m$ with $e := \nu_{p}(x)$. Suppose first that $e$ is even. The sets $\{u^{2} \bmod p\}$ and $\{m - v^{2} \bmod p\}$ each have $(p + 1)/2$ elements, so they meet, and $m \equiv u^{2} + v^{2} \bmod p$ for some $u$ and $v$, not both divisible by $p$; say $p \nmid u$. Lemma~\ref{lem-hensel}, applied to $X^{2} + v^{2} - m$ at $u$ with $\delta = \nu_{p}(2u) = 0$, replaces $u$ by an integer with $m \equiv u^{2} + v^{2} \bmod p^{a}$, and then
\begin{equation*}
x \equiv (p^{e/2} u)^{2} + (p^{e/2} v)^{2} \bmod p^{a}.
\end{equation*}

Suppose next that $e$ is odd, and, for a contradiction, that $x \equiv u^{2} + v^{2} \bmod p^{a}$; we argue by induction on $e$. Since $1 \le e < a$, we have $u^{2} + v^{2} \equiv 0 \bmod p$. If $p \nmid u$, then $(v/u)^{2} \equiv -1 \bmod p$, which is impossible for $p \equiv 3 \bmod 4$; so $p \mid u$, and likewise $p \mid v$. Then $p^{2} \mid u^{2} + v^{2}$, and as $a \ge 2$ also $p^{2} \mid x$, so $e \ge 3$. Now
\begin{equation*}
\frac{x}{p^{2}} \equiv \left(\frac{u}{p}\right)^{2} + \left(\frac{v}{p}\right)^{2} \bmod p^{a - 2},
\end{equation*}
with $\nu_{p}(x/p^{2}) = e - 2$ odd and less than $a - 2$, contradicting the induction hypothesis.

(iii) Write $x = 2^{e} m$ with $e := \nu_{2}(x)$ and $m$ odd. Suppose first that $m \equiv 1 \bmod 4$. An integer $y \equiv 1 \bmod 8$ is a square modulo every power of $2$, by Lemma~\ref{lem-hensel} applied to $X^{2} - y$ at $1$, where $\delta = \nu_{2}(2) = 1$ and $1 - y \equiv 0 \bmod 2^{3}$. Hence $m$ is a square modulo $2^{a}$ if $m \equiv 1 \bmod 8$, and $m = 2^{2} + (m - 4) \equiv \square + \square \bmod 2^{a}$ if $m \equiv 5 \bmod 8$. So $m \equiv u^{2} + v^{2} \bmod 2^{a}$ for some $u$ and $v$. If $e$ is even, then
\begin{equation*}
x \equiv (2^{e/2} u)^{2} + (2^{e/2} v)^{2};
\end{equation*}
if $e$ is odd, then
\begin{equation*}
x \equiv (2^{(e - 1)/2}(u + v))^{2} + (2^{(e - 1)/2}(u - v))^{2},
\end{equation*}
both modulo $2^{a}$.

Suppose next that $m \equiv 3 \bmod 4$, and, for a contradiction, that $x \equiv u^{2} + v^{2} \bmod 2^{a}$; we argue by induction on $e$. The squares modulo $8$ are $0$, $1$ and $4$, so $u^{2} + v^{2}$ is never $3 \bmod 4$ and never $6 \bmod 8$. If $e = 0$, then $a \ge 2$ and $x \equiv 3 \bmod 4$; if $e = 1$, then $a \ge 3$ and $x \equiv 6 \bmod 8$; both are impossible. If $e \ge 2$, then $a \ge 4$ and $u^{2} + v^{2} \equiv 0 \bmod 4$, so $u$ and $v$ are even, and
\begin{equation*}
\frac{x}{4} \equiv \left(\frac{u}{2}\right)^{2} + \left(\frac{v}{2}\right)^{2} \bmod 2^{a - 2},
\end{equation*}
with $\nu_{2}(x/4) = e - 2 \le (a - 2) - 2$ and the same $2$-free part, contradicting the induction hypothesis.
\end{proof}

The local sets are tied to $\mathbb{B}$ by the classical criterion for a positive integer to be a sum of two squares.

\begin{lemma}
\label{lem-prime-factor-criterion}
A positive integer $n$ belongs to $\mathbb{B}$ if and only if every prime $p \equiv 3 \bmod 4$ divides $n$ to an even power.
\end{lemma}

\begin{proof}
See~\cite[Theorem~I.4.30]{TEN2015}.
\end{proof}

Letting $a$ tend to infinity in Lemma~\ref{lem-two-squares-modulo-prime-powers} describes the sets $S_{p}$ of \eqref{eq-definition-of-s-p}.

\begin{lemma}
\label{lem-local-sets}
If $p \equiv 1 \bmod 4$, then $S_{p} = \mathbb{Z}$. If $p \equiv 3 \bmod 4$, then $S_{p}$ consists of $0$ and the nonzero $x$ with $\nu_{p}(x)$ even. The set $S_{2}$ consists of $0$ and the nonzero $x$ whose $2$-free part is $1 \bmod 4$. For $p \ne 2$, whether a nonzero integer $x$ lies in $S_{p}$ depends only on $x \bmod p^{\nu_{p}(x) + 1}$; for $p = 2$, it depends only on $x \bmod 2^{\nu_{2}(x) + 2}$. In particular, if $x \ne 0$ and $y \equiv x \bmod p^{\nu_{p}(x) + 2}$, then $y \ne 0$, $\nu_{p}(y) = \nu_{p}(x)$, and $y \in S_{p}$ if and only if $x \in S_{p}$. Moreover $2 S_{2} \subset S_{2}$, and a nonnegative integer belongs to $\mathbb{B}$ if and only if it belongs to $S_{p}$ for every prime $p$.
\end{lemma}

\begin{proof}
The integer $0$ lies in every $S_{p}$. For $x \ne 0$, apply Lemma~\ref{lem-two-squares-modulo-prime-powers} with every $a \ge \nu_{p}(x) + 2$; for smaller $a$ the condition modulo $p^{a}$ follows from the condition modulo $p^{\nu_{p}(x) + 2}$. This gives the three descriptions. If $x \equiv y \bmod p^{\nu_{p}(x) + 1}$, then $\nu_{p}(y) = \nu_{p}(x)$; and if $x \equiv y \bmod 2^{\nu_{2}(x) + 2}$, then also the $2$-free parts of $x$ and $y$ are congruent modulo $4$. This gives the dependence on residues; a congruence modulo $p^{\nu_{p}(x) + 2}$ implies both, and so gives the assertion that follows it, $y \ne 0$ included since $p^{\nu_{p}(x) + 1} \nmid y$. Further, $2 S_{2} \subset S_{2}$ is clear from the description of $S_{2}$. Finally, a sum of two squares lies in every $S_{p}$, and conversely a positive integer that lies in $S_{p}$ for every $p \equiv 3 \bmod 4$ belongs to $\mathbb{B}$ by Lemma~\ref{lem-prime-factor-criterion}.
\end{proof}

One integer $n_{0}$ with $n_{0} + \mathcal{H} \subset S_{p} \setminus \{0\}$ gives a whole residue class of such integers, with the same valuations.

\begin{lemma}
\label{lem-a-residue-class-in-the-local-set}
Let $p$ be a prime, and let $n_{0}$ be an integer with $n_{0} + \mathcal{H} \subset S_{p} \setminus \{0\}$. Put
\begin{equation*}
E_{p} := 2 + \max_{h \, \in \, \mathcal{H}} \nu_{p}(n_{0} + h).
\end{equation*}
Then every integer $n \equiv n_{0} \bmod p^{E_{p}}$ has $n + h \in S_{p} \setminus \{0\}$ and $\nu_{p}(n + h) = \nu_{p}(n_{0} + h)$ for every $h \in \mathcal{H}$.
\end{lemma}

\begin{proof}
Let $h \in \mathcal{H}$. Since $\nu_{p}(n_{0} + h) + 2 \le E_{p}$, we have $n + h \equiv n_{0} + h \bmod p^{\nu_{p}(n_{0} + h) + 2}$, and Lemma~\ref{lem-local-sets}, with $x = n_{0} + h$ and $y = n + h$, gives the assertion.
\end{proof}

\subsection{Proofs of the admissibility test and its corollary}
\label{subsec-proofs-of-the-admissibility-test-and-its-corollary}

The proof of Theorem~\ref{thm-admissibility-test} goes around a circle of implications: admissibility gives a suitable $n$ modulo one power of $p$, such an $n$ gives (A) or (B), either of these gives an integer $n$ with $n + \mathcal{H} \subset S_{p}$, and such an integer gives admissibility.

\begin{proof}[Proof of Theorem~\ref{thm-admissibility-test}]
For $p \equiv 1 \bmod 4$, every $n$ has $n + \mathcal{H} \subset S_{p} = \mathbb{Z}$ by Lemma~\ref{lem-local-sets}, and every $n \notin -\mathcal{H}$ has $n + \mathcal{H} \subset S_{p} \setminus \{0\}$. Let $p \not\equiv 1 \bmod 4$, and put
\begin{equation*}
(a, L) := \begin{cases} (D + 2, D) & \text{if $p$ is odd,} \\[1ex] (D + 3, D + 1) & \text{if $p = 2$.} \end{cases}
\end{equation*}
In both cases $L \le a - 2$. By Lemma~\ref{lem-local-sets}, (A) says that $n + h \in S_{p} \setminus \{0\}$ and $\nu_{p}(n + h) \le L$ for every $h$, while (B) says that some $h' \in \mathcal{H}$ has $h - h' \in S_{p}$ for every $h \in \mathcal{H}$. If $k = 1$, then (B) holds, with $h'$ the element of $\mathcal{H}$, and $D = 0$ in what follows. By the same lemma, whether $n$ satisfies (A) depends only on $n \bmod p^{L + 1}$ if $p$ is odd and on $n \bmod 2^{L + 2}$ if $p = 2$, that is, on $n \bmod p^{D + 1}$ and $n \bmod 2^{D + 3}$ respectively.

\proofstep{A residue gives (A) or (B)}
Suppose that $n + h \equiv \square + \square \bmod p^{a}$ for every $h \in \mathcal{H}$. If $n + h \ne 0$ and $\nu_{p}(n + h) \le L$ for every $h$, then Lemma~\ref{lem-two-squares-modulo-prime-powers}(ii) or (iii) applies to each $n + h$, since $L \le a - 2$, and shows that $n + h \in S_{p}$: this is (A). Otherwise there is $h' \in \mathcal{H}$ with $n + h' = 0$ or $\nu_{p}(n + h') \ge L + 1$. Let $h \in \mathcal{H}$, $h \ne h'$, and put $e := \nu_{p}(h - h') \le D$. Then
\begin{equation*}
n + h = (h - h') + (n + h'),
\end{equation*}
where $p^{e + 1}$ divides $n + h'$, and $2^{e + 2}$ divides it if $p = 2$. Hence $\nu_{p}(n + h) = e \le a - 2$, and if $p = 2$ the $2$-free parts of $n + h$ and $h - h'$ are congruent modulo $4$. By Lemma~\ref{lem-two-squares-modulo-prime-powers}, $\nu_{p}(n + h)$ is even if $p$ is odd, and the $2$-free part of $n + h$ is $1 \bmod 4$ if $p = 2$; so $h - h' \in S_{p}$. As $0 \in S_{p}$, this is (B).

\proofstep{(A) or (B) gives an integer}
Under (A), the integer $n$ there has $n + \mathcal{H} \subset S_{p}$. Under (B), choose $m$ with $2m \ge D + 2$ and put $n := -h' + p^{2m}$. Then $n + h' = p^{2m} \in S_{p}$. For $h \ne h'$, with $e := \nu_{p}(h - h') \le D$, we have
\begin{equation*}
n + h \equiv h - h' \bmod p^{e + 2},
\end{equation*}
so $n + h \ne 0$ and $n + h \in S_{p}$ by Lemma~\ref{lem-local-sets}, as $h - h' \in S_{p} \setminus \{0\}$. In both cases $n + \mathcal{H} \subset S_{p} \setminus \{0\}$.

\proofstep{An integer gives admissibility}
If $n + \mathcal{H} \subset S_{p}$, then the single integer $n$ serves for every $a$ in Definition~\ref{def-admissible}, by the definition of $S_{p}$. Admissibility at $p$ in turn gives a residue as in the first step. This closes the circle, and proves (ii), (iii) and the last assertion.

\proofstep{Part (i)}
The case $p \equiv 1 \bmod 4$ was treated at the start. Let $p \equiv 3 \bmod 4$. If the residue class of $c$ modulo $p$ contains no element of $\mathcal{H}$, then $n = -c$ makes every $n + h$ prime to $p$, so that (A) holds with $\nu_{p}(n + h) = 0$. If it contains exactly one element $h'$, then $\nu_{p}(h - h') = 0$ for every $h \ne h'$, and (B) holds.
\end{proof}

We turn to the corollary. Its only new ingredient is the prime $2$ for sets of three integers, where we construct a suitable $n$ directly.

\begin{proof}[Proof of Corollary~\ref{cor-small-sets}]
If $p \equiv 3 \bmod 4$ and every residue class modulo $p$ contains at least two elements of $\mathcal{H}$, then $k \ge 2p$. So by Theorem~\ref{thm-admissibility-test}(i), $\mathcal{H}$ is admissible at every $p \equiv 1 \bmod 4$ and at every $p \equiv 3 \bmod 4$ with $p > k/2$. If $k \le 5$, then $k/2 < 3$, so there is no prime $p \equiv 3 \bmod 4$ with $p \le k/2$, and the criterion for sets of at most five integers follows.

For sets of at most three integers it therefore suffices to show that every set $\mathcal{H}$ with $k \le 3$ is admissible at $2$, that is, by Theorem~\ref{thm-admissibility-test}, that some integer $n$ has $n + \mathcal{H} \subset S_{2}$. Sets with one element were treated after Definition~\ref{def-admissible}. If $\mathcal{H} = \{h_{1}, h_{2}\}$, the $2$-free parts of $h_{2} - h_{1}$ and $h_{1} - h_{2}$ are $u$ and $-u$ for some odd $u$, and one of them is $1 \bmod 4$; so (B) of Theorem~\ref{thm-admissibility-test}(iii) holds.

Let $k = 3$. Translating, we may suppose that $0$ is the least element of $\mathcal{H}$. If every element of $\mathcal{H}$ is even, then $\mathcal{H} = 2\mathcal{H}'$, and if $n' + \mathcal{H}' \subset S_{2}$, then $2n' + \mathcal{H} \subset 2S_{2} \subset S_{2}$ by Lemma~\ref{lem-local-sets}. As the largest element halves at each step, after finitely many steps we reach a set with elements of both parities, and we may suppose that $\mathcal{H} = \{x, y, z\}$ with $x \equiv y \not\equiv z \bmod 2$. Recall from Lemma~\ref{lem-local-sets} that an odd integer lies in $S_{2}$ if and only if it is $1 \bmod 4$, and an integer that is $2 \bmod 4$ lies in $S_{2}$ if and only if it is $2 \bmod 8$.

Suppose first that $x \equiv y \bmod 4$. Choose $n_{0}$ with $n_{0} \equiv 1 - x \bmod 4$, so that $n_{0} + x$ and $n_{0} + y$ are $1 \bmod 4$, and $n_{0} + z$ is even. If $n_{0} + z \equiv 2 \bmod 4$, replace $n_{0}$ by $n_{0} + 4$ if necessary to make $n_{0} + z \equiv 2 \bmod 8$, and put $n := n_{0}$. If $n_{0} + z \equiv 0 \bmod 4$, put $n := -z + 4$, so that $n \equiv n_{0} \bmod 4$ and $n + z = 4$. In either case $n + \mathcal{H} \subset S_{2}$.

Suppose next that $x \not\equiv y \bmod 4$. Choose $n_{0}$ with $n_{0} \equiv 1 - z \bmod 4$, so that $n_{0} + z$ is $1 \bmod 4$, while $n_{0} + x$ and $n_{0} + y$ are even and incongruent modulo $4$; by symmetry we may suppose that $n_{0} + x \equiv 2 \bmod 4$ and $n_{0} + y \equiv 0 \bmod 4$. Replacing $n_{0}$ by $n_{0} + 4$ if necessary, we may suppose that $n_{0} + x \equiv 2 \bmod 8$. If $n_{0} + y \equiv 4 \bmod 8$, replace $n_{0}$ by $n_{0} + 8$ if necessary to make $n_{0} + y \equiv 4 \bmod 16$, and put $n := n_{0}$; the $2$-free part of $n + y$ is then $1 \bmod 4$. If $n_{0} + y \equiv 0 \bmod 8$, put $n := -y + 16$, so that $n \equiv n_{0} \bmod 8$ and $n + y = 16$. In either case
\begin{equation*}
n + x \equiv 2 \bmod 8, \qquad n + z \equiv 1 \bmod 4 \quad \text{and} \quad n + y \in S_{2},
\end{equation*}
so $n + \mathcal{H} \subset S_{2}$.
\end{proof}

\section{The qualitative conjecture}
\label{sec-the-qualitative-conjecture}

By Section~\ref{sec-admissibility}, a finite set $\mathcal{H}$ of integers can have $n + \mathcal{H} \subset \mathbb{B}$ for infinitely many $n$ only if it is admissible. The conjecture of this section is that admissibility is also sufficient. We show that, taken over all sets at once, the conjecture is equivalent to asking for a single $n$ for each admissible set, and we prove it for two families of sets by explicit constructions: sets of integers $d c^{2} + t$ with $d \ge 1$ in $\mathbb{B}$ and $t$ fixed, and sets of at most three integers. The second is a theorem of Hooley, for which we give an elementary proof. The quantitative form of the conjecture, an asymptotic formula for the number of such $n \le x$, is the subject of the rest of the paper.

Throughout the section, $\mathcal{H}$ is a finite set of $k \ge 1$ integers, and for $x \ge 1$ we write
\begin{equation*}
B_{\mathcal{H}}(x) := \#\{1 \le n \le x : n + \mathcal{H} \subset \mathbb{B}\},
\end{equation*}
so that $B(x) = B_{\{0\}}(x)$.

\begin{conjecture}
\label{conj-qualitative}
If $\mathcal{H}$ is admissible, then $n + \mathcal{H} \subset \mathbb{B}$ for infinitely many integers $n$.
\end{conjecture}

\subsection{A reduction and two known cases}
\label{subsec-a-reduction-and-two-known-cases}

The conjecture for every admissible set follows from its weakest form, a single $n$ for each admissible set.

\begin{proposition}
\label{prop-one-n-suffices}
Conjecture~\ref{conj-qualitative} holds for every admissible set if and only if every admissible set $\mathcal{H}$ has $n + \mathcal{H} \subset \mathbb{B}$ for at least one integer $n$.
\end{proposition}

The proof applies the second statement to a union of translates of $\mathcal{H}$, a larger set. It therefore gives nothing for sets of one fixed size $k \ge 4$: for these, we do not know whether a single $n$ for each admissible set of size $k$ implies infinitely many.

\begin{remark}
\label{rem-infinite-sets}
In this remark only, $\mathcal{H}$ is an infinite set of integers. Definition~\ref{def-admissible} applies to it word for word, and since $\mathcal{H}$ has only finitely many residues modulo each $q \ge 1$, it is admissible if and only if each of its finite subsets is. For infinite sets, however, admissibility is far from sufficient: an infinite admissible set can have $n + \mathcal{H} \subset \mathbb{B}$ for exactly one integer $n$, or for none.

Let $n_{1}, n_{2}, \ldots$ be the nonzero integers in some order. For each $j$ choose a prime $p_{j} \equiv 3 \bmod 4$ with $p_{j} > \max\{3, |n_{j}|\}$. Then $p_{j} - n_{j}$ is prime to $p_{j}$, so by Dirichlet's theorem on primes in arithmetic progressions there is a prime $r_{j}$ with
\begin{equation*}
r_{j} \equiv 1 \bmod 12 \qquad \text{and} \qquad r_{j} \equiv p_{j} - n_{j} \bmod p_{j}^{2},
\end{equation*}
which we may take larger than $|n_{j}|$ and than $r_{1}, \ldots, r_{j - 1}$. Let $\mathcal{H} := \{r_{1}, r_{2}, \ldots\}$. Every prime $r \equiv 1 \bmod 4$ is in $\mathbb{B}$, so $\mathcal{H} \subset \mathbb{B}$, and $\mathcal{H}$ is admissible. But every $n \ne 0$ is $n_{j}$ for some $j$, and then $n_{j} + r_{j}$ is positive and divisible by $p_{j}$ but not by $p_{j}^{2}$, so it is not in $\mathbb{B}$. Hence $n + \mathcal{H} \subset \mathbb{B}$ only for $n = 0$.

One more element removes that $n$ as well. Let $\mathcal{H}' := \mathcal{H} \cup \{-3\}$. By Lemma~\ref{lem-local-sets}, $\mathcal{H}' \subset S_{p}$ for every prime $p \ne 3$, since $-3 \equiv 1 \bmod 4$ and each $r_{j}$ is a prime that is $1 \bmod 4$, and $1 + \mathcal{H}' \subset S_{3}$, since $-2$ and each $r_{j} + 1$ are prime to $3$; so $\mathcal{H}'$ is admissible, by the definition of the sets $S_{p}$. But $-3 \notin \mathbb{B}$, so $n + \mathcal{H}' \subset \mathbb{B}$ for no integer $n$. We do not know which infinite sets $\mathcal{H}$ have $A + \mathcal{H} \subset \mathbb{B}$ for some infinite set $A$.
\end{remark}

The simplest admissible sets are those for which a suitable $n$ can be written down.

\begin{proposition}
\label{prop-translates-of-squares}
Let $d \ge 1$ be an element of $\mathbb{B}$ and $t$ an integer, and suppose that every element of $\mathcal{H}$ has the form $d c^{2} + t$ with $c$ an integer. Then $n + \mathcal{H} \subset \mathbb{B}$ for $n = d m^{2} - t$ and every integer $m$. In particular $\mathcal{H}$ is admissible, and $B_{\mathcal{H}}(x) \gg_{d, t} x^{1/2}$ for $x$ large enough in terms of $d$ and $t$.
\end{proposition}

For instance, $\{0, 1, 4, 9\}$ and $\{0, 2, 8, 18\}$ are admissible by the proposition, whereas $\{0, 1, 2, 3\}$ is not, by Example~\ref{ex-sets-that-are-not-admissible}. For sets of at most three integers no special form is needed.

\begin{theorem}[Hooley]
\label{thm-sets-of-three}
If $\mathcal{H}$ has at most three elements, then for every $\epsilon > 0$ we have
\begin{equation*}
B_{\mathcal{H}}(x) \gg_{\mathcal{H}, \epsilon} x^{1/2 - \epsilon}
\end{equation*}
for $x$ large enough in terms of $\mathcal{H}$ and $\epsilon$.
\end{theorem}

For $\mathcal{H} = \{0, 1\}$ much more is known: the upper bound of Rieger~\cite[Satz~2]{RIE1965} and the lower bound of Hooley~\cite[Theorem~2]{HOO1974} and Indlekofer~\cite[Satz]{IND1974}, all proved with sieves, show that $B_{\mathcal{H}}(x)$ has the order of magnitude $x/\log x$. Hooley also states the lower bound for every pair $\{0, h\}$, without proof, as we note in Section~\ref{sec-the-quantitative-conjecture}. An elementary argument gives less: Rieger~\cite[p.~216]{RIE1965} notes that
\begin{equation*}
(m - 1)^{2} + (2m)^{2} + 1 = (m + 1)^{2} + (2m - 1)^{2},
\end{equation*}
so that $B_{\{0, 1\}}(x) \gg x^{1/2}$.

Hooley~\cite{HOO1973b} proved that $n + \mathcal{H} \subset \mathbb{B}$ for infinitely many $n$ when $k = 3$, answering a question of Littlewood. He states no lower bound for $B_{\mathcal{H}}(x)$, although his argument gives one; the bound in Theorem~\ref{thm-sets-of-three} comes from our own proof, which we give in Subsection~\ref{subsec-proofs-of-the-reduction-and-of-the-known-cases}. Hooley writes
\begin{equation*}
n = u^{2} + v^{2} \qquad \text{and} \qquad n + a = (u + 1)^{2} + (v - 1)^{2}
\end{equation*}
for a difference $a$ that is even, and is left with representing an integer by an indefinite ternary quadratic form, for which he appeals to the theory of such forms. In our proof, with $a$ an odd difference and $c$ the other, we write
\begin{equation*}
n + a = (u + 1)^{2} + v^{2} \qquad \text{and} \qquad n + c = (v - 1)^{2} + w^{2},
\end{equation*}
which leaves $w$ free and needs nothing about quadratic forms.

This one-parameter family gives $B_{\mathcal{H}}(x) \gg_{\mathcal{H}} x^{1/4}$. Letting the representation of $n + c$ vary instead, and counting such representations through a congruence, raises the exponent to $1/2 - \epsilon$. Since $n = u^{2} + v^{2}$ with $u$ fixed, at most $\sqrt{x} + 1$ integers $n \le x$ arise in this way, so the method cannot give more than $x^{1/2}$.

For $\mathcal{H} = \{0, 1, 2\}$ the construction gives, for every integer~$t$,
\begin{equation*}
(2t(t + 1))^{2}, \qquad (2t(t + 1))^{2} + 1^{2}, \qquad (2t(t + 1) - 1)^{2} + (2t + 1)^{2},
\end{equation*}
three consecutive integers: $0, 1, 2$ for $t = 0$, then $16, 17, 18$ for $t = 1$ and $144, 145, 146$ for $t = 2$. Cochrane and Dressler~\cite{CD1987} begin with a simpler observation: if $n - 1$, $n$ and $n + 1$ belong to $\mathbb{B}$, then so do
\begin{equation*}
n^{2} - 1 = (n - 1)(n + 1), \qquad n^{2} = n^{2} + 0^{2}, \qquad n^{2} + 1 = n^{2} + 1^{2},
\end{equation*}
since a product of two sums of two squares is a sum of two squares. So the seed $8, 9, 10$ gives $80, 81, 82$, then $6560, 6561, 6562$, and so on. Cochrane and Dressler also give other explicit families. Our family of consecutive triples, with $t = r - 1$ in their notation, is in Choudhry and Maji~\cite[Section~3.1]{CM2024}, who give explicit families for every set of three integers~\cite[Theorem~1]{CM2024}, though without counting them; we have not found an elementary proof of the bound of Theorem~\ref{thm-sets-of-three} in the literature.

The problem is older than these papers. In 1902 a question in the Educational Times asked for a rule giving all triples of consecutive integers that are sums of two squares. In the first of the three solutions the journal names, H.~M. Taylor~\cite{TTC1902} writes the triple as
\begin{equation*}
(2u)^{2} + (2v)^{2}, \qquad (2u + a)^{2} + (2v + a')^{2}, \qquad (2u + c)^{2} + (2v + c')^{2},
\end{equation*}
so that the conditions become two linear equations in $u$ and $v$. He observes that, when $a + a'$, $c$ and $c'$ are odd, these equations have an integer solution whenever $ac' - a'c = \pm 1$, which is the method of Choudhry and Maji, who take shifts of determinant $1$ or $2$~\cite[Section~2]{CM2024}. With $c = 1$ and $c' = -1$ he obtains, for every integer $m$, the family
\begin{equation*}
2(m^{2} + m)^{2}, \qquad (m^{2} + 2m)^{2} + (m^{2} - 1)^{2}, \qquad (m^{2} + m + 1)^{2} + (m^{2} + m - 1)^{2}.
\end{equation*}
Dickson~\cite[p.~252]{DIC1920} records this family from the solutions, under 1903, the year of the volume that reprints them. The same determinant appears in a characterization of Ska{\l}ba~\cite[Theorem]{SKA2025}: a positive integer $n$ has $n - 2$ and $n + 2$ both in $\mathbb{B}$ if and only if $n = a^{2} + a'^{2} + c^{2} + c'^{2}$ for some integers with $ac' - a'c = 1$. Ska{\l}ba derives further families of triples from it, through Pell equations~\cite[Corollaries~1 and~2]{SKA2025}.

Since $n = (2t(t + 1))^{2}$ is a square, $n + 4 = n + 2^{2}$ is in $\mathbb{B}$ as well, so the family gives $n + \{0, 1, 2, 4\} \subset \mathbb{B}$, as Choudhry and Maji observe~\cite[Section~3.2]{CM2024}; the number of these $n \le x$ is $\gg x^{1/4}$. They also find infinitely many $n$ with $n + \{0, 1, 2, 4, 5\} \subset \mathbb{B}$, and infinitely many with $n + \{0, 4, 8, 12, 16\} \subset \mathbb{B}$~\cite[Theorems~4 and~5]{CM2024}. Neither set is of the form of Proposition~\ref{prop-translates-of-squares}. Their $n$ come from the solutions of Pell equations, so they grow exponentially, and only $O(\log x)$ of them are at most $x$.

The exponent $1/2 - \epsilon$ is not the best known. In an unrefereed preprint, whose proof we have not checked, Iyer and Claude~\cite[Theorem~1.1 and Corollary~1.2]{IC2026} prove
\begin{equation*}
B_{\mathcal{H}}(x) \gg_{\mathcal{H}, \delta} x^{1/2 + \delta}
\end{equation*}
for every set $\mathcal{H}$ of three integers and every $\delta < 25/278$. Two of the three integers are made sums of two squares by an identity, and the third runs through the values of quadratic polynomials, which they count with spectral methods: the method of Duke, Friedlander and Iwaniec, the large sieve inequalities of Deshouillers and Iwaniec and of Pascadi, and the bound of Kim and Sarnak toward Selberg's eigenvalue conjecture. Even that exponent is presumably far from the truth: the sieve gives upper bounds of order $x/(\log x)^{3/2}$~\cite{CD1987,NOW2005}, and that is the order expected.

Cochrane and Dressler note that, by congruences modulo $8$ and modulo $9$, every integer $n$ with $n + \{0, 1, 2\} \subset \mathbb{B}$ is $0$, $8$ or $16$ modulo $72$; in the language of Section~\ref{sec-admissibility}, these are the residues of the $n$ with $n + \{0, 1, 2\} \subset S_{2} \cap S_{3}$. Theorem~\ref{thm-sets-of-three} also gives a second proof that every set of at most three integers is admissible (Corollary~\ref{cor-small-sets}), since a single $n$ with $n + \mathcal{H} \subset \mathbb{B}$ makes $\mathcal{H}$ admissible.

\subsection{Proofs of the reduction and of the known cases}
\label{subsec-proofs-of-the-reduction-and-of-the-known-cases}

Both constructions rest on the fact that $\mathbb{B}$ is closed under multiplication. The identity behind it is old: Diophantus used it in effect, and Leonardo Pisano proved it in his Liber Quadratorum of 1225~\cite[pp.~225--226]{DIC1920}.

\begin{lemma}
\label{lem-products}
If $m$ and $m'$ belong to $\mathbb{B}$, then so does $m m'$. In particular $2 \mathbb{B} \subset \mathbb{B}$.
\end{lemma}

\begin{proof}
If $m = u^{2} + v^{2}$ and $m' = u'^{2} + v'^{2}$, then
\begin{equation*}
m m' = (u u' - v v')^{2} + (u v' + v u')^{2},
\end{equation*}
and $2 = 1^{2} + 1^{2}$.
\end{proof}

The larger family of solutions for three integers needs two counts: of coprime pairs in a box, and of representations of an integer as a sum of two squares.

\begin{lemma}
\label{lem-coprime-pairs}
Let $A \ge 1$ be an integer. For $Y \ge 1$, the number of pairs of integers $(r, t)$ with
\begin{equation*}
Y < r \le 2Y, \qquad 1 \le t \le Y/A, \qquad r \text{ odd}, \qquad t \text{ even}, \qquad \gcd(r, t) = 1
\end{equation*}
is
\begin{equation*}
\frac{2Y^{2}}{\pi^{2} A} + O(Y \log(2Y)).
\end{equation*}
\end{lemma}

\begin{proof}
A common divisor of $r$ and $t$ is odd, since $r$ is. For odd $j$, the odd multiples of $j$ form one residue class modulo $2j$, and so do the even ones; so there are $Y/(2j) + O(1)$ odd multiples of $j$ in $(Y, 2Y]$ and $Y/(2Aj) + O(1)$ even multiples of $j$ in $[1, Y/A]$. By M\"obius inversion, with $\mu$ the M\"obius function, the number of pairs is
\begin{equation*}
\sum_{\substack{j \, \le \, Y/A \\ j \text{ odd}}} \mu(j) \left(\frac{Y}{2j} + O(1)\right) \left(\frac{Y}{2Aj} + O(1)\right) = \frac{Y^{2}}{4A} \sum_{j \text{ odd}} \frac{\mu(j)}{j^{2}} + O(Y \log(2Y)),
\end{equation*}
where the tail $j > Y/A$ of the series contributes $O(Y)$. The series is
\begin{equation*}
\prod_{p \, > \, 2} \left(1 - \frac{1}{p^{2}}\right) = \frac{6}{\pi^{2}} \cdot \frac{4}{3} = \frac{8}{\pi^{2}}.
\end{equation*}
\end{proof}

\begin{lemma}
\label{lem-r-two-bound}
For an integer $N \ge 1$, let $r(N)$ be the number of pairs of integers $(f, g)$ with $f^{2} + g^{2} = N$. Then $r(N) \ll_{\delta} N^{\delta}$ for every $\delta > 0$.
\end{lemma}

\begin{proof}
The ring $\mathbb{Z}[i]$ is Euclidean for the norm $z \bar{z}$, and so has unique factorization. A rational prime $p$ is either a Gaussian prime, or the product $\pi \bar{\pi}$ of two conjugate Gaussian primes, which are not associates when $p$ is odd, or, when $p = 2$, an associate of $(1 + i)^{2}$. Let $f + ig$ have norm $N$, and let $p^{e} \parallel N$. In the factorization of $f + ig$, the exponents of the Gaussian primes dividing $p$ are determined by $e$, except when $p = \pi \bar{\pi}$ with $p$ odd, where the exponents of $\pi$ and $\bar{\pi}$ have sum $e$, which allows $e + 1$ choices. So, up to the four units, $f + ig$ is one of at most
\begin{equation*}
\prod_{p^{e} \, \parallel \, N} (e + 1)
\end{equation*}
Gaussian integers, which is the number of divisors of $N$; so $r(N)$ is at most four times that number. By the upper bound in the proof of~\cite[Theorem~I.5.4, (5.2)]{TEN2015}, taken with $\epsilon = 1$ there, the number of divisors of $N$ is less than
\begin{equation*}
N^{(1 + \log 2)/\log \log N}
\end{equation*}
for all large enough $N$. The exponent tends to $0$, so it is at most $\delta$ once $N$ is large enough in terms of $\delta$, and the finitely many smaller $N$ go into the implied constant. So the number of divisors of $N$ is $\ll_{\delta} N^{\delta}$.
\end{proof}

The reduction enlarges $\mathcal{H}$ by translates, spaced so that the local conditions at the finitely many primes that matter are kept.

\begin{proof}[Proof of Proposition~\ref{prop-one-n-suffices}]
If Conjecture~\ref{conj-qualitative} holds for $\mathcal{H}$, then certainly some $n$ has $n + \mathcal{H} \subset \mathbb{B}$. Conversely, suppose that every admissible set has such an $n$, let $\mathcal{H}$ be admissible, and let $J \ge 1$ be an integer. Let $P$ be the set consisting of $2$ and the primes $p \equiv 3 \bmod 4$ with $p \le (J + 1)k/2$. For each $p \in P$, Theorem~\ref{thm-admissibility-test} gives an integer $n_{p}$ with $n_{p} + \mathcal{H} \subset S_{p} \setminus \{0\}$; let $E_{p}$ be the exponent of Lemma~\ref{lem-a-residue-class-in-the-local-set}, with $n_{0} = n_{p}$. Let $M > \max \mathcal{H} - \min \mathcal{H}$ be an integer divisible by $p^{E_{p}}$ for every $p \in P$, and let
\begin{equation*}
\mathcal{H}' := \bigcup_{j \, = \, 0}^{J} (jM + \mathcal{H}).
\end{equation*}
The translates are disjoint, since $M$ exceeds the diameter of $\mathcal{H}$, so $\mathcal{H}'$ has $(J + 1)k$ elements.

We show that $\mathcal{H}'$ is admissible. Let $p \in P$, $h \in \mathcal{H}$ and $0 \le j \le J$. Since $p^{E_{p}}$ divides $jM$, Lemma~\ref{lem-a-residue-class-in-the-local-set} gives $n_{p} + jM + h \in S_{p}$. Hence $n_{p} + \mathcal{H}' \subset S_{p}$, and $\mathcal{H}'$ is admissible at $p$ by Theorem~\ref{thm-admissibility-test}. As $P$ contains $2$ and every prime $p \equiv 3 \bmod 4$ with $p \le (J + 1)k/2$, Corollary~\ref{cor-small-sets} shows that $\mathcal{H}'$ is admissible.

By hypothesis there is an integer $n$ with $n + \mathcal{H}' \subset \mathbb{B}$, that is, with
\begin{equation*}
(n + jM) + \mathcal{H} \subset \mathbb{B} \quad \text{for} \quad 0 \le j \le J.
\end{equation*}
These are $J + 1$ distinct integers $n + jM$, and $J$ was arbitrary; so $n + \mathcal{H} \subset \mathbb{B}$ for infinitely many~$n$.
\end{proof}

For translates of squares the integer $n$ is explicit.

\begin{proof}[Proof of Proposition~\ref{prop-translates-of-squares}]
Let $n := d m^{2} - t$ and $h = d c^{2} + t \in \mathcal{H}$. Then $n + h = d(m^{2} + c^{2})$, which belongs to $\mathbb{B}$ by Lemma~\ref{lem-products}, since $d$ does. So $n + \mathcal{H} \subset \mathbb{B}$, and $\mathcal{H}$ is admissible, as noted after Definition~\ref{def-admissible}. Distinct $m \ge 1$ give distinct $n$, and $1 \le n \le x$ when
\begin{equation*}
\sqrt{\frac{1 + |t|}{d}} \le m \le \sqrt{\frac{x + t}{d}},
\end{equation*}
which holds for $\gg_{d, t} x^{1/2}$ integers $m$ once $x$ is large enough in terms of $d$ and $t$.
\end{proof}

For sets of three integers we first reduce to a normal form, by three operations, each of which preserves the lower bound to be proved. We then construct a family of solutions with one free variable, which proves Hooley's theorem with the exponent $1/4$, and finally a larger family, in which the representation of the third element varies.

\begin{proof}[Proof of Theorem~\ref{thm-sets-of-three}]
For a finite set $\mathcal{H}$, let $T(\mathcal{H})$ be the set of integers $n$ with $n + \mathcal{H} \subset \mathbb{B}$. Since $\mathbb{B}$ has no negative elements, every $n \in T(\mathcal{H})$ has $n \ge -\min \mathcal{H}$, so at most $1 + |\min \mathcal{H}|$ elements $n$ of $T(\mathcal{H})$ with $|n| \le x$ lie outside $[1, x]$. It therefore suffices to show that
\begin{equation*}
\#\{n \in T(\mathcal{H}) : |n| \le x\} \gg_{\mathcal{H}, \theta} x^{\theta}
\end{equation*}
for $x$ large enough in terms of $\mathcal{H}$ and $\theta$, for every $\theta$ with $0 < \theta < 1/2$; for a given $\theta$, call this property (P$_{\theta}$). As $x^{\theta} \to \infty$, the bounded number of elements outside $[1, x]$ does not matter.

\proofstep{Reduction}
If $\mathcal{H} \subset \mathcal{H}_{1}$, then $T(\mathcal{H}_{1}) \subset T(\mathcal{H})$, so (P$_{\theta}$) for $\mathcal{H}_{1}$ gives (P$_{\theta}$) for $\mathcal{H}$; as every set of at most three integers lies in a set of exactly three, we may suppose that $k = 3$. For an integer $s$, we have $T(s + \mathcal{H}) = T(\mathcal{H}) - s$, so (P$_{\theta}$) is unchanged by translation, and we may suppose that $\mathcal{H} = \{0, a, c\}$ with $a$ and $c$ distinct and positive. If $a$ and $c$ are both even, then
\begin{equation*}
\mathcal{H} = 2\mathcal{H}' \quad \text{with} \quad \mathcal{H}' := \{0, a/2, c/2\},
\end{equation*}
and $2 T(\mathcal{H}') \subset T(\mathcal{H})$ by Lemma~\ref{lem-products}, so (P$_{\theta}$) for $\mathcal{H}'$ gives (P$_{\theta}$) for $\mathcal{H}$. As $\max\{a, c\}$ halves at each such step, after finitely many steps one of $a$ and $c$ is odd; interchanging them if necessary, we may suppose that $a$ is odd.

\proofstep{A family with one free variable}
Put $u := (a - 1)/2$, an integer. For every integer $w$ with
\begin{equation*}
w \equiv u^{2} + c - 1 \bmod 2,
\end{equation*}
put
\begin{equation*}
v := \frac{w^{2} + 1 - u^{2} - c}{2} \qquad \text{and} \qquad n := u^{2} + v^{2},
\end{equation*}
both integers. Since $2u + 1 = a$ and $2v - 1 = w^{2} - u^{2} - c$, we have
\begin{equation*}
n = u^{2} + v^{2}, \qquad n + a = (u + 1)^{2} + v^{2}, \qquad n + c = (v - 1)^{2} + w^{2},
\end{equation*}
so $n \in T(\mathcal{H})$. As $w \to \infty$ through these integers, $v$ is eventually positive and increasing, and
\begin{equation*}
n = \frac{w^{4}}{4} + O_{\mathcal{H}}(w^{2}).
\end{equation*}
So for $w$ larger than some $w_{0}(\mathcal{H})$ the integers $n$ are distinct and satisfy $0 < n \le w^{4}$, and the $w$ of the right parity in $(w_{0}, x^{1/4}]$ give $\gg_{\mathcal{H}} x^{1/4}$ distinct elements of $T(\mathcal{H})$ with $|n| \le x$, once $x$ is large enough in terms of $\mathcal{H}$. This is (P$_{1/4}$), and proves Hooley's theorem.

\proofstep{A larger family}
Put $C := u^{2} + c$, a positive integer, so that $n + c = v^{2} + C$ for $n = u^{2} + v^{2}$. Instead of $(v - 1)^{2} + w^{2}$, we now seek many representations
\begin{equation*}
v^{2} + C = f^{2} + g^{2}.
\end{equation*}
Put $A := \max\{4, \lceil 2\sqrt{C} \rceil\}$, an integer with $A^{2} \ge 4C$ that depends only on $\mathcal{H}$, and let $Y$ be a large integer. Let $\mathcal{P}(Y)$ be the set of pairs $(r, t)$ of Lemma~\ref{lem-coprime-pairs}, of which there are $\gg_{A} Y^{2}$, and for $(r, t) \in \mathcal{P}(Y)$ put $d := r^{2} - C t^{2}$. Then $d$ is odd, and $\gcd(d, t) = 1$, since a prime dividing both $d$ and $t$ would divide $r$. Moreover $C t^{2} \le C Y^{2}/A^{2} \le Y^{2}/4$, which gives
\begin{equation*}
\tfrac{3}{4} Y^{2} < d \le 4 Y^{2}.
\end{equation*}
As $d$ is odd and prime to $t$, there is a unique integer $g$ with $d \le g < 3d$ and
\begin{equation*}
g t \equiv -r \bmod d \qquad \text{and} \qquad g \equiv C + 1 \bmod 2.
\end{equation*}
Then $g^{2} t^{2} \equiv r^{2} \equiv C t^{2} \bmod d$, so $d$ divides $g^{2} - C$, which is odd. So $q := (g^{2} - C)/d$ is an odd integer, and $0 < q < 9d$ once $Y$ is large enough that $d^{2} > C$. Put
\begin{equation*}
v := \frac{d + q}{2} \qquad \text{and} \qquad f := \frac{q - d}{2}.
\end{equation*}
These are integers, with
\begin{equation*}
0 < v < 5d \le 20 Y^{2} \qquad \text{and} \qquad v^{2} - f^{2} = dq = g^{2} - C.
\end{equation*}
With $n = u^{2} + v^{2}$, we have
\begin{equation*}
n = u^{2} + v^{2}, \qquad n + a = (u + 1)^{2} + v^{2}, \qquad n + c = f^{2} + g^{2},
\end{equation*}
so $n \in T(\mathcal{H})$.

\proofstep{Counting the larger family}
If $(r, t)$ and $(r', t')$ in $\mathcal{P}(Y)$ give the same triple $(v, f, g)$, then they give the same $d = v - f$, and the congruences for $g$ give
\begin{equation*}
r t' - r' t \equiv -g t t' + g t' t = 0 \bmod d.
\end{equation*}
Both $r t'$ and $r' t$ lie in $(0, 2Y^{2}/A]$, and $2Y^{2}/A \le Y^{2}/2 < d$; so $r t' = r' t$, and as the fractions $r/t$ and $r'/t'$ are in lowest terms, $(r, t) = (r', t')$. So $\mathcal{P}(Y)$ gives $\gg_{A} Y^{2}$ distinct triples.

It remains to pass from triples to integers $n$. For each $v$ there are at most $r(v^{2} + C)$ triples, and $v^{2} + C \le 400 Y^{4} + C$; so, by Lemma~\ref{lem-r-two-bound} with $\delta = 1/2 - \theta$, the triples have $\gg_{\mathcal{H}, \theta} Y^{4\theta}$ distinct values of $v$. Distinct positive $v$ give distinct $n = u^{2} + v^{2}$. Take $Y := \lfloor x^{1/4}/5 \rfloor$; then
\begin{equation*}
0 < n < u^{2} + 400 Y^{4} \le u^{2} + \tfrac{16}{25} x \le x
\end{equation*}
for $x$ large enough in terms of $\mathcal{H}$, and we obtain $\gg_{\mathcal{H}, \theta} x^{\theta}$ distinct elements of $T(\mathcal{H})$ in $[1, x]$. This is (P$_{\theta}$) for every $\theta$ with $0 < \theta < 1/2$. With $\theta = 1/2 - \epsilon$ it proves the theorem for $\epsilon < 1/2$, and for $\epsilon \ge 1/2$ the case $\epsilon = 1/4$ gives more.
\end{proof}

\section{The counting function}
\label{sec-the-counting-function}

In this section we prove an integral formula for $B(x)$ with a remainder of the size familiar from the prime number theorem, deduce Landau's asymptotic expansion from it, and define the density $\rho(t)$ of $\mathbb{B}$ near $t$, which the conjectures of this paper are built on. The main results are Proposition~\ref{prop-integral-formula-for-b} and its Corollaries~\ref{cor-landau-expansion} and~\ref{cor-properties-of-rho}; they are stated first, and proved in Subsection~\ref{subsec-proofs-of-the-main-results} after the lemmas they need. Subsection~\ref{subsec-the-main-results} also gives the remainder under the Riemann hypothesis for $\zeta$ and $L(s, \chi)$ (Proposition~\ref{prop-integral-formula-under-rh}), and a conjecture on its sign and size (Conjecture~\ref{conj-a-bias-at-one-half}).

Since $B(x)$ counts the positive integers $n \le x$ in $\mathbb{B}$, the element $0$ of $\mathbb{B}$ plays no part here. We write
\begin{equation*}
K := \frac{1}{\sqrt{2}} \prod_{p \, \equiv \, 3 \bmod 4} \left(1 - \frac{1}{p^{2}}\right)^{-1/2} \qquad (= 0.7642236535\ldots)
\end{equation*}
for the Landau--Ramanujan constant.

\subsection{The main results}
\label{subsec-the-main-results}

The integral formula comes first, and both corollaries are deduced from it. Its integrand is the function defined for $0 < t < 1/2$ by
\begin{equation}
\label{eq-definition-of-g}
g(t) := \frac{\sqrt{-t \zeta(1 - t) L(1 - t, \chi)}}{\pi (1 - t) \sqrt{t (1 - 2^{t - 1})}} \prod_{p \, \equiv \, 3 \bmod 4} \left(1 - p^{2t - 2}\right)^{-1/2},
\end{equation}
where the quantities under the square roots are positive and the roots are taken positive.

\begin{proposition}
\label{prop-integral-formula-for-b}
There is a constant $c > 0$ such that, for $x \ge 2$,
\begin{equation}
\label{eq-integral-formula-for-b}
B(x) = \int_{0}^{1/2} x^{1 - t} g(t) \, dt + O\left(x e^{-c \sqrt{\log x}}\right),
\end{equation}
with $g$ as in \eqref{eq-definition-of-g}.
\end{proposition}

The formula, with the integral taken over $0 \le t \le 1/3$ only, is set as an exercise, with the hint to use the Selberg--Delange method, in Tenenbaum's book~\cite[Exercise~240, p.~393]{TEN2015}. David, Devin, Nam and Schlitt~\cite[Theorem~2.1]{DDNS2022} proved it with the integral taken over $0 \le t \le 1/2 - \epsilon$ only, for any fixed $\epsilon \in (0, 1/2)$; they observed that the remainder becomes $O_{\epsilon}(x^{1/2 + \epsilon})$ under the Riemann hypothesis for $\zeta$ and $L(s, \chi)$, and compared the formula numerically with Landau's expansion~\cite[Table~2]{DDNS2022}.

We give a complete proof in Subsection~\ref{subsec-proofs-of-the-main-results}. In Subsection~\ref{subsec-the-dirichlet-series-of-b} we prove the positivity claimed in the definition of $g$ (Lemma~\ref{lem-the-function-g}), and show moreover that $\sqrt{t} \, g(t)$ extends to an analytic function on a neighborhood of $[0, 1/3]$ and that $g(t) \ll (1 - 2t)^{-1/4}$ near $1/2$; in particular $g(t) \ll t^{-1/2}$ near $0$, and the integral in \eqref{eq-integral-formula-for-b}, improper at both ends, converges.

For large $x$ the factor $x^{1 - t}$ concentrates the integral in \eqref{eq-integral-formula-for-b} near $t = 0$, so expanding $\sqrt{t} \, g(t)$ in powers of $t$ and integrating term by term gives an expansion of $B(x)$ in powers of $1/\log x$.

\begin{corollary}[Landau's expansion]
\label{cor-landau-expansion}
Let $\phi$ be the analytic continuation of $\sqrt{t} \, g(t)$ to a neighborhood of $[0, 1/3]$, and put
\begin{equation*}
a_{n} := \frac{\phi^{(n)}(0)}{n!}, \qquad c_{n} := \Gamma(n + 1/2) a_{n}.
\end{equation*}
For every integer $N \ge 0$ and every $x \ge 3$,
\begin{equation}
\label{eq-landau-expansion}
B(x) = \frac{x}{\sqrt{\log x}} \left(\sum_{n \, = \, 0}^{N - 1} \frac{c_{n}}{(\log x)^{n}} + O_{N}\left(\frac{1}{(\log x)^{N}}\right)\right).
\end{equation}
Moreover $c_{0} = K$ and $c_{1} = K(1 + \beta)/2$, where
\begin{equation}
\label{eq-definition-of-beta}
\beta := \frac{1}{2} \left(\log 2 - \gamma - \frac{L'(1, \chi)}{L(1, \chi)} + 2 \sum_{p \, \equiv \, 3 \bmod 4} \frac{\log p}{p^{2} - 1}\right) \qquad (= 0.16389\ldots).
\end{equation}
\end{corollary}

The case $N = 1$ gives Landau's theorem $B(x) \sim K x/\sqrt{\log x}$~\cite{LAN1908}. Dickson's account of the paper records only this limit~\cite[p.~254]{DIC1920}; Landau's method gives the whole expansion, which was folklore until Serre wrote down a proof~\cite[Section~1]{BM2025}. Shanks~\cite{SHA1964} computed the ratio $c_{1}/c_{0} = (1 + \beta)/2 = 0.581948659\ldots$ of the first two coefficients. Eriksson and Gustafsson~\cite{EG2018} derived the expansion from Perron's formula, with the remainder estimated under the Riemann hypothesis for $\zeta$ and $L(s, \chi)$, and computed $c_{n}$ numerically for $n \le 15$~\cite[Table~2.2]{EG2018}; for instance $c_{2} = 0.98661\ldots$ and $c_{3} = 3.72535\ldots$. Their table shows the coefficients growing quickly ($c_{15}$ exceeds $3 \cdot 10^{14}$), so in computations \eqref{eq-integral-formula-for-b} is preferable to a truncation of \eqref{eq-landau-expansion}.

Differentiating the main term of \eqref{eq-integral-formula-for-b} with respect to $x$ suggests the following definition.

\begin{definition}
\label{def-density-of-s}
For $t > 1$, the \emph{density of $\mathbb{B}$ near $t$} is
\begin{equation}
\label{eq-definition-of-rho}
\rho(t) := \int_{0}^{1/2} (1 - u) t^{-u} g(u) \, du,
\end{equation}
with $g$ as in \eqref{eq-definition-of-g}.
\end{definition}

The integral converges at both ends, by the bounds for $g$ noted after Proposition~\ref{prop-integral-formula-for-b}. The properties of $\rho$ follow from Proposition~\ref{prop-integral-formula-for-b} and Corollary~\ref{cor-landau-expansion}: the integral of $\rho$ recovers $B(x)$ with the same remainder, and $\rho$ has an expansion in powers of $1/\log t$ like that of $B(x)/x$, with its own coefficients.

\begin{corollary}
\label{cor-properties-of-rho}
(i) The function $\rho$ is infinitely differentiable, positive and decreasing on $(1, \infty)$.

(ii) There is a constant $c > 0$ such that, for $x \ge 2$,
\begin{equation*}
B(x) = \int_{2}^{x} \rho(t) \, dt + O\left(x e^{-c \sqrt{\log x}}\right).
\end{equation*}

(iii) For every integer $N \ge 0$ and every $t \ge 3$,
\begin{equation*}
\rho(t) = \frac{1}{\sqrt{\log t}} \left(\sum_{n \, = \, 0}^{N - 1} \frac{d_{n}}{(\log t)^{n}} + O_{N}\left(\frac{1}{(\log t)^{N}}\right)\right), \qquad d_{n} := \Gamma(n + 1/2)(a_{n} - a_{n - 1}),
\end{equation*}
with $a_{n}$ as in Corollary~\ref{cor-landau-expansion} and $a_{-1} := 0$. In particular $d_{0} = K$ and $d_{1} = K\beta/2$, with $\beta$ as in \eqref{eq-definition-of-beta}, so that
\begin{equation}
\label{eq-rho-against-b-over-x}
\begin{split}
\rho(x) & = \frac{K}{\sqrt{\log x}} \left(1 + \frac{\beta}{2 \log x} + O\left(\frac{1}{(\log x)^{2}}\right)\right), \\
\frac{B(x)}{x} & = \frac{K}{\sqrt{\log x}} \left(1 + \frac{1 + \beta}{2 \log x} + O\left(\frac{1}{(\log x)^{2}}\right)\right).
\end{split}
\end{equation}
\end{corollary}

The two expansions in \eqref{eq-rho-against-b-over-x} differ in their second terms by $1/(2 \log x)$, just as the density $1/\log x$ of the primes near $x$ differs in its second term, by $1/\log x$, from their mean density up to $x$: if $\pi(x)$ is the number of primes up to $x$, then
\begin{equation*}
\frac{\pi(x)}{x} = \frac{1}{\log x} \left(1 + \frac{1}{\log x} + \cdots\right).
\end{equation*}
In place of $\rho(x)$, Freiberg, Kurlberg and Rosenzweig~\cite{FKR2017} used $(B(x) + 1)/x$, since they count $n = 0$; the two differ at relative order $1/\log x$, but the main terms built from them agree to that order, as we show in Section~\ref{sec-the-quantitative-conjecture}.

The density $\rho$ corrects a conjecture of Ramanujan. Led by the analogy with the prime number theorem~\cite[Section~4.7]{HAR1940}, he asserted that
\begin{equation*}
B(x) = K \int_{2}^{x} \frac{dt}{\sqrt{\log t}} + \theta(x),
\end{equation*}
with $\theta(x)$ very small compared with the integral~\cite[Section~4.4]{HAR1940}; in effect, that $K/\sqrt{\log t}$ is the density of $\mathbb{B}$ near $t$. In a second letter he gave the order of $\theta(x)$ as $\sqrt{x/\log x}$~\cite[Section~1]{BM2025}. By~\eqref{eq-rho-against-b-over-x} that density is right to leading order but not at relative order $1/\log t$: it has no term $K\beta/(2 (\log t)^{3/2})$, and $\beta \ne 0$. So Ramanujan's integral and $K x/\sqrt{\log x}$ differ from $B(x)$ by
\begin{equation*}
\left(\frac{K\beta}{2} + o(1)\right) \frac{x}{(\log x)^{3/2}} \qquad \text{and} \qquad \left(\frac{K(1 + \beta)}{2} + o(1)\right) \frac{x}{(\log x)^{3/2}}
\end{equation*}
respectively: errors of the same order, the first with the smaller constant. Stanley~\cite{STA1928} first asserted that Ramanujan's claim is false, but her paper contains errors, as Shanks noted~\cite[Section~2]{SHA1964}; Shanks also showed that Ramanujan's integral is the better of the two approximations. Berndt and Moree give the history and a new proof of Shanks' theorem~\cite[Theorem~4.10]{BM2025}. By Corollary~\ref{cor-properties-of-rho}(ii), the integral of $\rho$ approximates $B(x)$ beyond every power of $1/\log x$.

We stress that $\rho$ is a smooth model of the distribution of $\mathbb{B}$: Corollary~\ref{cor-properties-of-rho} says nothing about $B(t + y) - B(t)$ when $y \le t^{\delta}$ for a fixed $\delta < 1$, since its remainder is then larger than the expected count. For such intervals, the Selberg or Brun sieve gives
\begin{equation*}
B(x + y) - B(x) \ll_{\epsilon} \frac{y}{\sqrt{\log x}} \qquad (x^{\epsilon} < y < x)
\end{equation*}
for every fixed $\epsilon \in (0, 1)$ and $x$ large enough in terms of $\epsilon$, as Hooley remarks~\cite[Section~1]{HOO1974}. In the same paper~\cite[Theorem~1]{HOO1974}, Hooley proved the matching lower bound for $x^{\Theta} < y < x$, for any fixed $\Theta$ with $12/37 < \Theta < 1$, with the implied constant and the threshold for $x$ depending on $\Theta$.

For almost all starting points much shorter intervals will do: if $y \le x$ and $y/\sqrt{\log x} \to \infty$, then the number of elements of $\mathbb{B}$ in $[m, m + y)$ is of order $y/\sqrt{\log x}$ for all positive integers $m \le x$ outside a set of $o(x)$ exceptions~\cite[Theorem]{HOO1994}. The exceptions cannot be removed, and the order of magnitude cannot be sharpened to an asymptotic formula for every $m$. Balog and Wooley~\cite[Theorem~1]{BW2000} showed that for every fixed $\lambda > 0$ there are arbitrarily large $x$ for which the interval $(x, x + (\log x)^{\lambda}]$ contains more than $F_{+}(\lambda) + o(1)$ times the expected number $K (\log x)^{\lambda}/\sqrt{\log x}$ of elements of $\mathbb{B}$, and arbitrarily large $x$ for which it contains fewer than $F_{-}(\lambda) + o(1)$ times that number, where $0 \le F_{-}(\lambda) < 1 < F_{+}(\lambda)$ are the functions of the half-dimensional sieve~\cite[(1.4)--(1.6)]{BW2000}. Since $F_{-}(\lambda) = 0$ for $\lambda \le 1$, for $1/2 < \lambda \le 1$ there is not even a lower bound of the expected order for every $x$.

The definition of $\rho$ involves a choice, the endpoint $1/2$ of the integral, and since the conjectures of this paper are built on $\rho$, we record how much that choice matters.

\begin{remark}
\label{rem-the-endpoint}
The endpoint $1/2$ in \eqref{eq-integral-formula-for-b} and \eqref{eq-definition-of-rho} is the largest possible, since $1/2$ is where the product in \eqref{eq-definition-of-g} diverges. For $\theta \in (0, 1/2]$ and $t > 1$ put
\begin{equation*}
\rho_{\theta}(t) := \int_{0}^{\theta} (1 - u) t^{-u} g(u) \, du,
\end{equation*}
so that $\rho = \rho_{1/2}$.

(a) For $0 < \theta < 1/2$, Corollary~\ref{cor-properties-of-rho}(ii) and~\eqref{eq-integral-formula-for-b} remain true with $1/2$ replaced by $\theta$ and $\rho$ by $\rho_{\theta}$, the implied constants then depending on $\theta$. The formula of David, Devin, Nam and Schlitt quoted after Proposition~\ref{prop-integral-formula-for-b} is the case $\theta = 1/2 - \epsilon$, with $0 < \epsilon < 1/2$.

(b) The difference satisfies $\rho(t) - \rho_{\theta}(t) \ll t^{-\theta}$, so $\rho_{\theta}$ has the expansion of Corollary~\ref{cor-properties-of-rho}(iii), with the same coefficients $d_{n}$ and with $O_{\theta, N}$ in place of $O_{N}$.

(c) For $0 < \theta < \theta' \le 1/2$,
\begin{equation*}
\rho_{\theta'}(t) - \rho_{\theta}(t) \sim \frac{(1 - \theta) g(\theta)}{t^{\theta} \log t} \qquad (t \to \infty).
\end{equation*}

Thus, within this family, the choice of the endpoint changes $\rho$ only by a power saving, which its expansion in powers of $1/\log t$ does not see. The saving is one-sided, however: by (c), every $\theta < 1/2$ makes $\rho_{\theta}$ smaller than $\rho$, and the integral of $\rho_{\theta}$ over $[2, x]$ smaller than that of $\rho$ by an amount of order $x^{1 - \theta}/\log x$. For $\theta = 1/3$ this is of order $x^{2/3}/\log x$, much larger than the remainder $O_{\epsilon}(x^{1/2 + \epsilon})$ that David, Devin, Nam and Schlitt obtain under the Riemann hypothesis. This is why we take $\theta = 1/2$. These statements are justified at the end of Subsection~\ref{subsec-proofs-of-the-main-results}.
\end{remark}

With the endpoint $1/2$, the remainder in Corollary~\ref{cor-properties-of-rho}(ii) drops almost to the square root of $x$ if the Riemann hypothesis holds for $\zeta$ and $L(s, \chi)$, that is, for the Dedekind zeta function $\zeta(s) L(s, \chi)$ of $\mathbb{Q}(i)$.

\begin{proposition}
\label{prop-integral-formula-under-rh}
Suppose that $\zeta(s)$ and $L(s, \chi)$ have no zeros with real part greater than $1/2$. Then, for every $\epsilon > 0$ and $x \ge 2$,
\begin{equation*}
B(x) = \int_{2}^{x} \rho(t) \, dt + O_{\epsilon}\left(x^{1/2 + \epsilon}\right).
\end{equation*}
\end{proposition}

The remainder in Proposition~\ref{prop-integral-formula-under-rh} appears to have a sign, and a main term of its own, which comes from the endpoint $1/2$ itself. For $1/2 < t < 3/4$ put
\begin{equation*}
\tilde{g}(t) := \frac{\sqrt{-t \zeta(1 - t) L(1 - t, \chi)}}{\pi (1 - t) \sqrt{t (1 - 2^{t - 1})}} \left(\frac{(1 - 2^{2t - 2}) |\zeta(2 - 2t)|}{L(2 - 2t, \chi)}\right)^{1/4} \prod_{p \, \equiv \, 3 \bmod 4} \left(1 - p^{4t - 4}\right)^{-1/4},
\end{equation*}
where the quantities under the roots are positive and the roots are taken positive, and put
\begin{equation*}
J(x) := \frac{1}{\sqrt{2}} \int_{1/2}^{3/4} x^{1 - t} \tilde{g}(t) \, dt.
\end{equation*}

\begin{conjecture}
\label{conj-a-bias-at-one-half}
For every $\epsilon > 0$ and $x \ge 2$,
\begin{equation*}
B(x) = \int_{2}^{x} \rho(t) \, dt + J(x) + O_{\epsilon}\left(\frac{\sqrt{x}}{(\log x)^{3/2 - \epsilon}}\right).
\end{equation*}
\end{conjecture}

The term $J(x)$ is positive and of larger order than the remainder: we show in the remark that follows that
\begin{equation*}
J(x) = \left(\varpi + o(1)\right) \frac{\sqrt{x}}{(\log x)^{3/4}}, \qquad \varpi := \frac{\Gamma(3/4)}{\sqrt{2}} \lim_{t \to 1/2} \left(\frac{1}{2} - t\right)^{1/4} g(t) = 0.78594\ldots,
\end{equation*}
so Conjecture~\ref{conj-a-bias-at-one-half} implies that $B(x)$ exceeds the integral of $\rho$ over $[2, x]$ for all large $x$. This is the opposite of what happens for the primes, where $\pi(x) - \operatorname{li}(x)$ changes sign infinitely often, by a theorem of Littlewood~\cite{LIT1914}.

\begin{remark}
\label{rem-a-bias-at-one-half}
We explain where Conjecture~\ref{conj-a-bias-at-one-half} comes from; none of this is rigorous except where we say so. The product in~\eqref{eq-definition-of-g} is the square root of the product of the $(1 - p^{2t - 2})^{-1}$ over the primes $p \equiv 3 \bmod 4$, and this last product tends to infinity like a constant times $(1 - 2t)^{-1/2}$ as $t \to 1/2$, because of the squares $p^{2}$, which lie in $\mathbb{B}$ while $p$ does not. Its square satisfies an identity, used in the proof of Lemma~\ref{lem-the-function-g}, in which the factor $\zeta(2 - 2t)$ carries a pole at $t = 1/2$ and which continues the product past $t = 1/2$; and $\tilde{g}$ is $g$ continued in this way, in absolute value. In particular $(1/2 - t)^{1/4} g(t)$ and $(t - 1/2)^{1/4} \tilde{g}(t)$ tend to the same positive limit, $0.90703\ldots$, as $t$ tends to $1/2$ from either side. The same identity, applied to the product in the definition of $\tilde{g}$, shows that $\tilde{g}(t) \ll (3 - 4t)^{-1/8}$ near $3/4$, so that the integral defining $J(x)$ converges; and the asymptotic formula for $J(x)$ follows by Watson's lemma~\cite[Chapter~3, Section~3, p.~71]{OLV1974}. This much is proved.

Radziejewski~\cite[Section~3]{RAD2014b} defines the main term of a counting function such as $B(x)$ by a contour that goes round the whole of the singular part of the real axis, to the left of $1/2$ as well as to the right. The part where $\operatorname{Re} s > 1/2$ gives, after the substitution $t = 1 - s$, the integral in~\eqref{eq-integral-formula-for-b}, which differs from the integral of $\rho$ over $[2, x]$ by a constant. On the part where $1/4 < \operatorname{Re} s < 1/2$, the jump of the continued Dirichlet series of $b$ across the real axis keeps its sign and is smaller by the factor $\cos(\pi/4) = 1/\sqrt{2}$, because of the fourth root, and it gives $J(x)$. At $s = 1/4$ the series has a further singularity, which contributes only $O_{\epsilon}(x^{1/4 + \epsilon})$.

What is left comes from the zeros of $\zeta(s) L(s, \chi)$: a simple zero on the critical line contributes a term of size $\sqrt{x}/(\log x)^{3/2}$, which oscillates in $\log x$ with the height of the zero as its frequency. Gorodetsky and Rodgers report, after their Theorem~B.1~\cite{GR2021}, that Radziejewski~\cite{RAD2014} has shown that a remainder $O(\sqrt{x}/(\log x)^{3/2 + \epsilon})$ is impossible for every $\epsilon > 0$. We have not checked which main term his result refers to. If it is the main term just described, then the remainder in Conjecture~\ref{conj-a-bias-at-one-half} cannot be much smaller than we have taken it.

The comparison with the primes has two sides with the same origin, squares of primes, but different sizes. In $\pi(x) - \operatorname{li}(x)$ the squares of the primes give $-\operatorname{li}(\sqrt{x})/2$, which the oscillating terms from the zeros exceed for arbitrarily large $x$, with either sign, though only by a factor of order $\log \log \log x$, and these win~\cite{LIT1914}. Here the squares of the primes $p \equiv 3 \bmod 4$ give $J(x)$, which is larger than the oscillating terms by a power of $\log x$. Under the Riemann hypothesis, Rubinstein and Sarnak~\cite[Section~1]{RS1994} showed that $(\pi(x) - \operatorname{li}(x)) (\log x)/\sqrt{x}$ has a limiting logarithmic distribution, and Montgomery~\cite{MON1980} studied its tails. The corresponding normalization here is $(\log x)^{3/2}/\sqrt{x}$, and a remainder larger than $\sqrt{x}/(\log x)^{3/2}$ by a factor $(\log x)^{\epsilon}$ allows for tails much longer than such a distribution would have.

By Radziejewski's oscillation theorem~\cite[Theorem~3.2]{RAD2014b}, whose hypotheses on the Mellin transform of $B(x)$ we have not checked in full, Conjecture~\ref{conj-a-bias-at-one-half} would imply that $\zeta(s) L(s, \chi)$ has no zero of odd order in the critical strip off the critical line. Conversely, the Riemann hypothesis alone does not seem to imply the conjecture.

The counts agree with it. Counted from $n = 1$, $B(x)$ exceeds the integral of $\rho$ over $[2, x]$ by $2705$, $7741$, $23776$ and $65291$ at $x = 10^{9}$, $10^{10}$, $10^{11}$ and $10^{12}$, to the nearest integer, while $J(x)$ is $2692$, $7822$, $22921$ and $67630$; the table of David, Devin, Nam and Schlitt~\cite[Table~2]{DDNS2022}, whose counts include $n = 0$ and whose integral is computed independently, gives the same four excesses. The differences of the unrounded values are $14$, $-81$, $855$ and $-2339$, to the nearest integer; they alternate in sign and are at most $0.003 \sqrt{x}$, of the size $\sqrt{x}/(\log x)^{3/2}$ of the terms from the zeros. We report a test up to $10^{12}$ in Subsection~\ref{subsec-the-bias-of-the-counting-function}.
\end{remark}

\subsection{The Dirichlet series of \texorpdfstring{$b$}{b}}
\label{subsec-the-dirichlet-series-of-b}

The arithmetic input is the criterion of Lemma~\ref{lem-prime-factor-criterion}, by which $b$ is multiplicative, with
\begin{equation*}
b(p^{e}) = \begin{cases} 1 & \text{if $p = 2$ or $p \equiv 1 \bmod 4$,} \\[1ex] 1 & \text{if $p \equiv 3 \bmod 4$ and $e$ is even,} \\[1ex] 0 & \text{if $p \equiv 3 \bmod 4$ and $e$ is odd.} \end{cases}
\end{equation*}
For $\sigma > 1$ we write
\begin{equation*}
F(s) := \sum_{n \, = \, 1}^{\infty} \frac{b(n)}{n^{s}}, \qquad E(s) := \prod_{p \, \equiv \, 3 \bmod 4} \left(1 - \frac{1}{p^{2s}}\right)^{-1}.
\end{equation*}
The product $E(s)$ converges absolutely for $\sigma > 1/2$, and so defines a holomorphic function without zeros there; on that half-plane $|E(s)| \le E(\sigma)$.

Comparing Euler products relates the square of $F$ to $\zeta(s) L(s, \chi)$, and this is what allows $F$ to be continued to the left of $\sigma = 1$.

\begin{lemma}
\label{lem-square-of-f}
For $\sigma > 1$,
\begin{equation}
\label{eq-square-of-f}
F(s)^{2} = \frac{\zeta(s) L(s, \chi) E(s)}{1 - 2^{-s}}.
\end{equation}
\end{lemma}

\begin{proof}
Since $b$ is multiplicative and $0 \le b \le 1$, the series of the terms $|b(p^{e}) p^{-es}|$ over all primes $p$ and all $e \ge 1$ converges for $\sigma > 1$. So the Dirichlet series $F(s)$ is the Euler product of its local factors~\cite[Theorem~II.1.3]{TEN2015}, which Lemma~\ref{lem-prime-factor-criterion} gives:
\begin{equation*}
F(s) = \left(1 - \frac{1}{2^{s}}\right)^{-1} \prod_{p \, \equiv \, 1 \bmod 4} \left(1 - \frac{1}{p^{s}}\right)^{-1} \prod_{p \, \equiv \, 3 \bmod 4} \left(1 - \frac{1}{p^{2s}}\right)^{-1}.
\end{equation*}
Multiplying prime by prime the Euler products of $\zeta(s)$ and $L(s, \chi)$, which converge absolutely for $\sigma > 1$, gives
\begin{equation*}
\zeta(s) L(s, \chi) = \left(1 - \frac{1}{2^{s}}\right)^{-1} \prod_{p \, \equiv \, 1 \bmod 4} \left(1 - \frac{1}{p^{s}}\right)^{-2} \prod_{p \, \equiv \, 3 \bmod 4} \left(1 - \frac{1}{p^{2s}}\right)^{-1},
\end{equation*}
since $(1 - p^{-s})(1 + p^{-s}) = 1 - p^{-2s}$. Comparing the two products gives \eqref{eq-square-of-f}.
\end{proof}

Everything we need about $\zeta$ and $L(s, \chi)$ to the left of $\sigma = 1$, apart from a zero-free region, comes from partial summation.

\begin{lemma}
\label{lem-partial-summation}
Let $N \ge 1$ be an integer, and put
\begin{equation*}
A_{N}(u) := \sum_{N \, < \, n \, \le \, u} \chi(n),
\end{equation*}
so that $|A_{N}(u)| \le 1$; recall also that $0 \le \{u\} < 1$. For $\sigma > 0$, with $s \ne 1$ in the first identity,
\begin{equation}
\label{eq-partial-summation}
\begin{split}
\zeta(s) & = \sum_{n \, \le \, N} \frac{1}{n^{s}} + \frac{N^{1 - s}}{s - 1} - s \int_{N}^{\infty} \frac{\{u\}}{u^{s + 1}} \, du, \\
L(s, \chi) & = \sum_{n \, \le \, N} \frac{\chi(n)}{n^{s}} + s \int_{N}^{\infty} \frac{A_{N}(u)}{u^{s + 1}} \, du,
\end{split}
\end{equation}
and the Dirichlet series of $\chi$ converges, with sum $L(s, \chi)$. Moreover
\begin{equation*}
(s - 1)\zeta(s) = 1 + \gamma(s - 1) + O(|s - 1|^{2}) \qquad (s \to 1).
\end{equation*}
\end{lemma}

\begin{proof}
For $M > N$ and any $s$, partial summation gives
\begin{align*}
\sum_{N \, < \, n \, \le \, M} \frac{1}{n^{s}} & = \int_{N}^{M} \frac{du}{u^{s}} - \frac{\{M\}}{M^{s}} - s \int_{N}^{M} \frac{\{u\}}{u^{s + 1}} \, du, \\
\sum_{N \, < \, n \, \le \, M} \frac{\chi(n)}{n^{s}} & = \frac{A_{N}(M)}{M^{s}} + s \int_{N}^{M} \frac{A_{N}(u)}{u^{s + 1}} \, du.
\end{align*}
Let $M \to \infty$. For $\sigma > 1$ the first identity gives the formula for $\zeta(s)$; its right-hand side is holomorphic for $\sigma > 0$, $s \ne 1$, which gives the continuation. For $\sigma > 0$ the second identity shows that the series for $L(s, \chi)$ converges, to the right-hand side of \eqref{eq-partial-summation}, which is holomorphic there. Finally, \eqref{eq-partial-summation} with $N = 1$ gives
\begin{equation*}
(s - 1)\zeta(s) = s - s(s - 1) \int_{1}^{\infty} \frac{\{u\}}{u^{s + 1}} \, du = 1 + (s - 1)\left(1 - \int_{1}^{\infty} \frac{\{u\}}{u^{2}} \, du\right) + O(|s - 1|^{2}),
\end{equation*}
and the coefficient of $s - 1$ on the right is $\gamma$, because
\begin{equation*}
\int_{1}^{M} \lfloor u \rfloor u^{-2} \, du = \sum_{1 \, \le \, n \, < \, M} n\left(\frac{1}{n} - \frac{1}{n + 1}\right) = \sum_{2 \, \le \, n \, \le \, M} \frac{1}{n}
\end{equation*}
for integers $M \ge 2$. Since the integral of $u^{-1}$ over $[1, M]$ is $\log M$, it follows that
\begin{equation*}
\int_{1}^{M} \frac{\{u\}}{u^{2}} \, du = \log M + 1 - \sum_{n \, \le \, M} \frac{1}{n},
\end{equation*}
which tends to $1 - \gamma$ as $M \to \infty$.
\end{proof}

We next record the signs of $\zeta$ and $L(s, \chi)$ on the real axis, which make the square roots in \eqref{eq-definition-of-g} real.

\begin{lemma}
\label{lem-real-values}
On the real axis, $\zeta$ and $L(s, \chi)$ have the following signs.

(a) For $0 < \sigma < 1$ we have $\zeta(\sigma) < 0$, so that $(\sigma - 1)\zeta(\sigma) > 0$ for all $\sigma > 0$, the value at $\sigma = 1$ being $1$.

(b) For $\sigma > 0$ we have $L(\sigma, \chi) > 0$; moreover $L(1, \chi) = \pi/4$.
\end{lemma}

\begin{proof}
By \eqref{eq-partial-summation} with $N = 1$,
\begin{equation*}
\zeta(\sigma) = \frac{\sigma}{\sigma - 1} - \sigma \int_{1}^{\infty} \frac{\{u\}}{u^{\sigma + 1}} \, du \le \frac{\sigma}{\sigma - 1} < 0
\end{equation*}
for $0 < \sigma < 1$; the rest of (a) follows, the value at $\sigma = 1$ coming from Lemma~\ref{lem-partial-summation}. By the same lemma,
\begin{equation*}
L(\sigma, \chi) = 1 - 3^{-\sigma} + 5^{-\sigma} - \cdots
\end{equation*}
for $\sigma > 0$, an alternating series with decreasing terms, and grouping its terms in consecutive pairs shows that $L(\sigma, \chi) > 0$. Finally $L(1, \chi) = 1 - 1/3 + 1/5 - \cdots = \pi/4$ by Leibniz's series.
\end{proof}

For the contour integration we need a region free of zeros of $\zeta(s) L(s, \chi)$ and polynomial-in-logarithm bounds for both functions in it.

\begin{lemma}
\label{lem-zero-free-region}
There is a constant $c'$, with $0 < c' \le 1/3$, such that $(s - 1)\zeta(s) L(s, \chi) \ne 0$ whenever
\begin{equation*}
\sigma \ge 1 - \frac{c'}{\log(|\tau| + 2)}.
\end{equation*}
\end{lemma}

\begin{proof}
The characters modulo $4$ are $\chi$ and the principal character $\chi_{0}$, and $L(s, \chi_{0}) = (1 - 2^{-s})\zeta(s)$. By the theorem of Landau and Page~\cite[Theorem~II.8.25]{TEN2015}, applied with $q = 4$, there is an absolute constant $c > 0$ such that the region $\sigma > 1 - c/\log(4(|\tau| + 2))$ contains at most one zero of $(1 - 2^{-s})\zeta(s) L(s, \chi)$, and such a zero is real. Diminishing $c$, we may suppose that $c \le 1$. A real zero in that region would lie in $(0, \infty)$, where $(\sigma - 1)\zeta(\sigma)$, $L(\sigma, \chi)$ and $1 - 2^{-\sigma}$ are positive by Lemma~\ref{lem-real-values}; so there is none. Finally, since $4 \le (|\tau| + 2)^{2}$, we have
\begin{equation*}
\log(4(|\tau| + 2)) \le 3\log(|\tau| + 2) < 4\log(|\tau| + 2),
\end{equation*}
and the lemma follows with $c' = c/4$.
\end{proof}

\begin{lemma}
\label{lem-bounds-for-zeta-and-l}
There is a constant $C$ such that
\begin{equation*}
|\zeta(s)| \le C \log(|\tau| + 2), \qquad |L(s, \chi)| \le C \log(|\tau| + 2)
\end{equation*}
whenever $|\tau| \ge 1$ and $\sigma \ge \max(2/3, 1 - 1/\log(|\tau| + 2))$.
\end{lemma}

\begin{proof}
For $\sigma \ge 2$ both functions are bounded by $\zeta(2)$, so we may suppose that $\sigma < 2$. We use \eqref{eq-partial-summation} with $N = \lceil |\tau| \rceil$. For $n \le N \le |\tau| + 1$ we have
\begin{equation*}
n^{1 - \sigma} \le N^{1/\log(|\tau| + 2)} \le e,
\end{equation*}
so each finite sum is, in absolute value, at most $e$ times the harmonic sum up to $N$, that is, at most $e(1 + \log N)$, and $N^{-\sigma} \le e/N$. Hence $|N^{1 - s}/(s - 1)| \le e/|\tau| \le e$, and each of the two terms with an integral is, in absolute value, at most
\begin{equation*}
|s| N^{-\sigma}/\sigma \le (2 + |\tau|) \cdot (e/N) \cdot (3/2) \le 9e/2.
\end{equation*}
Since $1 + \log N \le 1 + \log(|\tau| + 1)$, the lemma follows.
\end{proof}

We can now continue $F$ to the left of $\sigma = 1$. Put
\begin{equation*}
\Phi(s) := \frac{(s - 1)\zeta(s) L(s, \chi) E(s)}{1 - 2^{-s}},
\end{equation*}
which is holomorphic for $\sigma > 1/2$; by Lemma~\ref{lem-square-of-f}, $F(s)^{2} = \Phi(s)/(s - 1)$ for $\sigma > 1$. By Lemma~\ref{lem-real-values} and the positivity of each factor, $\Phi(\sigma) > 0$ for every real $\sigma > 1/2$.

To take a square root of $\Phi$ we need a simply connected region, containing a segment of the real axis to the left of $1$, on which $\Phi$ has no zeros. By Lemma~\ref{lem-real-values}, $(s - 1)\zeta(s) L(s, \chi)$ does not vanish on the compact segment $[2/3, 3]$. By continuity, for some $\epsilon_{0} \in (0, 1/6)$ it does not vanish on the rectangle $U$ of the points $s$ with $2/3 - \epsilon_{0} < \sigma < 3$ and $|\tau| < \epsilon_{0}$. Let
\begin{equation*}
\Omega := \left\{s : \sigma > 1 - \frac{c'}{\log(|\tau| + 2)}\right\} \cup U,
\end{equation*}
with $c'$ as in Lemma~\ref{lem-zero-free-region}. Since $c' \le 1/3 < (\log 2)/2$, the set $\Omega$ lies in the half-plane $\sigma > 1/2$, and $\Phi$ has no zeros in $\Omega$. Each of the two sets making up $\Omega$ is star-shaped about the point $2$, because $1 - c'/\log(|\tau| + 2)$ increases with $|\tau|$; hence $\Omega$ is star-shaped about $2$, and in particular simply connected.

\begin{lemma}
\label{lem-continuation-of-f}
There is a holomorphic function $G$ on $\Omega$, without zeros and positive on $\Omega \cap \mathbb{R}$, such that $G(s)^{2} = \Phi(s)$ on $\Omega$ and
\begin{equation}
\label{eq-f-in-terms-of-g-big}
F(s) = (s - 1)^{-1/2} G(s) \qquad (\sigma > 1),
\end{equation}
with the principal branch of $(s - 1)^{-1/2}$. Moreover $G(1) = \sqrt{\pi} K$ and $G'(1)/G(1) = -\beta$, with $\beta$ as in \eqref{eq-definition-of-beta}.
\end{lemma}

\begin{proof}
Since $\Omega$ is simply connected and $\Phi$ has no zeros in it, $\Phi$ has a holomorphic square root $G$ on $\Omega$, unique once its sign at $s = 2$ is fixed; take $G(2) > 0$. On the interval $\Omega \cap \mathbb{R}$, $G$ is real, continuous and never zero, since $G^{2} = \Phi > 0$ there, so it is positive throughout. On the half-plane $\sigma > 1$, both $G(s)$ and $(s - 1)^{1/2} F(s)$ are continuous square roots of $\Phi(s)$, so their ratio is continuous with values in $\{1, -1\}$, hence constant; at $s = 2$ both are positive. This proves \eqref{eq-f-in-terms-of-g-big}.

At $s = 1$, Lemma~\ref{lem-real-values} gives
\begin{equation*}
\Phi(1) = 2 L(1, \chi) E(1) = \frac{\pi}{2} E(1) = \pi K^{2},
\end{equation*}
since $K^{2} = E(1)/2$, and so $G(1) = \sqrt{\pi} K$. Logarithmic differentiation of $G^{2} = \Phi$ shows that $2G'(1)/G(1)$ is the sum of the logarithmic derivatives at $1$ of the factors of $\Phi$:
\begin{equation*}
\frac{\Phi'(1)}{\Phi(1)} = \gamma + \frac{L'(1, \chi)}{L(1, \chi)} - 2 \sum_{p \, \equiv \, 3 \bmod 4} \frac{\log p}{p^{2} - 1} - \log 2.
\end{equation*}
The four terms come from $(s - 1)\zeta(s)$, whose expansion at $1$ is given in Lemma~\ref{lem-partial-summation}, from $L(s, \chi)$, from $E(s)$ and from $(1 - 2^{-s})^{-1}$. Comparing with \eqref{eq-definition-of-beta} gives $G'(1)/G(1) = -\beta$.
\end{proof}

From now on we regard $F(s) = (s - 1)^{-1/2} G(s)$ as defined on $\Omega$ with the real segment $\Omega \cap (-\infty, 1]$ removed. There it satisfies
\begin{equation}
\label{eq-modulus-of-f}
|F(s)|^{2} = \frac{|\Phi(s)|}{|s - 1|} = \frac{|\zeta(s) L(s, \chi) E(s)|}{|1 - 2^{-s}|}.
\end{equation}

On the real segment to the left of $1$, the function $G$ gives the integrand of Proposition~\ref{prop-integral-formula-for-b}: up to elementary factors, $g(t)$ is the positive square root of $\Phi(1 - t)$.

\begin{lemma}
\label{lem-the-function-g}
For $0 < t < 1/2$, the quantities under the square roots in \eqref{eq-definition-of-g} are positive, the function $g$ is positive and continuous, and $g(t) \ll (1 - 2t)^{-1/4}$ for $1/6 \le t < 1/2$. For $0 < t \le 1/3$,
\begin{equation}
\label{eq-g-in-terms-of-g-big}
g(t) = \frac{G(1 - t)}{\pi (1 - t) \sqrt{t}}.
\end{equation}
Consequently the function $\phi(t) = G(1 - t)/(\pi(1 - t))$ is analytic on a neighborhood of $[0, 1/3]$, positive on $[0, 1/3]$ and equal to $\sqrt{t} \, g(t)$ for $0 < t \le 1/3$. In particular $g(t) \ll t^{-1/2}$ for $0 < t \le 1/3$, and $g$ is integrable on $(0, 1/2)$.
\end{lemma}

\begin{proof}
For $0 < t < 1/2$ we have $-t \zeta(1 - t) > 0$ and $L(1 - t, \chi) > 0$ by Lemma~\ref{lem-real-values}, and $1 - 2^{t - 1} > 0$; the product in \eqref{eq-definition-of-g} converges because $2 - 2t > 1$, and its factors are positive. So $g$ is positive and continuous on $(0, 1/2)$. Moreover
\begin{equation*}
\Phi(1 - t) = \frac{(-t) \zeta(1 - t) L(1 - t, \chi) E(1 - t)}{1 - 2^{t - 1}}, \qquad E(1 - t) = \prod_{p \, \equiv \, 3 \bmod 4} (1 - p^{2t - 2})^{-1}.
\end{equation*}
For $0 < t \le 1/3$ we have $1 - t \in [2/3, 1) \subset \Omega$, and $G$ is positive there, so $G(1 - t)$ is the positive square root of $\Phi(1 - t)$, which is \eqref{eq-g-in-terms-of-g-big}. The segment $\{1 - t : 0 \le t \le 1/3\}$ lies in the open set $\Omega$, on which $G$ is holomorphic, and this gives the assertion on $\phi$.

Near $1/2$ we use the identity
\begin{equation*}
E(\sigma)^{2} = \frac{(1 - 2^{-w}) \zeta(w) E(w)}{L(w, \chi)} \qquad (w = 2\sigma > 1),
\end{equation*}
which follows by comparing Euler products: at $p \equiv 1 \bmod 4$ the factors of $\zeta(w)$ and $L(w, \chi)$ cancel, the factor $(1 - 2^{-w})$ cancels that of $\zeta(w)$ at $2$, and at $p \equiv 3 \bmod 4$ the right-hand side has the factor
\begin{equation*}
(1 - p^{-w})^{-1}(1 + p^{-w}) \cdot (1 - p^{-2w})^{-1} = (1 - p^{-w})^{-2}.
\end{equation*}
For $1 < w \le 5/3$ we have $\zeta(w) \le w/(w - 1)$ by \eqref{eq-partial-summation} with $N = 1$, $E(w) \le E(1)$, and $L(w, \chi)$ is bounded below by a positive constant, by Lemma~\ref{lem-real-values} and continuity. Hence
\begin{equation*}
E(1 - t) \ll (1 - 2t)^{-1/2} \qquad (1/6 \le t < 1/2).
\end{equation*}
The other factors in \eqref{eq-definition-of-g} are bounded on $[1/6, 1/2]$, so $g(t) \ll (1 - 2t)^{-1/4}$ there. Together with the bound $g(t) \ll t^{-1/2}$ for $0 < t \le 1/3$, this shows that $g$ is integrable on $(0, 1/2)$.
\end{proof}

\subsection{Perron's formula}
\label{subsec-perron-formula}

The contour integration starts from a truncated form of Perron's formula.

\begin{lemma}
\label{lem-perron-for-b}
Let $x \ge 2$, $2 \le T \le x$ and $\kappa = 1 + 1/\log x$. Then
\begin{equation*}
B(x) = \frac{1}{2\pi i} \int_{\kappa - iT}^{\kappa + iT} F(s) \frac{x^{s}}{s} \, ds + O\left(\frac{x \log x}{T} + 1\right).
\end{equation*}
\end{lemma}

\begin{proof}
We apply Tenenbaum's second effective Perron formula~\cite[Corollary~II.2.4]{TEN2015} to $F$, at the point $0$, with coefficients $b(n)$. The abscissa of absolute convergence of $F$ is $1$: it is at most $1$ as $0 \le b(n) \le 1$, and not less, since $b(n) \ge 0$ and $F(\sigma) = (\sigma - 1)^{-1/2} G(\sigma)$ is unbounded as $\sigma \to 1+$, by Lemma~\ref{lem-continuation-of-f}. Moreover the hypotheses hold with exponent $1$ and with the constant function $1$ as bound for the coefficients, since $0 \le b(n) \le 1$ and
\begin{equation*}
\sum_{n \, \ge \, 1} b(n) n^{-\sigma} \le \zeta(\sigma) \le \frac{\sigma}{\sigma - 1} \le \frac{3}{\sigma - 1}
\end{equation*}
for $1 < \sigma \le 3$, by \eqref{eq-partial-summation} with $N = 1$; this range contains $\kappa = 1 + 1/\log x$, since $x \ge 2$. With this $\kappa$, the error term there is
\begin{equation*}
O\left(\frac{x \log x}{T} + 1 + \frac{x \log T}{T}\right),
\end{equation*}
and $\log T \le \log x$.
\end{proof}

\subsection{A lemma of Watson}
\label{subsec-a-lemma-of-watson}

The two corollaries rest on an evaluation of the integrals that arise when the Taylor expansion of $\phi$ is integrated term by term. It is a case of Watson's lemma~\cite[Chapter~3, Section~3, p.~71]{OLV1974}, which we prove in the form we need.

\begin{lemma}[Watson's lemma]
\label{lem-watson}
For each integer $n \ge 0$ and each $x \ge 3$,
\begin{equation*}
\int_{0}^{1/3} x^{1 - t} t^{n - 1/2} \, dt = \Gamma(n + 1/2) \frac{x}{(\log x)^{n + 1/2}} + O_{n}\left(x^{5/6}\right),
\end{equation*}
and the integral is at most $\Gamma(n + 1/2) x/(\log x)^{n + 1/2}$.
\end{lemma}

\begin{proof}
The substitution $v = t \log x$ turns the integral into
\begin{equation*}
\frac{x}{(\log x)^{n + 1/2}} \int_{0}^{(\log x)/3} e^{-v} v^{n - 1/2} \, dv,
\end{equation*}
and the integral over $v$ is at most the same integral over $(0, \infty)$, which is $\Gamma(n + 1/2)$; this gives the bound claimed. With $Y = (\log x)/3$, the missing tail satisfies
\begin{equation*}
\int_{Y}^{\infty} e^{-v} v^{n - 1/2} \, dv \le e^{-Y/2} \int_{0}^{\infty} e^{-v/2} v^{n - 1/2} \, dv \ll_{n} e^{-Y/2} = x^{-1/6},
\end{equation*}
and $x (\log x)^{-n - 1/2} x^{-1/6} \le x^{5/6}$ since $\log x > 1$, which gives the asymptotic formula.
\end{proof}

\subsection{Proofs of the main results}
\label{subsec-proofs-of-the-main-results}

The proof of Proposition~\ref{prop-integral-formula-for-b} starts from Lemma~\ref{lem-perron-for-b}: we move its contour to the left of $\sigma = 1$, around the branch cut of $F$ at $s = 1$. Watson's lemma then turns the integral formula into the expansions of the two corollaries. We then deduce Proposition~\ref{prop-integral-formula-under-rh} from the formula of David, Devin, Nam and Schlitt, and end with the justification of Remark~\ref{rem-the-endpoint}.

\begin{proof}[Proof of Proposition~\ref{prop-integral-formula-for-b}]
Both sides of \eqref{eq-integral-formula-for-b} are $O(x)$, so we may suppose that $x \ge 4$. Let $c'$ be as in Lemma~\ref{lem-zero-free-region}, and put
\begin{equation*}
c'' := \frac{c'}{2}, \qquad T := e^{\sqrt{\log x}}, \qquad \eta := \frac{c''}{\log T} = \frac{c''}{\sqrt{\log x}}, \qquad \kappa = 1 + \frac{1}{\log x}.
\end{equation*}
Then $3 \le T \le x$, since $x \ge 4 > e$, and $\eta \le 1/6$. Let $R$ be the closed rectangle with vertices $1 - \eta \pm iT$ and $\kappa \pm iT$. For $s \in R$ we have $\log(|\tau| + 2) \le \log(T + 2) < 2\log T$, so that
\begin{equation*}
\sigma \ge 1 - \eta = 1 - \frac{c'}{2 \log T} > 1 - \frac{c'}{\log(|\tau| + 2)}, \qquad \sigma \ge 1 - \eta \ge \max\left(\frac{2}{3}, 1 - \frac{1}{\log(|\tau| + 2)}\right),
\end{equation*}
the second because $c' \le 1$. Thus $R \subset \Omega$, and the bounds of Lemma~\ref{lem-bounds-for-zeta-and-l} hold on $R$ where $|\tau| \ge 1$.

The function $F(s) x^{s}/s$ is holomorphic on $\Omega$ with the slit $\Omega \cap (-\infty, 1]$ removed. By Cauchy's theorem, the integral of $F(s) x^{s}/s$ along the right side of $R$, from $\kappa - iT$ to $\kappa + iT$, equals its integral along the path that runs from $\kappa - iT$ to $1 - \eta - iT$, up the left side of $R$ to $1 - \eta$, along the lower edge of the slit to $1 - r$, counterclockwise around the circle $|s - 1| = r$, back along the upper edge of the slit to $1 - \eta$, up the left side of $R$ to $1 - \eta + iT$, and across to $\kappa + iT$. Here $0 < r < \min(\eta, \kappa - 1)$, so that the circle lies inside $R$, and we shall let $r$ tend to $0$. The edges of the slit carry the boundary values of $F$ from below and from above: Cauchy's theorem applies to the paths along $\tau = \mp \epsilon$, and since $G$ is holomorphic across the slit and $(s - 1)^{-1/2}$ extends continuously to each edge away from $1$, their integrals tend to those along the edges as $\epsilon \to 0+$.

\proofstep{The slit}
On the lower edge of the slit, $s = 1 - t$ with $s - 1 = t e^{-i\pi}$, so $(s - 1)^{-1/2} = i t^{-1/2}$; on the upper edge, $(s - 1)^{-1/2} = -i t^{-1/2}$. Since $G$ is holomorphic across the slit, and taking into account the directions of travel, the two edges together contribute
\begin{equation*}
\frac{1}{2\pi i} \cdot 2i \int_{r}^{\eta} \frac{G(1 - t)}{\sqrt{t}} \frac{x^{1 - t}}{1 - t} \, dt = \int_{r}^{\eta} x^{1 - t} g(t) \, dt,
\end{equation*}
by \eqref{eq-g-in-terms-of-g-big}. On the circle, $|F(s)| \ll r^{-1/2}$ and $|x^{s}/s| \le 2x^{1 + r}$, so the circle contributes $O(r^{1/2} x^{1 + r})$, which tends to $0$ with $r$.

\proofstep{The rest of the contour}
On the horizontal sides of $R$, \eqref{eq-modulus-of-f} and Lemma~\ref{lem-bounds-for-zeta-and-l} give $|F(s)| \ll \log T$, since $|E(s)| \le E(2/3)$ and $|1 - 2^{-s}| \ge 1 - 2^{-2/3}$ for $\sigma \ge 2/3$. As $|s| \ge T$ and $|x^{s}| \le x^{\kappa} = ex$ there, the two horizontal sides contribute $O((x \log T)/T)$. On the left side of $R$ where $1 \le |\tau| \le T$, the same bound $|F(s)| \ll \log(|\tau| + 2)$ gives a contribution
\begin{equation*}
\ll x^{1 - \eta} \int_{1}^{T} \frac{\log(\tau + 2)}{\tau} \, d\tau \ll x^{1 - \eta} (\log T)^{2}.
\end{equation*}
Where $|\tau| \le 1$, the function $\Phi$ is bounded on the compact set $\{2/3 \le \sigma \le 2, |\tau| \le 1\}$, so \eqref{eq-modulus-of-f} gives $|F(s)| \ll |s - 1|^{-1/2} \le \eta^{-1/2}$ on the left side, and those two segments contribute $O(x^{1 - \eta} \eta^{-1/2})$, which is $O(x^{1 - \eta} (\log T)^{2})$, since $\eta^{-1/2} \ll (\log x)^{1/4}$ and $(\log T)^{2} = \log x$.

\proofstep{Conclusion}
Letting $r$ tend to $0$ and using Lemma~\ref{lem-perron-for-b}, we obtain
\begin{equation*}
B(x) = \int_{0}^{\eta} x^{1 - t} g(t) \, dt + O\left(\frac{x \log x}{T} + x^{1 - \eta} (\log T)^{2} + 1\right).
\end{equation*}
Since $g$ is integrable on $(0, 1/2)$ by Lemma~\ref{lem-the-function-g}, extending the integral to $1/2$ costs at most $x^{1 - \eta}$ times the integral of $g$ over $(0, 1/2)$, which is $\ll x^{1 - \eta}$. Finally
\begin{equation*}
\frac{x \log x}{T} = x (\log x) e^{-\sqrt{\log x}} \qquad \text{and} \qquad x^{1 - \eta} = x e^{-c'' \sqrt{\log x}},
\end{equation*}
and since $(\log T)^{2} = \log x$ and $c'' \le 1/6$, this gives \eqref{eq-integral-formula-for-b} with $c = c''/2$.
\end{proof}

\begin{proof}[Proof of Corollary~\ref{cor-landau-expansion}]
By Lemma~\ref{lem-the-function-g}, $\phi$ is infinitely differentiable on $[0, 1/3]$, so by Taylor's theorem
\begin{equation*}
\phi(t) = \sum_{0 \, \le \, n \, < \, N} a_{n} t^{n} + R_{N}(t), \qquad |R_{N}(t)| \le C_{N} t^{N} \quad (0 \le t \le 1/3),
\end{equation*}
where $C_{N}$ depends only on $N$. The part of the integral in \eqref{eq-integral-formula-for-b} with $t > 1/3$ is at most $x^{2/3}$ times the integral of $g$ over $(0, 1/2)$, which is finite by Lemma~\ref{lem-the-function-g}. Since $x^{1 - t} g(t) = x^{1 - t} t^{-1/2} \phi(t)$ for $0 < t \le 1/3$, Proposition~\ref{prop-integral-formula-for-b} and Lemma~\ref{lem-watson} therefore give
\begin{equation*}
\begin{split}
B(x) = {} & \sum_{0 \, \le \, n \, < \, N} a_{n} \left(\Gamma(n + 1/2) \frac{x}{(\log x)^{n + 1/2}} + O_{n}(x^{5/6})\right) \\
& + O\left(C_{N} \Gamma(N + 1/2) \frac{x}{(\log x)^{N + 1/2}}\right) + O\left(x e^{-c\sqrt{\log x}}\right),
\end{split}
\end{equation*}
which is \eqref{eq-landau-expansion}. By Lemmas~\ref{lem-continuation-of-f} and~\ref{lem-the-function-g}, and on differentiating $\phi(t) = G(1 - t)/(\pi(1 - t))$,
\begin{equation*}
a_{0} = \phi(0) = \frac{G(1)}{\pi} = \frac{K}{\sqrt{\pi}}, \qquad a_{1} = \phi'(0) = \frac{G(1) - G'(1)}{\pi} = \frac{(1 + \beta) K}{\sqrt{\pi}}.
\end{equation*}
So $c_{0} = \Gamma(1/2) a_{0} = K$ and $c_{1} = \Gamma(3/2) a_{1} = K(1 + \beta)/2$.
\end{proof}

\begin{proof}[Proof of Corollary~\ref{cor-properties-of-rho}]
By Lemma~\ref{lem-the-function-g}, $(1 - u) g(u)$ is positive and integrable on $(0, 1/2)$. For $t$ in a compact subset of $(1, \infty)$, every derivative of $t^{-u}$ with respect to $t$ is bounded uniformly in $u \in [0, 1/2]$, so we may differentiate \eqref{eq-definition-of-rho} under the integral sign as often as we like. Thus $\rho$ is infinitely differentiable, $\rho(t) > 0$, and
\begin{equation*}
\rho'(t) = -\int_{0}^{1/2} u (1 - u) t^{-u - 1} g(u) \, du < 0,
\end{equation*}
which proves (i).

For (ii), put
\begin{equation*}
M(x) := \int_{0}^{1/2} x^{1 - u} g(u) \, du.
\end{equation*}
Differentiation under the integral sign gives $M'(x) = \rho(x)$ for $x > 1$, so
\begin{equation*}
M(x) = M(2) + \int_{2}^{x} \rho(t) \, dt
\end{equation*}
with $M(2) = O(1)$, and (ii) follows from Proposition~\ref{prop-integral-formula-for-b}.

For (iii), let $\psi(u) := (1 - u) \phi(u) = G(1 - u)/\pi$, whose Taylor coefficients at $0$ are $a_{n} - a_{n - 1}$. The part of \eqref{eq-definition-of-rho} with $u > 1/3$ is at most $t^{-1/3}$ times the integral of $g$ over $(0, 1/2)$, so
\begin{equation*}
\rho(t) = \frac{1}{t} \int_{0}^{1/3} t^{1 - u} u^{-1/2} \psi(u) \, du + O\left(t^{-1/3}\right),
\end{equation*}
and the argument of the preceding proof, with $\psi$ in place of $\phi$ and $t$ in place of $x$, gives the expansion, the error terms $O(t^{-1/6})$ and $O(t^{-1/3})$ being absorbed. By Lemma~\ref{lem-continuation-of-f},
\begin{equation*}
d_{0} = \Gamma(1/2) \psi(0) = \frac{\sqrt{\pi} G(1)}{\pi} = K, \qquad d_{1} = \Gamma(3/2) \psi'(0) = \frac{\sqrt{\pi}}{2} \cdot \frac{-G'(1)}{\pi} = \frac{K\beta}{2}.
\end{equation*}
The first expansion in \eqref{eq-rho-against-b-over-x} is the case $N = 2$ of (iii), and the second is the case $N = 2$ of Corollary~\ref{cor-landau-expansion}, since $c_{1}/c_{0} = (1 + \beta)/2$.
\end{proof}

\begin{proof}[Proof of Proposition~\ref{prop-integral-formula-under-rh}]
We may suppose that $\epsilon < 1/2$. Under the hypothesis, David, Devin, Nam and Schlitt~\cite[Theorem~2.1]{DDNS2022} show that $B(x)$ is an integral over $1/2 + \epsilon \le \sigma \le 1$ up to $O_{\epsilon}(x^{1/2 + \epsilon})$. Gorodetsky and Rodgers~\cite[Theorem~B.1]{GR2021}, who call the result folklore, take the same integral over $1/2 < \sigma \le 1$, which is the form we need, and we include the short deduction from the first form. The integrand in both is the product of $x^{\sigma}/(\pi \sigma \sqrt{1 - \sigma})$ with the positive square roots of $(\sigma - 1)\zeta(\sigma)$, of $L(\sigma, \chi)$, of $(1 - 2^{-\sigma})^{-1}$ and of the product of the $(1 - p^{-2\sigma})^{-1}$ over the primes $p \equiv 3 \bmod 4$. After the substitution $\sigma = 1 - t$ it is $x^{1 - t} g(t)$, by~\eqref{eq-definition-of-g}, so that
\begin{equation*}
B(x) = \int_{0}^{1/2 - \epsilon} x^{1 - t} g(t) \, dt + O_{\epsilon}\left(x^{1/2 + \epsilon}\right).
\end{equation*}
The integral of $x^{1 - t} g(t)$ over $1/2 - \epsilon \le t < 1/2$ is at most $x^{1/2 + \epsilon}$ times the integral of $g$ over $(0, 1/2)$, which is finite by Lemma~\ref{lem-the-function-g}. So $B(x) = M(x) + O_{\epsilon}(x^{1/2 + \epsilon})$, with $M$ as in the proof of Corollary~\ref{cor-properties-of-rho}, and the relation between $M$ and the integral of $\rho$ shown there completes the proof.
\end{proof}

It remains to justify Remark~\ref{rem-the-endpoint}. By Lemma~\ref{lem-the-function-g} the integral
\begin{equation*}
I := \int_{0}^{1/2} g(u) \, du
\end{equation*}
is finite.

Let $0 < \theta < 1/2$. Replacing $1/2$ by $\theta$ changes the integral in \eqref{eq-integral-formula-for-b} by at most $x^{1 - \theta} I$, and
\begin{equation*}
0 \le \rho(t) - \rho_{\theta}(t) \le t^{-\theta} I
\end{equation*}
for $t > 1$. Both $x^{1 - \theta}$ and the integral of $t^{-\theta}$ over $[2, x]$ are $O_{\theta}(x^{1 - \theta})$, which is $O_{\theta, c}(x e^{-c\sqrt{\log x}})$ for every $c > 0$. Since moreover $t^{-\theta} \ll_{\theta, N} (\log t)^{-N - 1/2}$, statements (a) and (b) follow from Proposition~\ref{prop-integral-formula-for-b} and Corollary~\ref{cor-properties-of-rho}.

For (c), put $g_{1}(u) := (1 - u) g(u)$, which is continuous at $\theta$, and write
\begin{equation*}
\rho_{\theta'}(t) - \rho_{\theta}(t) = t^{-\theta} \int_{0}^{\theta' - \theta} g_{1}(\theta + v) t^{-v} \, dv.
\end{equation*}
Given $\epsilon > 0$, choose $\delta \in (0, \theta' - \theta)$ with $|g_{1}(\theta + v) - g_{1}(\theta)| < \epsilon$ for $0 \le v \le \delta$. The part of the integral with $v \le \delta$ is
\begin{equation*}
\left(g_{1}(\theta) + O(\epsilon)\right) \frac{1 - t^{-\delta}}{\log t},
\end{equation*}
and the rest is at most $t^{-\delta} I$. Letting $t \to \infty$ and then $\epsilon \to 0$ gives (c). Finally, by (c) with $\theta' = 1/2$, the positive function $\rho - \rho_{\theta}$ is asymptotic to $(1 - \theta) g(\theta) t^{-\theta}/\log t$ as $t \to \infty$, and the integral of $t^{-\theta}/\log t$ over $[2, x]$ is asymptotic to
\begin{equation*}
\frac{x^{1 - \theta}}{(1 - \theta) \log x};
\end{equation*}
so the integral of $\rho - \rho_{\theta}$ over $[2, x]$ is asymptotic to $g(\theta) x^{1 - \theta}/\log x$, which is the last assertion of the remark.

\section{The quantitative conjecture}
\label{sec-the-quantitative-conjecture}

This section states the conjectured asymptotic formula for $B_{\mathcal{H}}(x)$ and explains where it comes from. The formula has two ingredients: the density $\rho$ of Section~\ref{sec-the-counting-function}, which describes $\mathbb{B}$ near a large number, and a singular series $\mathfrak{S}(\mathcal{H})$, built from the local sets $S_{p}$ of Section~\ref{sec-admissibility}, which measures how the elements of $n + \mathcal{H}$ depend on one another through the small primes. We define the singular series and prove its basic properties, state the conjecture, compare it with the bounds that are known, and then derive it heuristically from a random model in the manner of Cram\'er and Granville for the primes. The proofs come at the end of the section. Throughout the section, $B_{\mathcal{H}}(x)$ is as in Section~\ref{sec-notation-and-conventions}, and $K$ is the Landau--Ramanujan constant, defined at the start of Section~\ref{sec-the-counting-function}.

\subsection{The singular series and the conjecture}
\label{subsec-the-singular-series-and-the-conjecture}

The local factors of the singular series are built from the densities of the integers $n$ that pass the test of Section~\ref{sec-admissibility} at one prime.

\begin{definition}
\label{def-local-densities}
For a prime $p$ put
\begin{equation*}
\delta_{\mathcal{H}}(p) := \lim_{\alpha \to \infty} \frac{\#\{0 \le a < p^{\alpha} : \text{$a + h \equiv \square + \square \bmod p^{\alpha}$ for every $h \in \mathcal{H}$}\}}{p^{\alpha}},
\end{equation*}
and $\delta_{p} := \delta_{\{0\}}(p)$.
\end{definition}

This is the definition of Freiberg, Kurlberg and Rosenzweig~\cite[Section~1]{FKR2017}, who state it for the primes $p \not\equiv 1 \bmod 4$ only. That the limit exists is part of the next proposition, which also identifies $\delta_{\mathcal{H}}(p)$ as the density of the integers $n$ with $n + \mathcal{H} \subset S_{p}$. Here a set $A$ of integers has \emph{density} $d$ if
\begin{equation*}
\#(A \cap (y, y + Y]) = (d + o(1)) Y \qquad (Y \to \infty),
\end{equation*}
uniformly in $y \in \mathbb{R}$.

\begin{proposition}
\label{prop-local-densities}
(i) For every finite set $P$ of primes, the set of integers $n$ with $n + \mathcal{H} \subset S_{p}$ for every $p \in P$ has density
\begin{equation*}
\prod_{p \, \in \, P} \delta_{\mathcal{H}}(p).
\end{equation*}
In particular the limit defining $\delta_{\mathcal{H}}(p)$ exists, and $\delta_{t + \mathcal{H}}(p) = \delta_{\mathcal{H}}(p)$ for every integer $t$.

(ii) If $p \equiv 1 \bmod 4$, then $\delta_{\mathcal{H}}(p) = 1$. Moreover $\delta_{2} = 1/2$, and $\delta_{p} = p/(p + 1)$ for $p \equiv 3 \bmod 4$.

(iii) We have $\delta_{\mathcal{H}}(p) > 0$ if and only if $\mathcal{H}$ is admissible at $p$.

(iv) If $p \equiv 3 \bmod 4$ and $p$ divides none of the differences $h - h'$ with $h \ne h'$ in $\mathcal{H}$, then
\begin{equation*}
\delta_{\mathcal{H}}(p) = \frac{p - k + 1}{p + 1}.
\end{equation*}
\end{proposition}

By Proposition~\ref{prop-local-densities}(ii), only the prime $2$ and the primes $p \equiv 3 \bmod 4$ impose a condition, and the following product has the factor $1$ at every prime $p \equiv 1 \bmod 4$.

\begin{definition}
\label{def-singular-series}
The \emph{singular series} of $\mathcal{H}$ is
\begin{equation*}
\mathfrak{S}(\mathcal{H}) := \prod_{p} \frac{\delta_{\mathcal{H}}(p)}{\delta_{p}^{k}}.
\end{equation*}
\end{definition}

Up to notation, this is the singular series of~\cite[Section~1]{FKR2017}, where the product is written over the primes $p \not\equiv 1 \bmod 4$. The product converges, and it detects admissibility.

\begin{proposition}
\label{prop-singular-series}
The product defining $\mathfrak{S}(\mathcal{H})$ converges absolutely, and $\mathfrak{S}(\mathcal{H}) > 0$ if and only if $\mathcal{H}$ is admissible. If $k = 1$, then $\mathfrak{S}(\mathcal{H}) = 1$. If $k \ge 2$ and $p \equiv 3 \bmod 4$ divides none of the differences $h - h'$ with $h \ne h'$ in $\mathcal{H}$, then
\begin{equation*}
1 - \frac{(k - 1)^{2}}{p^{2}} \le \frac{\delta_{\mathcal{H}}(p)}{\delta_{p}^{k}} = \left(1 + \frac{1}{p}\right)^{k - 1} \left(1 - \frac{k - 1}{p}\right) \le 1.
\end{equation*}
\end{proposition}

For example, no prime divides the difference of $\{0, 1\}$. The integers $n$ with $n, n + 1 \in S_{2}$ are those with $n \equiv 0 \bmod 4$ and $n \in S_{2}$, of density $1/8$, and those with $n \equiv 1 \bmod 8$, also of density $1/8$; so $\delta_{\{0, 1\}}(2) = 1/4 = \delta_{2}^{2}$ by Proposition~\ref{prop-local-densities}(i) and~(ii), and
\begin{equation}
\label{eq-singular-series-of-a-pair}
\mathfrak{S}(\{0, 1\}) = \prod_{p \, \equiv \, 3 \bmod 4} \left(1 - \frac{1}{p^{2}}\right) = \frac{1}{2K^{2}} = 0.856108\ldots.
\end{equation}

Besides the translations of Proposition~\ref{prop-local-densities}(i), the singular series is unchanged by dilation by a positive integer all of whose prime factors are $\equiv 1 \bmod 4$.

\begin{proposition}
\label{prop-dilation-of-the-singular-series}
Let $m \ge 1$ be an integer all of whose prime factors are $\equiv 1 \bmod 4$. Then $\mathfrak{S}(t + m\mathcal{H}) = \mathfrak{S}(\mathcal{H})$ for every integer $t$.
\end{proposition}

\begin{remark}
\label{rem-reflection}
The proposition does not extend to $m = -1$: although $\{0, 3, 4\} = 4 - \{0, 1, 4\}$, we have
\begin{equation*}
\mathfrak{S}(\{0, 1, 4\}) = \frac{3}{2} \, \mathfrak{S}(\{0, 3, 4\}).
\end{equation*}
Indeed, at a prime $p \equiv 3 \bmod 4$, Lemma~\ref{lem-local-sets} gives $x \in S_{p}$ if and only if $-x \in S_{p}$, so the integers $n$ with $n - \mathcal{H} \subset S_{p}$ are the negatives of those with $n + \mathcal{H} \subset S_{p}$, and $\mathcal{H}$ and $-\mathcal{H}$ have the same factor at $p$ by Proposition~\ref{prop-local-densities}(i).

At $2$ they differ. Take first $\{0, 1, 4\}$. By the computation before~\eqref{eq-singular-series-of-a-pair}, $n$ and $n + 1$ both lie in $S_{2}$ if and only if $n \equiv 1 \bmod 8$, or $n = 4j$ with $j \in S_{2}$; and since $4j$ and $j$ are both $0$ or have the same $2$-free part, $n = 4j$ and $n + 4$ both lie in $S_{2}$ if and only if $j$ and $j + 1$ do, a condition of density $1/4$. Since $n + 4 \equiv 5 \bmod 8$ lies in $S_{2}$ when $n \equiv 1 \bmod 8$, the two cases have densities $1/8$ and $1/16$.

For $\{0, 3, 4\}$, if $n$ is even, then $n + 3 \in S_{2}$ forces $n \equiv 2 \bmod 4$, then $n \in S_{2}$ forces $n \equiv 2 \bmod 8$, and $n + 4 \equiv 6 \bmod 8$ is not in $S_{2}$; if $n$ is odd, then $n, n + 4 \in S_{2}$ forces $n = 4j + 1$, and $n + 3 = 4(j + 1) \in S_{2}$ if and only if $j + 1 \in S_{2}$, which holds for $n$ in a set of density $1/8$. So
\begin{equation*}
\delta_{\{0, 1, 4\}}(2) = \frac{1}{8} + \frac{1}{16} = \frac{3}{16} \qquad \text{and} \qquad \delta_{\{0, 3, 4\}}(2) = \frac{1}{8},
\end{equation*}
and the factors at $2$ are in the ratio $3/2$.
\end{remark}

With the singular series and the density $\rho$ of Definition~\ref{def-density-of-s}, Conjecture~\ref{conj-qualitative} takes a quantitative form: one factor $\rho$ for each element of $\mathcal{H}$, corrected by $\mathfrak{S}(\mathcal{H})$ for the dependence of the events $n + h \in \mathbb{B}$ at the primes.

\begin{conjecture}
\label{conj-quantitative}
If $\mathcal{H}$ is admissible, then
\begin{equation*}
B_{\mathcal{H}}(x) \sim \mathfrak{S}(\mathcal{H}) \int_{2}^{x} \rho(t)^{k} \, dt \qquad (x \to \infty).
\end{equation*}
\end{conjecture}

By Corollary~\ref{cor-properties-of-rho}, $\rho(t) \sim K/\sqrt{\log t}$, so the conjecture says equivalently that
\begin{equation*}
B_{\mathcal{H}}(x) \sim \mathfrak{S}(\mathcal{H}) \frac{K^{k} x}{(\log x)^{k/2}} \qquad (x \to \infty),
\end{equation*}
and for $\mathcal{H} = \{0\}$ it is Landau's theorem.

To leading order the conjecture is Conjecture~1.1 of~\cite{FKR2017}, in which $x (B(x)/x)^{k}$ stands in place of the integral; its authors count $n = 0$ as well, which changes nothing here. By~\eqref{eq-rho-against-b-over-x} and an integration by parts, the two main terms agree to relative order $1/\log x$: up to a factor $1 + O_{k}((\log x)^{-2})$, both are
\begin{equation*}
\mathfrak{S}(\mathcal{H}) \frac{K^{k} x}{(\log x)^{k/2}} \left(1 + \frac{k(1 + \beta)}{2 \log x}\right).
\end{equation*}
For $k \ge 2$ they first differ at relative order $(\log x)^{-2}$; for $k = 1$ they differ by $O(x e^{-c\sqrt{\log x}})$, by Corollary~\ref{cor-properties-of-rho}(ii).

David, Devin, Nam and Schlitt~\cite[Conjecture~3.1]{DDNS2022} restate the conjecture of~\cite{FKR2017}, with the same singular series. They extend it to integers $n$ in a residue class modulo a prime $q$, with $q \equiv 1 \bmod 4$~\cite[Conjecture~3.2]{DDNS2022}, where the main term gains the factor $1/q$ and the singular series is unchanged, since $q$ imposes no condition. In a refined form~\cite[Conjecture~3.3]{DDNS2022} they replace each factor $K/\sqrt{\log x}$ by the mean density up to $x$ of $\mathbb{B}$ in the residue class of $n + h$ modulo $q$, that is, $q/x$ times the number of its elements up to $x$, to relative order $1/\log x$. Summed over the residue classes, these main terms agree to relative order $1/\log x$ with that of Conjecture~\ref{conj-quantitative}.

\subsection{Comparison with known bounds}
\label{subsec-comparison-with-known-bounds}

For an admissible set the conjecture predicts the order of magnitude $x/(\log x)^{k/2}$ and, through $\mathfrak{S}(\mathcal{H})$, how $B_{\mathcal{H}}(x)$ depends on $\mathcal{H}$. Several upper bounds of the conjectured order are known, and a lower bound for $\{0, 1\}$ and the pairs that follow from it. For pairs the singular series has a closed form, given by the next proposition, and the known upper bound has the conjectured dependence on $\mathcal{H}$ as well.

\begin{proposition}
\label{prop-singular-series-of-pairs}
Let $h \ge 1$ be an integer. Then
\begin{equation*}
\mathfrak{S}(\{0, h\}) = \frac{1}{2K^{2}} \prod_{\substack{p \, \mid \, h \\ p \, \equiv \, 3 \bmod 4}} \left(1 + \frac{1}{p} + \cdots + \frac{1}{p^{\nu_{p}(h)}}\right) \times \begin{cases} 1 & \text{if $h$ is odd}, \\[1ex] 2 - 3 \cdot 2^{-\nu_{2}(h)} & \text{if $h$ is even}. \end{cases}
\end{equation*}
\end{proposition}

In particular, the condition on $m$ in Proposition~\ref{prop-dilation-of-the-singular-series} cannot be relaxed to $m \in \mathbb{B}$, even with $m \equiv 1 \bmod 4$: dilating $\{0, 1\}$ by $2$ and by $9$ multiplies its singular series by $1/2$ and $13/9$ respectively. In Proposition~\ref{prop-singular-series-of-pairs}, the factor at $2$ lies in $[1/2, 2)$, and each factor of the product over $p \mid h$ lies between $1 + 1/p$ and $(1 - 1/p)^{-1}$, whose quotient is $(1 - 1/p^{2})^{-1}$. As the product of the $(1 - 1/p^{2})^{-1}$ over the primes $p \equiv 3 \bmod 4$ is $2K^{2}$, it follows that
\begin{equation}
\label{eq-order-of-the-singular-series-of-pairs}
\mathfrak{S}(\{0, h\}) \asymp \prod_{\substack{p \, \mid \, h \\ p \, \equiv \, 3 \bmod 4}} \left(1 + \frac{1}{p}\right) \qquad (h \ge 1).
\end{equation}

So for pairs the conjecture predicts that $B_{\{0, h\}}(x)$ has the order of magnitude of this product times $x/\log x$. Rieger's upper bound, cited in Section~\ref{sec-the-qualitative-conjecture}, has that order. His bound, for the number of $n$ with $n, n + h \in \mathbb{B}$ and $n + h \le t$, holds for every $h \ge 1$ and $t > 1$ with an absolute implied constant; taking $t = x + h \le 2x$ gives, for all integers $h \ge 1$ and $x \ge \max(2, h)$,
\begin{equation*}
B_{\{0, h\}}(x) \ll \frac{x}{\log x} \prod_{\substack{p \, \mid \, h \\ p \, \equiv \, 3 \bmod 4}} \left(1 + \frac{1}{p}\right).
\end{equation*}
The lower bound of Hooley and of Indlekofer, cited there too, is
\begin{equation*}
B_{\{0, 1\}}(x) \gg \frac{x}{\log x} \qquad (x \ge 2),
\end{equation*}
so that Rieger's bound has the right order for $h = 1$. This lower bound improved the bound
\begin{equation*}
B_{\{0, 1\}}(x) \gg_{\epsilon} \frac{x}{(\log x)^{2 \log 2 + \epsilon}} \qquad (x \ge 2, \ \epsilon > 0)
\end{equation*}
of Indlekofer and Schwarz~\cite{IS1972,SCH1972}, as Indlekofer reports~\cite[(1.2)]{IND1974}. Hooley also states the lower bound with Rieger's product for every $h$, for $x$ large enough in terms of $h$~\cite[Theorem~3]{HOO1974}, without proof; by~\eqref{eq-order-of-the-singular-series-of-pairs}, that is the conjectured order of $B_{\{0, h\}}(x)$. For $h \in \mathbb{B}$ a lower bound of that order in $x$, with a constant depending on $h$, follows from the case $h = 1$: if $m$ and $m + 1$ are in $\mathbb{B}$, then so are $h m$ and $h m + h$, by Lemma~\ref{lem-products}, so that
\begin{equation*}
B_{\{0, h\}}(x) \ge B_{\{0, 1\}}\left(\frac{x}{h}\right)
\end{equation*}
for $x \ge h$. The comparison~\eqref{eq-order-of-the-singular-series-of-pairs} is uniform in $h$; a lower bound uniform in $h$ for all $x$ is impossible, since, by the Chinese remainder theorem, for every $X \ge 1$ some $h \ge 1$ has $n + h \notin \mathbb{B}$ for every $1 \le n \le X$.

The two proofs of the lower bound for $\{0, 1\}$ differ. Hooley weights the product of the numbers of representations of $n$ and of $n + 1$ as sums of two squares by a lower-bound sieve function, and appeals to a generalization of Estermann's asymptotic formula for the sum of that product over $n \le x$; Indlekofer applies the Selberg sieve to $n = 16j + 4$, for which $n + 1 = 16j + 5$.

The constant $3/8$ in the literature for $\mathcal{H} = \{0, 1\}$ rests on a hypothesis that is false, so it should be set aside. By~\eqref{eq-singular-series-of-a-pair}, $\mathfrak{S}(\{0, 1\}) = 1/(2K^{2})$, so the conjecture predicts
\begin{equation*}
B_{\{0, 1\}}(x) \sim \frac{x}{2 \log x} \qquad (x \to \infty).
\end{equation*}
Connors and Keating~\cite{CK1997} found the constant $1/2$ as well.

Iwaniec~\cite[Corollary~2, (2.3)]{IWA1976} states instead an asymptotic formula for the number of $n < N$ with $n, n + 1 \in \mathbb{B}$, with leading term $(3/8) N/\log N$; Freiberg, Kurlberg and Rosenzweig~\cite{FKR2017} noted the disagreement, and described the formula as deduced from an analogue of the Elliott--Halberstam conjecture. Iwaniec does not prove the formula outright, and he omits its deduction: he says that it follows from his main theorem in the same way as his first corollary, and writes ``Therefore we shall not give the details''~\cite[p.~73]{IWA1976}. The formula is for $\epsilon > (\log \log N)/\log N$; its leading term has a relative error that is $O$ of a fixed positive power of $\epsilon$, and it carries a remainder bounded by $\mathcal{E}(N, N^{1 - \epsilon}) + \mathcal{E}(N/2, N^{1 - \epsilon})$. He notes that the asymptotic formula would follow from $\mathcal{E}(N, N^{1 - \epsilon}) = o(N/\log N)$~\cite[p.~74]{IWA1976}. Here $\mathcal{E}(X, Q)$, which he writes $B(X, Q)$, is
\begin{equation*}
\mathcal{E}(X, Q) := \sum_{q \, < \, Q} \max_{\gcd(a, q) \, = \, 1} \left| \sum_{\substack{n \, \le \, X, \; n \, \in \, \mathbb{B} \\ n \, \equiv \, a \bmod q}} 1 - \frac{1}{\phi(q)} \sum_{\substack{n \, \le \, X, \; n \, \in \, \mathbb{B} \\ \gcd(n, q) \, = \, 1}} 1 \right|,
\end{equation*}
with $\phi$ Euler's function.

As stated, the hypothesis is false. The sum $\mathcal{E}(X, Q)$ compares $\mathbb{B}$ in each reduced residue class modulo $q$ with the uniform distribution on these classes, and $\mathbb{B}$ is not uniform there: no integer $n \equiv 3 \bmod 4$ is in $\mathbb{B}$. So the term $q = 4$ is half the number of odd elements of $\mathbb{B}$ up to $X$. That number is $B(X) - B(X/2)$, since a positive integer $m$ is in $\mathbb{B}$ if and only if $2m$ is, by Lemma~\ref{lem-prime-factor-criterion}. By Landau's theorem, $B(X) - B(X/2) \sim (K/2) X/\sqrt{\log X}$. Hence
\begin{equation*}
\mathcal{E}(N, Q) \ge \left(\frac{K}{4} + o(1)\right) \frac{N}{\sqrt{\log N}}
\end{equation*}
for every $Q > 4$, and the hypothesis fails. The formula therefore proves nothing about $B_{\{0, 1\}}(N)$, and since the deduction is not given, we cannot say where the constant $3/8$ comes from.

For larger sets only upper bounds of the conjectured order are known. Cochrane and Dressler~\cite[Theorem]{CD1987} proved, with the Selberg sieve, that
\begin{equation*}
B_{\{0, 1, 2\}}(x) \ll \frac{x}{(\log x)^{3/2}} \qquad (x \ge 2).
\end{equation*}
Nowak~\cite[Theorem]{NOW2005} extended the sieve bound to every set: if $k \ge 2$ and $x \ge 2$, then
\begin{equation*}
B_{\mathcal{H}}(x) \ll_{k} \frac{x}{(\log x)^{k/2}} \prod_{\substack{p \, \equiv \, 3 \bmod 4 \\ p \, \mid \, h - h' \text{ for some} \\ h \, \ne \, h' \text{ in } \mathcal{H}}} \left(1 + \frac{k}{p}\right),
\end{equation*}
where the implied constant depends only on $k$. Nowak states the bound for $k$ linear forms in $n$ and for norms of ideals in a normal number field; this bound is the case of the field $\mathbb{Q}(i)$ and the forms $n + h$ with $h \in \mathcal{H}$. His sum does not count the at most $k$ integers $n$ with $n + h = 0$ for some $h \in \mathcal{H}$, which changes nothing. For $k = 2$ Rieger's bound is slightly sharper.

For no set with $k \ge 3$ is a lower bound of the conjectured order known. For a general set of three integers the best lower bound claimed is of the form $x^{1/2 + \delta}$, for every $\delta < 25/278$, in the unrefereed preprint of Iyer and Claude~\cite{IC2026}, cited in Section~\ref{sec-the-qualitative-conjecture}, and the best known by elementary means is the lower bound of the form $x^{1/2 - \epsilon}$ of Theorem~\ref{thm-sets-of-three}. For the sets of Proposition~\ref{prop-translates-of-squares} with $k \ge 4$, the best lower bound known is of the form $x^{1/2}$.

\subsection{A random model}
\label{subsec-a-random-model}

We derive Conjecture~\ref{conj-quantitative} from a model of $\mathbb{B}$ in which, as in Granville's refinement of Cram\'er's model for the primes~\cite[pp.~23--24]{GRA1995}, the small primes are treated exactly and everything else at random.

Fix a cutoff $z \ge 2$, and say that an integer $n$ \emph{passes the tests up to $z$} if $n \in S_{p}$ for every prime $p \le z$. By Proposition~\ref{prop-local-densities}(i), with $\mathcal{H} = \{0\}$, the integers that pass the tests up to $z$ have density
\begin{equation*}
\delta(z) := \prod_{p \, \le \, z} \delta_{p}.
\end{equation*}
An integer that fails a test is not in $\mathbb{B}$, by Lemma~\ref{lem-local-sets}. In the model, an integer $n$ that fails a test is never ``in $\mathbb{B}$'', and an integer $n$ that passes the tests up to $z$ is ``in $\mathbb{B}$'' with probability $\rho(n)/\delta(z)$, independently of the other integers; we take $n$ large enough that $\rho(n) \le \delta(z)$. Averaged over an interval around $n$ whose length tends to infinity more slowly than $n$, the ``elements of $\mathbb{B}$'' then have expected density
\begin{equation*}
\delta(z) \cdot \frac{\rho(n)}{\delta(z)} = \rho(n),
\end{equation*}
which is the density of $\mathbb{B}$ near $n$ in the sense of Corollary~\ref{cor-properties-of-rho}, a density on average.

By Proposition~\ref{prop-local-densities}(i), the integers $n$ with $n + \mathcal{H} \subset S_{p}$ for every $p \le z$ have density equal to the product of the $\delta_{\mathcal{H}}(p)$ over the primes $p \le z$. So in the model, for $n$ chosen at random among the integers near a given large number, the $k$ integers $n + h$ are all ``in $\mathbb{B}$'' with probability about
\begin{equation*}
\prod_{p \, \le \, z} \delta_{\mathcal{H}}(p) \cdot \frac{\rho(n)^{k}}{\delta(z)^{k}} = \prod_{p \, \le \, z} \frac{\delta_{\mathcal{H}}(p)}{\delta_{p}^{k}} \cdot \rho(n)^{k},
\end{equation*}
since $\rho(n + h) \sim \rho(n)$. The product over $p \le z$ is a partial product of $\mathfrak{S}(\mathcal{H})$, and the partial products tend to $\mathfrak{S}(\mathcal{H})$ as $z \to \infty$ by Proposition~\ref{prop-singular-series}. Summing over $n \le x$, and letting $z$ tend to infinity slowly, gives heuristically the main term of Conjecture~\ref{conj-quantitative}.

The singular series thus measures how far the conditions at the small primes make the events $n + h \in \mathbb{B}$ depend on one another. A model with no such dependence, in which each $n$ is in $\mathbb{B}$ with probability $\rho(n)$ independently, amounts to $\mathfrak{S}(\mathcal{H}) = 1$ for every $\mathcal{H}$. That is false already for pairs, since $\mathfrak{S}(\{0, 1\}) = 0.856\ldots$, and for larger sets the singular series can vanish: $\mathfrak{S}(\{0, 1, 2, 3\}) = 0$ by Proposition~\ref{prop-singular-series} and Example~\ref{ex-sets-that-are-not-admissible}.

The assumption is that the primes $p > z$ do not make these events depend on one another, so that the model is right for some cutoff $z$ tending to infinity with $n$; and $z$ cannot be too large. Large primes do test membership in $\mathbb{B}$: if $q < q'$ are primes $\equiv 3 \bmod 4$, then $n = q q'$ passes the tests at every prime $p < q$, the prime $2$ included, but $n \notin \mathbb{B}$. On the other hand, for $n \ge 4$ the tests up to $\sqrt{n}$ decide membership exactly.

\begin{proposition}
\label{prop-tests-up-to-the-square-root}
(i) An integer $n \ge 4$ belongs to $\mathbb{B}$ if and only if it passes the tests up to $\sqrt{n}$.

(ii) As $z \to \infty$,
\begin{equation*}
\delta(z) \sim \frac{K}{2} \left(\frac{\pi}{e^{\gamma} \log z}\right)^{1/2}.
\end{equation*}
In particular,
\begin{equation*}
\lim_{x \to \infty} \frac{\rho(x)}{\delta(\sqrt{x})} = \left(\frac{2e^{\gamma}}{\pi}\right)^{1/2} = 1.064831\ldots.
\end{equation*}
\end{proposition}

So with $z = \sqrt{n}$, an integer that passes the tests is in $\mathbb{B}$, while the model gives it the probability $\rho(n)/\delta(\sqrt{n})$, which tends to $1.0648\ldots$ and so eventually exceeds~$1$. The density $\delta(\sqrt{x})$ that the tests would have if they were independent is smaller than the density $\rho(x)$ that, by Proposition~\ref{prop-tests-up-to-the-square-root}(i) and Corollary~\ref{cor-properties-of-rho}, they actually have on average near $x$. For the primes the discrepancy goes the other way: sieving by the primes up to $\sqrt{x}$ as if they acted independently predicts $2e^{-\gamma} = 1.1229\ldots$ times the true density of the primes near $x$~\cite[p.~13]{GRA1995}, and the corresponding probability in Granville's model, with the cutoff $\sqrt{n}$, tends to $e^{\gamma}/2 = 0.8905\ldots$. As Granville does for the primes, we take $z$ to tend to infinity with $n$, but far more slowly than $\sqrt{n}$, with $\log z = o(\log n)$.

\subsection{Proofs for the singular series and the model}
\label{subsec-proofs-for-the-singular-series-and-the-model}

The densities of Proposition~\ref{prop-local-densities} are reached through sets of integers defined modulo $p^{\alpha}$, which differ from the sets defined by the conditions $n + h \in S_{p}$ only on integers with $n + h$ divisible by a high power of $p$. For a prime $p$ and an integer $\alpha \ge 1$ let
\begin{equation*}
A_{\alpha}(p) := \{n \in \mathbb{Z} : \text{$n + h \equiv \square + \square \bmod p^{\alpha}$ for every $h \in \mathcal{H}$}\},
\end{equation*}
a union of residue classes modulo $p^{\alpha}$, and let $c_{\alpha}(p)$ be the proportion of the residues modulo $p^{\alpha}$ that it contains. Let $T_{p}(\mathcal{H})$ be the set of integers $n$ with $n + \mathcal{H} \subset S_{p}$, the local analogue of the set $T(\mathcal{H})$ of the proof of Theorem~\ref{thm-sets-of-three}.

\begin{lemma}
\label{lem-approximation-by-residue-classes}
For every prime $p$ and $\alpha \ge 1$ we have $A_{\alpha + 1}(p) \subset A_{\alpha}(p)$ and $T_{p}(\mathcal{H}) \subset A_{\alpha}(p)$, and every $n \in A_{\alpha}(p) \setminus T_{p}(\mathcal{H})$ has $n + h \equiv 0 \bmod p^{\alpha - 1}$ for some $h \in \mathcal{H}$.
\end{lemma}

\begin{proof}
A congruence modulo $p^{\alpha + 1}$ implies the same congruence modulo $p^{\alpha}$, which gives the first inclusion, and the second holds by the definition of $S_{p}$. Let $n \in A_{\alpha}(p)$, and suppose that $n + h \not\equiv 0 \bmod p^{\alpha - 1}$ for every $h \in \mathcal{H}$; we show that $n \in T_{p}(\mathcal{H})$. Let $h \in \mathcal{H}$ and $x = n + h$, so that $x \ne 0$ and $\nu_{p}(x) \le \alpha - 2$. If $p \equiv 1 \bmod 4$, then $x \in S_{p} = \mathbb{Z}$. If $p \equiv 3 \bmod 4$, then $\nu_{p}(x) < \alpha$ and $x \equiv \square + \square \bmod p^{\alpha}$, so $\nu_{p}(x)$ is even by Lemma~\ref{lem-two-squares-modulo-prime-powers}(ii), and $x \in S_{p}$ by Lemma~\ref{lem-local-sets}. If $p = 2$, then $\nu_{2}(x) \le \alpha - 2$, so the $2$-free part of $x$ is $1 \bmod 4$ by Lemma~\ref{lem-two-squares-modulo-prime-powers}(iii), and $x \in S_{2}$ by Lemma~\ref{lem-local-sets}.
\end{proof}

\begin{proof}[Proof of Proposition~\ref{prop-local-densities}]
\proofstep{(i)} Since $A_{\alpha + 1}(p) \subset A_{\alpha}(p)$, and both are unions of residue classes modulo $p^{\alpha + 1}$, we have $c_{\alpha + 1}(p) \le c_{\alpha}(p)$, so the limit $\delta_{\mathcal{H}}(p) = \lim_{\alpha \to \infty} c_{\alpha}(p)$ exists. Let $P$ be a finite set of primes, fix $\alpha \ge 1$, and put
\begin{equation*}
\begin{gathered}
T_{P}(\mathcal{H}) := \bigcap_{p \, \in \, P} T_{p}(\mathcal{H}), \qquad A_{\alpha}(P) := \bigcap_{p \, \in \, P} A_{\alpha}(p), \\[1ex]
c_{\alpha}(P) := \prod_{p \, \in \, P} c_{\alpha}(p), \qquad q := \prod_{p \, \in \, P} p^{\alpha}.
\end{gathered}
\end{equation*}
By the Chinese remainder theorem, $A_{\alpha}(P)$ is a union of residue classes modulo $q$ that contains a proportion $c_{\alpha}(P)$ of them. By Lemma~\ref{lem-approximation-by-residue-classes}, it contains $T_{P}(\mathcal{H})$, and every integer it contains outside $T_{P}(\mathcal{H})$ lies in the set $\mathcal{X}$ of integers $n$ with $n + h \equiv 0 \bmod p^{\alpha - 1}$ for some $p \in P$ and $h \in \mathcal{H}$. Hence, for all real $y$ and $Y \ge 1$,
\begin{equation*}
c_{\alpha}(P) Y - q - \#(\mathcal{X} \cap (y, y + Y]) \le \#(T_{P}(\mathcal{H}) \cap (y, y + Y]) \le c_{\alpha}(P) Y + q,
\end{equation*}
and
\begin{equation*}
\#(\mathcal{X} \cap (y, y + Y]) \le k \sum_{p \, \in \, P} \left(\frac{Y}{p^{\alpha - 1}} + 1\right).
\end{equation*}
Dividing by $Y$ and letting $Y \to \infty$, we find that, uniformly in $y$, every limit point of
\begin{equation*}
\frac{\#(T_{P}(\mathcal{H}) \cap (y, y + Y])}{Y}
\end{equation*}
lies in the interval
\begin{equation*}
\left[c_{\alpha}(P) - k \sum_{p \, \in \, P} \frac{1}{p^{\alpha - 1}}, \ c_{\alpha}(P)\right].
\end{equation*}
As $\alpha \to \infty$, the left endpoint and $c_{\alpha}(P)$ both tend to the product of the $\delta_{\mathcal{H}}(p)$ over $p \in P$, which is therefore the density of $T_{P}(\mathcal{H})$. Translating $\mathcal{H}$ by $t$ translates $T_{p}(\mathcal{H})$ by $-t$, which does not change its density.

\proofstep{(ii)} If $p \equiv 1 \bmod 4$, then $T_{p}(\mathcal{H}) = \mathbb{Z}$ by Lemma~\ref{lem-local-sets}. Let $p \equiv 3 \bmod 4$. By Lemma~\ref{lem-local-sets}, $S_{p}$ consists of $0$ and the nonzero $x$ with $\nu_{p}(x)$ even. The integers $x$ with $\nu_{p}(x) = j$ have density $p^{-j}(1 - 1/p)$, and those divisible by $p^{J}$ have density $p^{-J}$, so, letting $J \to \infty$, we find that $S_{p}$ has density
\begin{equation*}
\sum_{\substack{j \, \ge \, 0 \\ j \text{ even}}} \frac{1}{p^{j}} \left(1 - \frac{1}{p}\right) = \frac{1 - 1/p}{1 - 1/p^{2}} = \frac{p}{p + 1}.
\end{equation*}
Similarly $S_{2}$ consists of $0$ and the $x \equiv 2^{j} \bmod 2^{j + 2}$ with $j \ge 0$, a set of density $1/4 + 1/8 + \cdots = 1/2$. By (i), these densities are $\delta_{p}$ and $\delta_{2}$.

\proofstep{(iii)} If $\delta_{\mathcal{H}}(p) > 0$, then $T_{p}(\mathcal{H})$ is not empty by (i), and $\mathcal{H}$ is admissible at $p$ by Theorem~\ref{thm-admissibility-test}. Conversely, suppose that $\mathcal{H}$ is admissible at $p$. By Theorem~\ref{thm-admissibility-test} there is an integer $n_{0}$ with $n_{0} + \mathcal{H} \subset S_{p} \setminus \{0\}$. By Lemma~\ref{lem-a-residue-class-in-the-local-set}, with $E_{p}$ as there, $T_{p}(\mathcal{H})$ contains a residue class modulo $p^{E_{p}}$, and $\delta_{\mathcal{H}}(p) \ge p^{-E_{p}} > 0$ by (i).

\proofstep{(iv)} The elements of $\mathcal{H}$ lie in distinct residue classes modulo $p$, so $k \le p$, and for each integer $n$ at most one of the $n + h$ is divisible by $p$. If none is, then all lie in $S_{p}$; these $n$ form $p - k$ residue classes modulo $p$, of density $(p - k)/p$. If $p \mid n + h_{0}$ with $h_{0} \in \mathcal{H}$, then $n \in T_{p}(\mathcal{H})$ if and only if $n + h_{0} \in S_{p} \cap p\mathbb{Z}$, a condition of density
\begin{equation*}
\frac{p}{p + 1} - \left(1 - \frac{1}{p}\right) = \frac{1}{p(p + 1)}
\end{equation*}
by (ii), since $S_{p}$ contains every integer prime to $p$. Adding over the $k$ choices of $h_{0}$, we find that $T_{p}(\mathcal{H})$ has density
\begin{equation*}
\frac{p - k}{p} + \frac{k}{p(p + 1)} = \frac{p - k + 1}{p + 1},
\end{equation*}
which is $\delta_{\mathcal{H}}(p)$ by (i).
\end{proof}

\begin{proof}[Proof of Proposition~\ref{prop-singular-series}]
If $k = 1$, then $\delta_{\mathcal{H}}(p) = \delta_{p}$ for every $p$ by translation, and $\mathfrak{S}(\mathcal{H}) = 1$. Let $k \ge 2$, and let $p \equiv 3 \bmod 4$ divide none of the differences of $\mathcal{H}$. By Proposition~\ref{prop-local-densities}(ii) and (iv), with $t := 1/p$,
\begin{equation*}
\frac{\delta_{\mathcal{H}}(p)}{\delta_{p}^{k}} = \frac{p - k + 1}{p + 1} \left(\frac{p + 1}{p}\right)^{k} = (1 + t)^{k - 1} (1 - (k - 1)t).
\end{equation*}
Since $k \le p$, we have $0 \le (k - 1)t < 1$. Bernoulli's inequality gives $(1 + t)^{k - 1} \ge 1 + (k - 1)t$, and so the factor is at least $1 - (k - 1)^{2} t^{2}$. It also gives $1 - (k - 1)t \le (1 - t)^{k - 1}$, whence the factor is at most $(1 - t^{2})^{k - 1} \le 1$. This proves the displayed bounds.

The factor of $\mathfrak{S}(\mathcal{H})$ at each prime $p \equiv 1 \bmod 4$ is $1$, by Proposition~\ref{prop-local-densities}(ii), and the primes $p \equiv 3 \bmod 4$ dividing none of the differences contribute factors in $[1 - (k - 1)^{2}/p^{2}, 1]$, all positive. As the series of the $1/p^{2}$ converges, the product of these factors converges absolutely to a positive number. The remaining primes, $2$ and the primes $p \equiv 3 \bmod 4$ dividing some difference, are finite in number, and the factor at each is positive if and only if $\mathcal{H}$ is admissible at $p$, by Proposition~\ref{prop-local-densities}(iii). Finally $\mathcal{H}$ is admissible at every other prime by Theorem~\ref{thm-admissibility-test}(i), since a prime $p \equiv 3 \bmod 4$ dividing none of the differences puts the elements of $\mathcal{H}$ in distinct residue classes modulo $p$. So $\mathfrak{S}(\mathcal{H}) > 0$ if and only if $\mathcal{H}$ is admissible.
\end{proof}

\begin{proof}[Proof of Proposition~\ref{prop-dilation-of-the-singular-series}]
By Proposition~\ref{prop-local-densities}(i) we may take $t = 0$. The set $m\mathcal{H}$ has $k$ elements, so it suffices to show that $\delta_{m\mathcal{H}}(p) = \delta_{\mathcal{H}}(p)$ for every prime $p$. If $p \mid m$, then $p \equiv 1 \bmod 4$, and both are $1$ by Proposition~\ref{prop-local-densities}(ii). Let $p \nmid m$, and let $\alpha \ge 1$. By Lemma~\ref{lem-prime-factor-criterion}, $m = r^{2} + s^{2}$ with integers $r$ and $s$, and if $y \equiv u^{2} + v^{2} \bmod p^{\alpha}$, then
\begin{equation*}
m y \equiv (ru - sv)^{2} + (rv + su)^{2} \bmod p^{\alpha}.
\end{equation*}
Let $\bar{m}$ be an inverse of $m$ modulo $p^{\alpha}$. Since $\bar{m} \equiv m \bar{m}^{2} \bmod p^{\alpha}$, the same identity shows that $\bar{m} y \equiv \square + \square \bmod p^{\alpha}$ whenever $y \equiv \square + \square \bmod p^{\alpha}$. Hence, for every integer $y$,
\begin{equation*}
y \equiv \square + \square \bmod p^{\alpha} \qquad \text{if and only if} \qquad m y \equiv \square + \square \bmod p^{\alpha}.
\end{equation*}
As $a$ runs through the residues modulo $p^{\alpha}$, so does $m a$, and $m a + m h = m(a + h)$; so the number of residues $a$ modulo $p^{\alpha}$ with $a + m h \equiv \square + \square \bmod p^{\alpha}$ for every $h \in \mathcal{H}$ equals the number with $a + h \equiv \square + \square \bmod p^{\alpha}$ for every $h \in \mathcal{H}$. Letting $\alpha \to \infty$ gives $\delta_{m\mathcal{H}}(p) = \delta_{\mathcal{H}}(p)$.
\end{proof}

\begin{proof}[Proof of Proposition~\ref{prop-singular-series-of-pairs}]
Put $\mathcal{H} := \{0, h\}$. By Proposition~\ref{prop-local-densities}, the factor of $\mathfrak{S}(\mathcal{H})$ at a prime $p \equiv 1 \bmod 4$ is $1$, and $\delta_{\mathcal{H}}(p)$ is the density of the integers $n$ with $n \in S_{p}$ and $n + h \in S_{p}$, which the two integers $n = 0$ and $n = -h$ do not affect. We use the description of $S_{p}$ in Lemma~\ref{lem-local-sets}, and that the integers $n$ with $\nu_{p}(n) = j$ have density $p^{-j}(1 - 1/p)$. The densities of the infinitely many classes of $n$ that we distinguish add up, as in the proof of Proposition~\ref{prop-local-densities}(ii): for $J \ge 1$ the integers $n$ with $p^{J} \mid n$ or $p^{J} \mid n + h$ number at most $2(Y/p^{J} + 1)$ in every interval of length $Y$, and we let $J \to \infty$.

Let $p \equiv 3 \bmod 4$, put $e := \nu_{p}(h)$, and let $n \notin \{0, -h\}$ have $\nu_{p}(n) = j$. If $j < e$, then $\nu_{p}(n + h) = j$, and $n$ and $n + h$ lie in $S_{p}$ if and only if $j$ is even. If $j > e$, then $\nu_{p}(n + h) = e$, and both lie in $S_{p}$ if and only if $j$ and $e$ are even. If $j = e$, then $n \in S_{p}$ if and only if $e$ is even, and then $n + h \in S_{p}$ in two cases: when $\nu_{p}(n + h) = e$, which holds on a set of density $p^{-e}(1 - 1/p) - p^{-e - 1} = (p - 2) p^{-e - 1}$, and when $\nu_{p}(n + h)$ is even and at least $e + 2$, which forces $\nu_{p}(n) = e$ and holds on a set of density $p^{-e - 1}/(p + 1)$. When $e$ is even, the integers with $\nu_{p}(n)$ even and at least $e + 2$ also have density $p^{-e - 1}/(p + 1)$. If $e$ is odd, only the $n$ with $j < e$ count, and
\begin{equation*}
\delta_{\mathcal{H}}(p) = \sum_{\substack{0 \, \le \, j \, < \, e \\ j \text{ even}}} \frac{1}{p^{j}} \left(1 - \frac{1}{p}\right) = \frac{p}{p + 1} \left(1 - \frac{1}{p^{e + 1}}\right).
\end{equation*}
If $e$ is even, then
\begin{equation*}
\delta_{\mathcal{H}}(p) = \frac{p}{p + 1} \left(1 - \frac{1}{p^{e}}\right) + \frac{2}{(p + 1) p^{e + 1}} + \frac{p - 2}{p^{e + 1}} = \frac{p}{p + 1} \left(1 - \frac{1}{p^{e + 1}}\right)
\end{equation*}
as well. Since $\delta_{p} = p/(p + 1)$, in both cases
\begin{equation*}
\frac{\delta_{\mathcal{H}}(p)}{\delta_{p}^{2}} = \left(1 + \frac{1}{p}\right) \left(1 - \frac{1}{p^{e + 1}}\right) = \left(1 - \frac{1}{p^{2}}\right) \left(1 + \frac{1}{p} + \cdots + \frac{1}{p^{e}}\right).
\end{equation*}

Let $p = 2$, write $h = 2^{e} m$ with $m$ odd, and let $n \notin \{0, -h\}$ have $\nu_{2}(n) = j$ and $2$-free part $a$. The $n$ with $\nu_{2}(n) = j$ have density $2^{-j - 1}$, and their $2$-free parts are equidistributed among the odd residue classes modulo every power of $2$. If $j \le e - 2$, the $2$-free part of $n + h$ is $a + 2^{e - j} m \equiv a \bmod 4$, so both lie in $S_{2}$ if and only if $a \equiv 1 \bmod 4$: density $2^{-j - 2}$. If $j = e - 1$, it is $a + 2m \equiv a + 2 \bmod 4$, and not both lie in $S_{2}$. If $j = e$, then $n + h = 2^{e}(a + m)$; as $a$ runs through the class $1 \bmod 4$, the even number $a + m$ runs through a residue class modulo $4$, and its $2$-free part is $1 \bmod 4$ with density one half, in the class $2 \bmod 4$ because that happens when $a + m \equiv 2 \bmod 8$, and in the class $0 \bmod 4$ because $(a + m)/4$ runs through all the integers, of which those in $S_{2}$ have density $\delta_{2} = 1/2$: density $2^{-e - 3}$. If $j = e + 1$, the $2$-free part of $n + h$ is $m + 2a \equiv m + 2 \bmod 4$, and if $j \ge e + 2$ it is $m \bmod 4$; so these $n$ contribute $2^{-e - 3}$ if $m \equiv 3 \bmod 4$, and the sum of the $2^{-j - 2}$ over $j \ge e + 2$, which is again $2^{-e - 3}$, if $m \equiv 1 \bmod 4$. Adding up, we find that $\delta_{\mathcal{H}}(2) = 1/4$ if $h$ is odd, and
\begin{equation*}
\delta_{\mathcal{H}}(2) = \sum_{0 \, \le \, j \, \le \, e - 2} \frac{1}{2^{j + 2}} + \frac{2}{2^{e + 3}} = \frac{1}{2} - \frac{1}{2^{e}} + \frac{1}{2^{e + 2}} = \frac{1}{4} \left(2 - \frac{3}{2^{e}}\right)
\end{equation*}
if $h$ is even. Since $\delta_{2} = 1/2$, the factor at $2$ is $1$ or $2 - 3 \cdot 2^{-e}$. Multiplying the factors, and using that the product of the $1 - 1/p^{2}$ over the primes $p \equiv 3 \bmod 4$ is $1/(2K^{2})$ by the definition of $K$, gives the proposition.
\end{proof}

The second part of Proposition~\ref{prop-tests-up-to-the-square-root} is Mertens' theorem with half the primes removed. Mertens proved both the theorem itself and the product formula for $L(1, \chi)$ that removes the primes $p \equiv 1 \bmod 4$.

\begin{lemma}
\label{lem-mertens-for-primes-three-mod-four}
As $z \to \infty$,
\begin{equation*}
\prod_{\substack{p \, \le \, z \\ p \, \equiv \, 3 \bmod 4}} \left(1 + \frac{1}{p}\right) \sim \frac{1}{K} \left(\frac{e^{\gamma} \log z}{\pi}\right)^{1/2}.
\end{equation*}
\end{lemma}

\begin{proof}
For $z \ge 3$ let $\Pi_{1}^{-}(z)$ be the product of $1 - 1/p$ over the primes $p \le z$ with $p \equiv 1 \bmod 4$, and let $\Pi_{3}^{-}(z)$ and $\Pi_{3}^{+}(z)$ be the products of $1 - 1/p$ and of $1 + 1/p$ over the primes $p \le z$ with $p \equiv 3 \bmod 4$. By Mertens' theorem~\cite[p.~53, (15)]{MER1874},
\begin{equation*}
\frac{1}{2} \Pi_{1}^{-}(z) \Pi_{3}^{-}(z) = \prod_{p \, \le \, z} \left(1 - \frac{1}{p}\right) \sim \frac{e^{-\gamma}}{\log z}.
\end{equation*}
Mertens~\cite[p.~57]{MER1874} also proved that the product of $(1 - \chi(p)/p)^{-1}$ over the odd primes converges to $1 - 1/3 + 1/5 - \cdots = \pi/4$, so that $\Pi_{1}^{-}(z) \Pi_{3}^{+}(z) \to 4/\pi$. Finally $\Pi_{3}^{-}(z) \Pi_{3}^{+}(z)$ is the product of $1 - 1/p^{2}$ over the primes $p \le z$ with $p \equiv 3 \bmod 4$, which tends to $1/(2K^{2})$ by the definition of $K$ in Section~\ref{sec-the-counting-function}. Hence
\begin{equation*}
\Pi_{3}^{+}(z)^{2} = \frac{(\Pi_{1}^{-}(z) \Pi_{3}^{+}(z)) (\Pi_{3}^{-}(z) \Pi_{3}^{+}(z))}{\Pi_{1}^{-}(z) \Pi_{3}^{-}(z)} \sim \frac{4}{\pi} \cdot \frac{1}{2K^{2}} \cdot \frac{e^{\gamma} \log z}{2} = \frac{e^{\gamma} \log z}{\pi K^{2}}.
\end{equation*}
\end{proof}

\begin{proof}[Proof of Proposition~\ref{prop-tests-up-to-the-square-root}]
\proofstep{(i)} An element of $\mathbb{B}$ lies in every $S_{p}$ by Lemma~\ref{lem-local-sets}. Conversely, let $n \ge 4$ pass the tests up to $\sqrt{n}$, and suppose that $n \notin \mathbb{B}$. By Lemma~\ref{lem-prime-factor-criterion}, some prime $q \equiv 3 \bmod 4$ divides $n$ to an odd power, and as $n \in S_{q}$ if $q \le \sqrt{n}$, we have $q > \sqrt{n}$. Then $q^{2} > n$, so $q \parallel n$, and no second prime factor of $n$ exceeds $\sqrt{n}$. So every prime $p \equiv 3 \bmod 4$ dividing $n$ other than $q$ is at most $\sqrt{n}$, and divides $n$ to an even power since $n \in S_{p}$. The $2$-free part of $n$ is then $q$ times a product of primes $p \equiv 1 \bmod 4$ and of squares of odd primes, and so is $3 \bmod 4$, contradicting $n \in S_{2}$, which holds since $2 \le \sqrt{n}$. (The integer $3$, for which there is no test, shows that $n \ge 4$ is needed.)

\proofstep{(ii)} By Proposition~\ref{prop-local-densities}(ii), $\delta(z) = \Pi_{3}^{+}(z)^{-1}/2$, with $\Pi_{3}^{+}(z)$ as in the proof of Lemma~\ref{lem-mertens-for-primes-three-mod-four}, which gives the asymptotic formula. With $z = \sqrt{x}$, it gives
\begin{equation*}
\delta(\sqrt{x}) \sim K \left(\frac{\pi}{2 e^{\gamma} \log x}\right)^{1/2},
\end{equation*}
while $\rho(x) \sim K/\sqrt{\log x}$ by Corollary~\ref{cor-properties-of-rho}.
\end{proof}

\section{The refined conjecture}
\label{sec-the-refined-conjecture}

Conjecture~\ref{conj-quantitative} predicts $B_{\mathcal{H}}(x)$ to leading order only. At $x = 10^{9}$ the number of pairs $n, n + 1$ in $\mathbb{B}$ is $0.9\%$ above $x \mathfrak{S}(\{0, 1\}) (B(x)/x)^{2}$, and the number of triples $n, n + 1, n + 2$ is $9.4\%$ above $x \mathfrak{S}(\{0, 1, 2\}) (B(x)/x)^{3}$~\cite[Figures~2 and~3]{FKR2017}. Replacing $x \mathfrak{S}(\mathcal{H}) (B(x)/x)^{k}$ by the main term of Conjecture~\ref{conj-quantitative} changes the prediction only at relative order $(\log x)^{-2}$. This section proposes an effect of relative order $1/\log x$ that accounts for most of the discrepancy, and states a refined conjecture built on it.

The effect comes from valuations. Since
\begin{equation*}
b(2m) = b(m), \qquad b(p^{2} m) = b(m) \quad (p \equiv 3 \bmod 4), \qquad b(pm) = b(m) \quad (p \equiv 1 \bmod 4),
\end{equation*}
an integer divisible by a high power of a prime $p$ (an even power, if $p \equiv 3 \bmod 4$) is in $\mathbb{B}$ about as often as a typical integer of the size left after removing that power, and so more often than a typical integer of its own size. Moreover, the conditions $n + \mathcal{H} \subset S_{p}$ change the distribution of the valuations of the $n + h$. We measure this with local weights, prove that they describe the elements of $\mathbb{B}$ in classes of integers with prescribed valuations, build from them a deformation $\mathfrak{S}(\mathcal{H}; u)$ of the singular series, and state the conjecture with the corresponding main term. We give the proofs in Subsection~\ref{subsec-proofs-for-the-refined-conjecture}.

Throughout this section $\mathcal{H} = \{h_{1}, \ldots, h_{k}\}$. A point of $\mathbb{C}^{k}$ is written $u = (u_{1}, \ldots, u_{k})$, the variable $u_{j}$ going with $h_{j}$; in the local weights, $u$ is a single complex number. The function $g$ and the density $\rho$ are those of Section~\ref{sec-the-counting-function}.

\subsection{Local weights}
\label{subsec-local-weights}

The weight of an integer at a prime depends only on its valuation at that prime and on whether it passes the test there.

\begin{definition}
\label{def-local-weights}
For a complex number $u$ with $\operatorname{Re} u < 1$ put, for odd primes $p$,
\begin{equation*}
r_{p}(u) := \begin{cases} p^{u - 1} & \text{if $p \equiv 1 \bmod 4$}, \\[1ex] p^{2u - 2} & \text{if $p \equiv 3 \bmod 4$}, \end{cases} \qquad c_{p}(u) := \frac{1 - r_{p}(u)}{1 - 1/p}, \qquad c_{2}(u) := 4 (1 - 2^{u - 1}).
\end{equation*}
The \emph{local weight} of an integer $m$ at a prime $p$ is
\begin{equation*}
w_{p}(m; u) := \begin{cases} c_{p}(u) \, p^{u \nu_{p}(m)} & \text{if $m \ne 0$ and $m \in S_{p}$}, \\[1ex] 0 & \text{otherwise}. \end{cases}
\end{equation*}
\end{definition}

At $u = 0$ the weight is a normalized indicator: $c_{p}(0) = 1/\delta_{p}$ by Proposition~\ref{prop-local-densities}(ii), so that $w_{p}(m; 0) = 1/\delta_{p}$ for nonzero $m \in S_{p}$. For $0 < u < 1$ it grows with $\nu_{p}(m)$ on the nonzero elements of $S_{p}$, and for $\operatorname{Re} u < 1$ the constant $c_{p}(u)$ normalizes it to have mean $1$, by a geometric series.

The next proposition explains the weights: they describe how the elements of $\mathbb{B}$ are distributed among classes of integers with prescribed valuations at finitely many primes. For a prime $p$ and an integer $e \ge 0$ let $\lambda_{p}(e)$ be the density of the set of integers $m$ with $\nu_{p}(m) = e$ and $m \in S_{p}$, namely
\begin{equation*}
\lambda_{p}(e) = \begin{cases} p^{-e} (1 - 1/p) & \text{if $p \equiv 1 \bmod 4$, or $p \equiv 3 \bmod 4$ and $e$ is even}, \\[1ex] 0 & \text{if $p \equiv 3 \bmod 4$ and $e$ is odd}, \\[1ex] 2^{-e - 2} & \text{if $p = 2$}, \end{cases}
\end{equation*}
by Lemma~\ref{lem-local-sets}.

\begin{proposition}
\label{prop-valuation-classes}
Let $P$ be a finite set of primes, let $e_{p} \ge 0$ be an integer for each $p \in P$, and let $\mathcal{C}$ be the set of positive integers $m$ with $\nu_{p}(m) = e_{p}$ for every $p \in P$. There is an absolute constant $c > 0$ such that, for $x \ge 2$,
\begin{equation*}
\#\{m \le x : m \in \mathbb{B} \cap \mathcal{C}\} = \prod_{p \, \in \, P} \lambda_{p}(e_{p}) \int_{0}^{1/2} x^{1 - u} g(u) \prod_{p \, \in \, P} w_{p}(p^{e_{p}}; u) \, du + O_{\mathcal{C}}\left(x e^{-c \sqrt{\log x}}\right),
\end{equation*}
where the implied constant depends on $P$ and the $e_{p}$.
\end{proposition}

The product of the $\lambda_{p}(e_{p})$ over $p \in P$ is the density, among the positive integers, of the integers in $\mathcal{C}$ that pass the tests at the primes of $P$, and every element of $\mathbb{B} \cap \mathcal{C}$ is among them. Suppose that this product is positive. Differentiating the main term with respect to $x$, as in Definition~\ref{def-density-of-s}, shows that the elements of $\mathbb{B}$ make up, on average, the proportion
\begin{equation*}
\int_{0}^{1/2} (1 - u) g(u) t^{-u} \prod_{p \, \in \, P} w_{p}(p^{e_{p}}; u) \, du
\end{equation*}
of those integers near $t$. Were the weights frozen at $u = 0$, this would be $\rho(t)$ divided by the product of the $\delta_{p}$ over $p \in P$, the same for every class; the factors $p^{u e_{p}}$ favor the classes with large valuations.

\begin{remark}
\label{rem-a-residue-class-modulo-a-split-prime}
For a prime $q \equiv 1 \bmod 4$ the elements of $\mathbb{B}$ divisible by $q$ are the integers $qm$ with $m \in \mathbb{B}$, so for $x \ge q$ there are $B(x/q)$ positive ones up to $x$, and by Corollary~\ref{cor-landau-expansion}, for $x \ge 3q$,
\begin{equation*}
B\left(\frac{x}{q}\right) = \frac{K x}{q \sqrt{\log x}} \left(1 + \frac{1}{\log x} \left(\frac{1 + \beta}{2} + \frac{\log q}{2}\right) + O_{q}\left(\frac{1}{(\log x)^{2}}\right)\right).
\end{equation*}
The coefficient of $1/\log x$ exceeds that in the expansion of $B(x)/q$ by $(\log q)/2$; this is the case of the residue class $0 \bmod q$ in a theorem of David, Devin, Nam and Schlitt~\cite[Theorem~2.4]{DDNS2022} on $\mathbb{B}$ in residue classes. In terms of the weights, the multiples of $q$ have total weight
\begin{equation*}
\sum_{e \, \ge \, 1} \lambda_{q}(e) w_{q}(q^{e}; u) = q^{u - 1} \qquad (\operatorname{Re} u < 1),
\end{equation*}
whose logarithmic derivative at $u = 0$ is $\log q$; by Watson's lemma (Lemma~\ref{lem-watson}) this raises the coefficient of $1/\log x$ by $(\log q)/2$.
\end{remark}

\subsection{The tilted singular series and the conjecture}
\label{subsec-the-tilted-singular-series-and-the-conjecture}

Averaging the product of the weights of $n + h_{1}, \ldots, n + h_{k}$ at one prime gives the local factor of a deformation of the singular series. To keep the averages finite we truncate the weights: for an integer $\alpha \ge 2$ let
\begin{equation*}
w_{p}^{(\alpha)}(m; u) := \begin{cases} w_{p}(m; u) & \text{if $\nu_{p}(m) \le \alpha - 2$}, \\[1ex] 0 & \text{otherwise}. \end{cases}
\end{equation*}
By Lemma~\ref{lem-local-sets}, the truncated weight $w_{p}^{(\alpha)}(m; u)$ depends only on $m \bmod p^{\alpha}$.

\begin{definition}
\label{def-tilted-singular-series}
For a prime $p$ and $u \in \mathbb{C}^{k}$ with $\operatorname{Re} u_{j} < 1$ for every $j$ put
\begin{equation*}
\mathfrak{S}_{p}(\mathcal{H}; u) := \lim_{\alpha \to \infty} \frac{1}{p^{\alpha}} \sum_{0 \, \le \, a \, < \, p^{\alpha}} \prod_{j \, = \, 1}^{k} w_{p}^{(\alpha)}(a + h_{j}; u_{j}),
\end{equation*}
and, for $u$ in the region
\begin{equation*}
\mathcal{U}_{k} := \{u \in \mathbb{C}^{k} : \operatorname{Re} u_{j} < 1/2 \text{ for every } j\},
\end{equation*}
the \emph{tilted singular series}
\begin{equation*}
\mathfrak{S}(\mathcal{H}; u) := \prod_{p} \mathfrak{S}_{p}(\mathcal{H}; u).
\end{equation*}
\end{definition}

The next proposition shows that the limits exist and the product converges. Part (iv) describes the first derivatives at $u = 0$ through mean valuations. For an integer $\alpha \ge 2$ let $T_{p}^{(\alpha)}(\mathcal{H})$ be the set of residues $a \bmod p^{\alpha}$ with $a + h \in S_{p}$ and $\nu_{p}(a + h) \le \alpha - 2$ for every $h \in \mathcal{H}$, and, if $\mathcal{H}$ is admissible at $p$, so that $T_{p}^{(\alpha)}(\mathcal{H})$ is not empty for $\alpha$ large enough, by Theorem~\ref{thm-admissibility-test} and Lemma~\ref{lem-a-residue-class-in-the-local-set}, put
\begin{equation*}
\mu_{p}(\mathcal{H}; h) := \lim_{\alpha \to \infty} \frac{1}{\# T_{p}^{(\alpha)}(\mathcal{H})} \sum_{a \, \in \, T_{p}^{(\alpha)}(\mathcal{H})} \nu_{p}(a + h) \qquad (h \in \mathcal{H}),
\end{equation*}
the mean valuation of $n + h$ over the integers $n$ with $n + \mathcal{H} \subset S_{p}$.

\begin{proposition}
\label{prop-tilted-singular-series}
(i) For every prime $p$ the limit defining $\mathfrak{S}_{p}(\mathcal{H}; u)$ exists, uniformly on compact subsets of the region of the $u \in \mathbb{C}^{k}$ with $\operatorname{Re} u_{j} < 1$ for every $j$, and is a holomorphic function of $u$ there, real and nonnegative for real $u$. Moreover $\mathfrak{S}_{p}(\{h\}; u) = 1$ and $\mathfrak{S}_{p}(\mathcal{H}; 0) = \delta_{\mathcal{H}}(p)/\delta_{p}^{k}$.

(ii) If $p$ is odd and divides none of the differences $h - h'$ with $h \ne h'$ in $\mathcal{H}$, then
\begin{equation*}
\mathfrak{S}_{p}(\mathcal{H}; u) = \prod_{j \, = \, 1}^{k} c_{p}(u_{j}) \cdot \left(1 - \frac{k}{p} + \left(1 - \frac{1}{p}\right) \sum_{j \, = \, 1}^{k} \frac{r_{p}(u_{j})}{1 - r_{p}(u_{j})}\right).
\end{equation*}

(iii) The product defining $\mathfrak{S}(\mathcal{H}; u)$ converges absolutely and uniformly on compact subsets of $\mathcal{U}_{k}$, and defines a holomorphic function there, with $\mathfrak{S}(\mathcal{H}; 0) = \mathfrak{S}(\mathcal{H})$ and $\mathfrak{S}(\{h\}; u) = 1$. For real $u \in \mathcal{U}_{k}$ we have $\mathfrak{S}(\mathcal{H}; u) > 0$ if and only if $\mathcal{H}$ is admissible.

(iv) If $\mathcal{H}$ is admissible at $p$, then the limits $\mu_{p}(\mathcal{H}; h)$ exist and
\begin{equation*}
\frac{\partial}{\partial u_{j}} \left. \log \mathfrak{S}_{p}(\mathcal{H}; u) \right|_{u = 0} = \left(\mu_{p}(\mathcal{H}; h_{j}) - \mu_{p}(\{0\}; 0)\right) \log p.
\end{equation*}
If $p \equiv 1 \bmod 4$, this derivative is $0$.

(v) The tilted series is bounded on the real cube: $0 \le \mathfrak{S}(\mathcal{H}; u) \ll_{\mathcal{H}} 1$ for $u \in [0, 1/2)^{k}$.
\end{proposition}

So at $u = 0$ the tilted series is the singular series, and, for admissible $\mathcal{H}$, the first derivatives of its logarithm measure how much larger the valuations of the $n + h$ are, on average, when $n + \mathcal{H} \subset S_{p}$ than when only $n + h \in S_{p}$ is required. The primes $p \equiv 1 \bmod 4$ do not contribute to these derivatives. Nor do they contribute to the pure second derivatives, since with every $u_{i}$ but one set to $0$ the other weights at such a prime are $1$, apart from the truncation, which does not affect the limit, and the local factor is the mean of a single weight, which is $1$; for $k \ge 2$ they can contribute to the mixed ones.

The refined main term is obtained from the main term of Conjecture~\ref{conj-quantitative} by writing $\rho(t)^{k}$ as a $k$-fold integral and inserting the tilted series. For $x \ge 2$ put
\begin{equation}
\label{eq-definition-of-refined-main-term}
I_{\mathcal{H}}(x) := \int_{2}^{x} \int_{[0, 1/2)^{k}} \mathfrak{S}(\mathcal{H}; u) \, t^{-u_{1} - \cdots - u_{k}} \prod_{j \, = \, 1}^{k} (1 - u_{j}) g(u_{j}) \, du \, dt.
\end{equation}
The integral converges absolutely, since $g$ is integrable on $(0, 1/2)$ by Lemma~\ref{lem-the-function-g} and $\mathfrak{S}(\mathcal{H}; \cdot)$ is bounded on $[0, 1/2)^{k}$ by Proposition~\ref{prop-tilted-singular-series}(v). If $\mathfrak{S}(\mathcal{H}; u)$ is replaced by its value $\mathfrak{S}(\mathcal{H})$ at $u = 0$, then $I_{\mathcal{H}}(x)$ becomes the main term of Conjecture~\ref{conj-quantitative}, by Definition~\ref{def-density-of-s}.

\begin{conjecture}
\label{conj-refined}
If $\mathcal{H}$ is admissible, then for every integer $N \ge 1$ and every $x \ge 2$
\begin{equation*}
B_{\mathcal{H}}(x) = I_{\mathcal{H}}(x) + O_{\mathcal{H}, N}\left(\frac{x}{(\log x)^{k/2 + N}}\right),
\end{equation*}
with $I_{\mathcal{H}}(x)$ the refined main term \eqref{eq-definition-of-refined-main-term}.
\end{conjecture}

For $k = 1$ this is a theorem with a much smaller remainder. Then $\mathfrak{S}(\mathcal{H}; u) = 1$ and $I_{\mathcal{H}}(x)$ is the integral of $\rho$ over $[2, x]$, while $B_{\{h\}}(x) = B(x) + O(|h| + 1)$, so Corollary~\ref{cor-properties-of-rho}(ii) gives the remainder $O_{h}(x e^{-c \sqrt{\log x}})$. Under the Riemann hypothesis for $\zeta$ and $L(s, \chi)$, Proposition~\ref{prop-integral-formula-under-rh} gives the remainder $O_{h, \epsilon}(x^{1/2 + \epsilon})$. For $k \ge 2$ we expect a power saving too, though we do not guess its size.

\begin{conjecture}
\label{conj-refined-with-a-power-saving}
If $\mathcal{H}$ is admissible, then there is $\xi = \xi(\mathcal{H}) > 0$ such that, for $x \ge 2$,
\begin{equation*}
B_{\mathcal{H}}(x) = I_{\mathcal{H}}(x) + O_{\mathcal{H}}\left(x^{1 - \xi}\right).
\end{equation*}
\end{conjecture}

The random model of Subsection~\ref{subsec-a-random-model-with-valuations} supports Conjecture~\ref{conj-refined}, but it says nothing about errors of the size of a power of $x$, so Conjecture~\ref{conj-refined-with-a-power-saving} is a separate and stronger guess. The counts of Section~\ref{sec-numerical-evidence} are consistent with a remainder of order $\sqrt{x}$ up to $x = 10^{12}$. We do not conjecture the exponent $1/2$, since families of $n$ given by polynomial identities, such as the $n = m^{2}$ for $\{0, 1, 4\}$, may contribute terms of order $\sqrt{x}$ or larger that the model does not see.

The next corollary expands $I_{\mathcal{H}}(x)$ in powers of $1/\log x$, and so compares it with the main term of Conjecture~\ref{conj-quantitative}.

\begin{corollary}
\label{cor-expansion-of-the-refined-main-term}
Let $\mathcal{H}$ be admissible, let $V(u) := \mathfrak{S}(\mathcal{H}; u)/\mathfrak{S}(\mathcal{H})$, and write $V_{j}$ and $V_{ij}$ for the first and second partial derivatives of $V$ at $u = 0$. Put
\begin{equation*}
D_{\mathcal{H}} := \frac{1}{2} \sum_{j \, = \, 1}^{k} V_{j}, \qquad E_{\mathcal{H}} := (1 + \beta) D_{\mathcal{H}} + \frac{1}{8} \left(2 \sum_{j \, = \, 1}^{k} V_{jj} + \sum_{i, j \, = \, 1}^{k} V_{ij}\right) + \frac{k(k - 1)}{8},
\end{equation*}
where the double sum is over all pairs $(i, j)$, the diagonal included, and $\beta$ is as in \eqref{eq-definition-of-beta}. Then, for $x \ge 3$,
\begin{equation}
\label{eq-expansion-of-the-refined-main-term}
I_{\mathcal{H}}(x) = x \mathfrak{S}(\mathcal{H}) \left(\frac{B(x)}{x}\right)^{k} \left(1 + \frac{D_{\mathcal{H}}}{\log x} + \frac{E_{\mathcal{H}}}{(\log x)^{2}} + O_{\mathcal{H}}\left(\frac{1}{(\log x)^{3}}\right)\right).
\end{equation}
Moreover
\begin{equation}
\label{eq-d-as-excess-valuation}
D_{\mathcal{H}} = \frac{1}{2} \sum_{p \, \not\equiv \, 1 \bmod 4} \log p \sum_{j \, = \, 1}^{k} \left(\mu_{p}(\mathcal{H}; h_{j}) - \mu_{p}(\{0\}; 0)\right),
\end{equation}
and, for every $k \ge 1$ and $x \ge 3$,
\begin{equation}
\label{eq-integral-of-rho-to-the-k}
\int_{2}^{x} \rho(t)^{k} \, dt = x \left(\frac{B(x)}{x}\right)^{k} \left(1 + \frac{k(k - 1)}{8 (\log x)^{2}} + O_{k}\left(\frac{1}{(\log x)^{3}}\right)\right).
\end{equation}
\end{corollary}

By~\eqref{eq-expansion-of-the-refined-main-term}, Conjecture~\ref{conj-refined} implies Conjecture~\ref{conj-quantitative}, and the two main terms differ at relative order $1/\log x$ unless $D_{\mathcal{H}} = 0$. The term $k(k - 1)/8$ in $E_{\mathcal{H}}$ comes from~\eqref{eq-integral-of-rho-to-the-k}, which on its own changes the prediction for pairs by $1/(4 (\log x)^{2})$, about $0.06\%$ at $x = 10^{9}$; the rest of the refinement comes from the tilt.

\begin{remark}
\label{rem-numerical-evidence}
For $\mathcal{H} = \{0, 1\}$ and $\{0, 1, 2\}$ no odd prime divides a difference, and Proposition~\ref{prop-tilted-singular-series}(ii) gives the factors at the odd primes. The prime $2$ contributes $0$ to $D_{\{0, 1\}}$ and $\log 2$ to $D_{\{0, 1, 2\}}$: when $n, n + 1, n + 2 \in S_{2}$, the mean valuations at $2$ are $4$, $0$ and $1$, against $1$ for a single element of $S_{2}$. One finds
\begin{equation*}
\begin{split}
D_{\{0, 1\}} & = \sum_{p \, \equiv \, 3 \bmod 4} \frac{2 \log p}{(p^{2} - 1)(p - 1)} = 0.1568757\ldots, \\
D_{\{0, 1, 2\}} & = \log 2 + \sum_{p \, \equiv \, 3 \bmod 4} \frac{6 \log p}{(p^{2} - 1)(p - 2)} = 1.585475\ldots,
\end{split}
\end{equation*}
and numerically $E_{\{0, 1\}} = 0.48809\ldots$ and $E_{\{0, 1, 2\}} = 5.48905\ldots$.

Table~\ref{tab-refined-conjecture-against-data} compares the refined main term with the data of Freiberg, Kurlberg and Rosenzweig~\cite[Figures~2 and~3]{FKR2017} at $x = 10^{9}$ and $9 \cdot 10^{9}$, and with our counts at $10^{12}$, described in Section~\ref{sec-numerical-evidence}. The data give the ratio of $B_{\mathcal{H}}(x)$ to $x \mathfrak{S}(\mathcal{H}) (B(x)/x)^{k}$. The refined conjecture predicts this ratio as the ratio of $I_{\mathcal{H}}(x)$ to the same expression with $B(x)$ replaced by its own prediction $I_{\{0\}}(x)$, the integral of $\rho$ over $[2, x]$. The table gives the predicted ratio, first from the expansion~\eqref{eq-expansion-of-the-refined-main-term} truncated after the term in $1/\log x$ and after the term in $1/(\log x)^{2}$, then by numerical integration of~\eqref{eq-definition-of-refined-main-term}; the observed ratio; and the direct comparison $B_{\mathcal{H}}(x)/I_{\mathcal{H}}(x)$. The predicted and observed ratios differ by $0.012\%$ for pairs and $0.028\%$ for triples at $x = 10^{9}$, by $0.007\%$ and $0.002\%$ at $9 \cdot 10^{9}$ and by $0.001\%$ for both at $10^{12}$.

Little of this agreement comes from cancellation between the numerator and the denominator: $B(x)$ exceeds $I_{\{0\}}(x)$ by $0.0016\%$ at $10^{9}$, by $0.0005\%$ at $9 \cdot 10^{9}$ and by $0.00004\%$ at $10^{12}$, and the last column shows that the counts of pairs and triples exceed $I_{\mathcal{H}}(x)$ by $0.015\%$ and $0.033\%$ at $10^{9}$, by $0.008\%$ and $0.004\%$ at $9 \cdot 10^{9}$ and by less than $0.001\%$ at $10^{12}$. These excesses decrease from each of the three heights to the next, which is consistent with the conjecture. At these heights the expansion~\eqref{eq-expansion-of-the-refined-main-term}, truncated after one or two correction terms, is less accurate than the integral, and the integral itself should be used.
\end{remark}

\begin{table}
\centering
\begin{tabular}{llccccc}
\toprule
$\mathcal{H}$ & $x$ & $1 + D_{\mathcal{H}}/\log x$ & $+ \, E_{\mathcal{H}}/(\log x)^{2}$ & integral & observed & $B_{\mathcal{H}}/I_{\mathcal{H}}$ \\
\midrule
$\{0, 1\}$ & $10^{9}$ & $1.00757$ & $1.00871$ & $1.00909$ & $1.00921$ & $1.00015$ \\
 & $9 \cdot 10^{9}$ & $1.00684$ & $1.00777$ & $1.00804$ & $1.00811$ & $1.00008$ \\
 & $10^{12}$ & $1.00568$ & $1.00632$ & $1.00646$ & $1.00647$ & $1.00001$ \\
$\{0, 1, 2\}$ & $10^{9}$ & $1.07651$ & $1.08929$ & $1.09384$ & $1.09415$ & $1.00033$ \\
 & $9 \cdot 10^{9}$ & $1.06917$ & $1.07962$ & $1.08282$ & $1.08284$ & $1.00004$ \\
 & $10^{12}$ & $1.05738$ & $1.06457$ & $1.06626$ & $1.06627$ & $1.00001$ \\
\bottomrule
\end{tabular}
\caption[The refined main term against the counts of pairs and triples.]{The predicted and the observed ratios
\begin{equation*}
\frac{I_{\mathcal{H}}(x)}{x \mathfrak{S}(\mathcal{H}) (I_{\{0\}}(x)/x)^{k}} \qquad \text{and} \qquad \frac{B_{\mathcal{H}}(x)}{x \mathfrak{S}(\mathcal{H}) (B(x)/x)^{k}}.
\end{equation*}
The first is given by its expansion through $1/\log x$ and through $1/(\log x)^{2}$, and by numerical integration. The second is from~\cite[Figures~2 and~3]{FKR2017} at $10^{9}$ and $9 \cdot 10^{9}$, and from our counts at $10^{12}$. The last column is the ratio of $B_{\mathcal{H}}(x)$ to $I_{\mathcal{H}}(x)$.}
\label{tab-refined-conjecture-against-data}
\end{table}

\subsection{A random model with valuations}
\label{subsec-a-random-model-with-valuations}

Conjecture~\ref{conj-refined} comes from the random model of Subsection~\ref{subsec-a-random-model} with one change: the probability given to an integer depends on its valuations at the small primes, as Proposition~\ref{prop-valuation-classes} says it should. Fix $z \ge 2$, and for an integer $n \ge 1$ and $t > 1$ put
\begin{equation*}
\rho_{z}(n; t) := \int_{0}^{1/2} (1 - u) g(u) t^{-u} \prod_{p \, \le \, z} w_{p}(n; u) \, du.
\end{equation*}
If $n$ fails the test at some $p \le z$, then $\rho_{z}(n; t) = 0$. Otherwise $w_{p}(n; u) = w_{p}(p^{\nu_{p}(n)}; u)$ for every $p \le z$, and $\rho_{z}(n; t)$ is, by Proposition~\ref{prop-valuation-classes} with $P$ the set of primes up to $z$, the proportion, on average, of elements of $\mathbb{B}$ near $t$ among the integers that have the same valuations as $n$ at the primes $p \le z$ and pass the tests at those primes.

In the model, each $n \ge 2$ is ``in $\mathbb{B}$'' with probability $\rho_{z}(n; n)$, independently of the other integers. This requires $\rho_{z}(n; n) \le 1$. Let $r$ be the part of $n$ free of primes $p \le z$. For $n$ that passes the tests up to $z$, the factors $p^{u \nu_{p}(n)}$ of the weights combine with $n^{-u}$ to $r^{-u}$, so $\rho_{z}(n; n)$ depends only on $r$, and it tends to $0$ as $r \to \infty$. Hence $\rho_{z}(n; n) > 1$ only when $r$ is below a bound depending on $z$, which happens for $O_{z}((\log x)^{\pi(z)})$ integers $n \le x$; we give those probability $1$, and as $\rho_{z}(n; n)$ is bounded in terms of $z$, this changes the expected number of $n \le x$ with $n + \mathcal{H}$ ``in $\mathbb{B}$'' by $O_{z, \mathcal{H}}((\log x)^{\pi(z)})$, which we ignore. Freezing the weights at $u = 0$ gives $\rho_{z}(n; n) = \rho(n)/\delta(z)$ for every $n$ that passes the tests up to $z$, which is the model of Subsection~\ref{subsec-a-random-model}.

Up to that error, and leaving out the $O_{\mathcal{H}}(1)$ integers $n$ with $n + h < 2$ for some $h \in \mathcal{H}$, this expected number is
\begin{equation*}
\sum_{\substack{n \, \le \, x \\ n + \mathcal{H} \, \subset \, [2, \infty)}} \, \prod_{j \, = \, 1}^{k} \rho_{z}(n + h_{j}; n + h_{j}).
\end{equation*}
By the definition of $\rho_{z}$, this is
\begin{equation*}
\int_{[0, 1/2)^{k}} \sum_{\substack{n \, \le \, x \\ n + \mathcal{H} \, \subset \, [2, \infty)}} \, \prod_{j \, = \, 1}^{k} (n + h_{j})^{-u_{j}} \prod_{p \, \le \, z} \prod_{j \, = \, 1}^{k} w_{p}(n + h_{j}; u_{j}) \prod_{j \, = \, 1}^{k} (1 - u_{j}) g(u_{j}) \, du.
\end{equation*}
By the Chinese remainder theorem, once the contribution of the large valuations truncated in Definition~\ref{def-tilted-singular-series} is neglected, the product of the weights over $p \le z$ has, as a function of $n$, mean value equal to the product of the $\mathfrak{S}_{p}(\mathcal{H}; u)$ over $p \le z$; for $u = 0$ this is Proposition~\ref{prop-local-densities}(i). Replacing the product of the weights by this mean, and each $(n + h_{j})^{-u_{j}}$ by $t^{-u_{j}}$ with $t$ near $n$, turns the sum over $n$ into
\begin{equation*}
\prod_{p \, \le \, z} \mathfrak{S}_{p}(\mathcal{H}; u) \int_{2}^{x} t^{-u_{1} - \cdots - u_{k}} \, dt,
\end{equation*}
and letting $z$ tend to infinity gives $I_{\mathcal{H}}(x)$, by Proposition~\ref{prop-tilted-singular-series}(iii).

These steps are heuristic: for fixed $z$ the replacements could be made with an error depending on $z$, but we do not control the errors uniformly as $z$ grows with $x$. As in Subsection~\ref{subsec-a-random-model}, the assumption is that the primes $p > z$ make the events $n + h \in \mathbb{B}$ depend on one another only negligibly; the new point is that the primes $p \le z$ act through the valuations and not only through the tests.

The conjectures discussed in Section~\ref{sec-the-quantitative-conjecture} give each factor the density of $\mathbb{B}$ near $x$, or, in the refined form of David, Devin, Nam and Schlitt in residue classes, the mean density up to $x$ of $\mathbb{B}$ in the residue class of $n + h$; either way, each $n + h$ is weighted by its own class alone. In the model of this subsection the classes are defined by the valuations at every small prime, and the weights of the $k$ integers $n + h$ are averaged jointly, which is what $\mathfrak{S}(\mathcal{H}; u)$ records.

\subsection{Proofs for the refined conjecture}
\label{subsec-proofs-for-the-refined-conjecture}

We prove the two propositions, then two lemmas on integrals, and then the corollary.

\begin{proof}[Proof of Proposition~\ref{prop-valuation-classes}]
Let $d$ be the product of the $p^{e_{p}}$ over $p \in P$. The elements of $\mathcal{C}$ are the integers $dm$ with $m \ge 1$ prime to every $p \in P$, and since $b$ is multiplicative, $b(dm) = b(d) b(m)$ for such $m$. Hence the left-hand side is $b(d)$ times the number of positive integers $m \le x/d$ in $\mathbb{B}$ that are prime to every $p \in P$. The Dirichlet series of these $m$ is $F(s) Q(s)$, where, in the notation of Lemma~\ref{lem-square-of-f} and its proof,
\begin{equation*}
Q(s) := \prod_{p \, \in \, P} F_{p}(s)^{-1}, \qquad F_{p}(s)^{-1} = \begin{cases} 1 - p^{-s} & \text{if $p = 2$ or $p \equiv 1 \bmod 4$}, \\[1ex] 1 - p^{-2s} & \text{if $p \equiv 3 \bmod 4$}, \end{cases}
\end{equation*}
so that $F_{p}(s)$ is the local factor of $F$ at $p$.

The function $Q$ is entire and real on the real axis, and $|Q(s)| \le 2^{\# P}$ for $\sigma \ge 0$. The proof of Proposition~\ref{prop-integral-formula-for-b} applies with $F Q$ in place of $F$ and $G Q$ in place of $G$: the coefficients of $F Q$ are $0$ or $1$ and $Q(1) > 0$, so the abscissa of absolute convergence of $F Q$ is again $1$ and Lemma~\ref{lem-perron-for-b} holds for them; every bound for $F$ on the contour is multiplied by at most $2^{\# P}$; and on the slit $G Q$ is real. This gives, for $y \ge 2$,
\begin{equation*}
\#\{1 \le m \le y : m \in \mathbb{B}, \, p \nmid m \text{ for } p \in P\} = \int_{0}^{1/2} y^{1 - u} g(u) Q(1 - u) \, du + O_{P}\left(y e^{-c \sqrt{\log y}}\right),
\end{equation*}
with the constant $c$ of Proposition~\ref{prop-integral-formula-for-b}. Take $y = x/d$. If $x \ge d^{2}$, then $\sqrt{\log y} \ge \sqrt{\log x} - \sqrt{\log d}$, so the remainder is $O_{\mathcal{C}}(x e^{-c \sqrt{\log x}})$; if $2 \le x < d^{2}$, both sides of the proposition are $O_{\mathcal{C}}(1)$. It remains to identify the main term. We have
\begin{equation*}
b(d) \left(\frac{x}{d}\right)^{1 - u} Q(1 - u) = x^{1 - u} \prod_{p \, \in \, P} b(p^{e_{p}}) p^{-e_{p}(1 - u)} F_{p}(1 - u)^{-1},
\end{equation*}
and for each $p$ and $e = e_{p}$, by Definition~\ref{def-local-weights},
\begin{equation*}
b(p^{e}) p^{-e(1 - u)} F_{p}(1 - u)^{-1} = \lambda_{p}(e) \, w_{p}(p^{e}; u).
\end{equation*}
Indeed, both sides are
\begin{equation*}
\begin{cases} p^{-e} p^{ue} (1 - p^{u - 1}) & \text{if $p \equiv 1 \bmod 4$}, \\[1ex] p^{-e} p^{ue} (1 - p^{2u - 2}) & \text{if $p \equiv 3 \bmod 4$ and $e$ is even}, \\[1ex] 0 & \text{if $p \equiv 3 \bmod 4$ and $e$ is odd}, \\[1ex] 2^{-e} 2^{ue} (1 - 2^{u - 1}) & \text{if $p = 2$}, \end{cases}
\end{equation*}
the last since $2^{e} \in S_{2}$.
\end{proof}

In the proof of Proposition~\ref{prop-tilted-singular-series} we write $\mathfrak{S}_{p}^{(\alpha)}(\mathcal{H}; u)$ for the average in Definition~\ref{def-tilted-singular-series}, so that $\mathfrak{S}_{p}(\mathcal{H}; u)$ is its limit as $\alpha \to \infty$. We write $D$ for the largest of the $\nu_{p}(h - h')$ with $h$ and $h'$ distinct elements of $\mathcal{H}$, and put $D := 0$ if $k = 1$. For every $m$ and $\alpha$ the weight $w_{p}^{(\alpha)}(m; u)$ is a holomorphic function of $u$ for $\operatorname{Re} u < 1$, so $\mathfrak{S}_{p}^{(\alpha)}(\mathcal{H}; \cdot)$ is holomorphic where $\operatorname{Re} u_{j} < 1$ for every $j$. We use repeatedly that for $e \le \alpha - 2$ the proportion of residues $a \bmod p^{\alpha}$ with $\nu_{p}(a + h) = e$ and $a + h \in S_{p}$ is exactly $\lambda_{p}(e)$, by Lemma~\ref{lem-local-sets}, and that by the geometric series
\begin{equation}
\label{eq-weights-have-mean-one}
\sum_{e \, \ge \, 0} \lambda_{p}(e) c_{p}(u) p^{ue} = 1 \qquad (\operatorname{Re} u < 1).
\end{equation}
For instance, for $p \equiv 3 \bmod 4$ the sum is
\begin{equation*}
(1 - p^{2u - 2}) \sum_{e \text{ even}} p^{-e(1 - u)} = 1.
\end{equation*}

\begin{proof}[Proof of Proposition~\ref{prop-tilted-singular-series}]
\proofstep{(i)} Let $\alpha \ge D + 3$. A residue $a \bmod p^{\alpha + 1}$ with $\nu_{p}(a + h) \le \alpha - 2$ for every $h$ contributes to $\mathfrak{S}_{p}^{(\alpha + 1)}(\mathcal{H}; u)$ the same product of weights as its reduction modulo $p^{\alpha}$ contributes to $\mathfrak{S}_{p}^{(\alpha)}(\mathcal{H}; u)$, and every residue $a \bmod p^{\alpha}$ contributing to $\mathfrak{S}_{p}^{(\alpha)}(\mathcal{H}; u)$ has $p$ such lifts. So $\mathfrak{S}_{p}^{(\alpha + 1)}(\mathcal{H}; u) - \mathfrak{S}_{p}^{(\alpha)}(\mathcal{H}; u)$ is $p^{-\alpha - 1}$ times the sum of the products of weights over the residues $a \bmod p^{\alpha + 1}$ for which the largest of the $\nu_{p}(a + h)$ is $\alpha - 1$. For such $a$ exactly one $h_{j}$ has $\nu_{p}(a + h_{j}) = \alpha - 1$, since $\alpha - 1 > D$, and the others have $\nu_{p}(a + h) \le D$. There are at most $k p^{2}$ such residues, and if $\operatorname{Re} u_{i} \le \eta$ and $|u_{i}| \le R$ for every $i$, where $0 \le \eta < 1$, then each product is at most $C p^{\eta (\alpha - 1)}$ in absolute value, with $C$ depending on $p$, $\mathcal{H}$, $\eta$ and $R$. Hence
\begin{equation*}
|\mathfrak{S}_{p}^{(\alpha + 1)}(\mathcal{H}; u) - \mathfrak{S}_{p}^{(\alpha)}(\mathcal{H}; u)| \le p^{-\alpha - 1} \cdot k p^{2} \cdot C p^{\eta (\alpha - 1)} = k C p^{-(1 - \eta)(\alpha - 1)},
\end{equation*}
which is summable over $\alpha$. So $\mathfrak{S}_{p}^{(\alpha)}(\mathcal{H}; \cdot)$ converges uniformly on compact subsets of the region, and the limit is holomorphic; it is real and nonnegative for real $u$, as every $\mathfrak{S}_{p}^{(\alpha)}(\mathcal{H}; \cdot)$ is.

For $\mathcal{H} = \{h\}$ we have
\begin{equation*}
\mathfrak{S}_{p}^{(\alpha)}(\mathcal{H}; u) = \sum_{e \, \le \, \alpha - 2} \lambda_{p}(e) c_{p}(u) p^{ue},
\end{equation*}
which tends to $1$ by~\eqref{eq-weights-have-mean-one}. At $u = 0$ we have $w_{p}(m; 0) = \delta_{p}^{-1}$ for nonzero $m \in S_{p}$, so
\begin{equation}
\label{eq-average-at-zero}
\mathfrak{S}_{p}^{(\alpha)}(\mathcal{H}; 0) = \frac{\# T_{p}^{(\alpha)}(\mathcal{H})}{\delta_{p}^{k} p^{\alpha}}.
\end{equation}
Each residue in $T_{p}^{(\alpha)}(\mathcal{H})$ is a class modulo $p^{\alpha}$ contained in the set $T_{p}(\mathcal{H})$ of integers $n$ with $n + \mathcal{H} \subset S_{p}$, by Lemma~\ref{lem-local-sets}, and every element of $T_{p}(\mathcal{H})$ outside these classes has, for some $h$, $\nu_{p}(n + h) \ge \alpha - 1$; so $\# T_{p}^{(\alpha)}(\mathcal{H})/p^{\alpha}$ differs from the density $\delta_{\mathcal{H}}(p)$ of $T_{p}(\mathcal{H})$, given by Proposition~\ref{prop-local-densities}(i), by at most $k p^{1 - \alpha}$. Hence
\begin{equation*}
\mathfrak{S}_{p}(\mathcal{H}; 0) = \frac{\delta_{\mathcal{H}}(p)}{\delta_{p}^{k}}.
\end{equation*}

\proofstep{(ii)} The elements of $\mathcal{H}$ lie in distinct residue classes modulo $p$. If $a + h_{j} \not\equiv 0 \bmod p$ for every $j$, which holds for $p - k$ of the $p$ residues modulo $p$, then $\nu_{p}(a + h_{j}) = 0$ and $a + h_{j} \in S_{p}$, and the product of weights is the product of the $c_{p}(u_{j})$. If $a \equiv -h_{i} \bmod p$, then the other weights are $c_{p}(u_{j})$, and the average of $w_{p}^{(\alpha)}(a + h_{i}; u_{i})$ over these $a$, weighted by $p^{-\alpha}$, is
\begin{equation*}
\sum_{1 \, \le \, e \, \le \, \alpha - 2} \lambda_{p}(e) c_{p}(u_{i}) p^{u_{i} e}.
\end{equation*}
By~\eqref{eq-weights-have-mean-one} this tends to
\begin{equation*}
1 - \lambda_{p}(0) c_{p}(u_{i}) = 1 - \left(1 - \frac{1}{p}\right) c_{p}(u_{i}) = r_{p}(u_{i}).
\end{equation*}
Hence
\begin{equation*}
\mathfrak{S}_{p}(\mathcal{H}; u) = \frac{p - k}{p} \prod_{j \, = \, 1}^{k} c_{p}(u_{j}) + \sum_{i \, = \, 1}^{k} r_{p}(u_{i}) \prod_{j \, \ne \, i} c_{p}(u_{j}),
\end{equation*}
which is the stated formula, since
\begin{equation*}
\frac{r_{p}(u)}{c_{p}(u)} = \left(1 - \frac{1}{p}\right) \frac{r_{p}(u)}{1 - r_{p}(u)}.
\end{equation*}

\proofstep{(iii)} Let $0 \le \eta < 1/2$, and let $u$ satisfy $\operatorname{Re} u_{j} \le \eta$ for every $j$. Let $p$ be odd, divide none of the differences, and be large enough in terms of $k$ and $\eta$ that $p^{-1 + \eta} \le 1/(4k)$. Then $|r_{p}(u_{j})| \le p^{-1 + \eta}$. Write $c_{p}(u_{j}) = 1 + a_{j}$, and the bracket in (ii) as $1 + a_{0}$, so that
\begin{equation*}
a_{j} = \frac{1/p - r_{p}(u_{j})}{1 - 1/p}, \qquad a_{0} = -\frac{k}{p} + \left(1 - \frac{1}{p}\right) \sum_{j \, = \, 1}^{k} \frac{r_{p}(u_{j})}{1 - r_{p}(u_{j})}.
\end{equation*}
Then $|a_{j}|, |a_{0}| \ll_{k} p^{-1 + \eta}$, and
\begin{equation*}
\sum_{j \, = \, 1}^{k} a_{j} + a_{0} = \sum_{j \, = \, 1}^{k} \left(\frac{1/p - r_{p}(u_{j})}{1 - 1/p} - \frac{1}{p} + \left(1 - \frac{1}{p}\right) \frac{r_{p}(u_{j})}{1 - r_{p}(u_{j})}\right) \ll_{k} \frac{1}{p^{2}} + \frac{p^{-1 + \eta}}{p} + p^{-2 + 2\eta},
\end{equation*}
since the terms $\pm 1/p$ and $\pm r_{p}(u_{j})$ cancel. Hence
\begin{equation*}
\mathfrak{S}_{p}(\mathcal{H}; u) = (1 + a_{0}) \prod_{j \, = \, 1}^{k} (1 + a_{j}) = 1 + O_{k}(p^{-2 + 2\eta}).
\end{equation*}
As the series of the $p^{-2 + 2\eta}$ over the primes converges, the product over these primes converges absolutely and uniformly, and the finitely many other factors are holomorphic by (i). So $\mathfrak{S}(\mathcal{H}; \cdot)$ is holomorphic on $\mathcal{U}_{k}$. The values at $u = 0$ and for $k = 1$ follow from (i).

It remains to prove the criterion for positivity. Let $u \in \mathcal{U}_{k}$ be real, and let $0 \le \eta < 1/2$ with $u_{j} \le \eta$ for every $j$. For the odd primes dividing no difference the factor is positive, by (ii), since $c_{p}(u_{j}) > 0$, $r_{p}(u_{j}) \in (0, 1)$ and $k \le p$. If $\mathcal{H}$ is not admissible at some $p$, then no integer $n$ has $n + \mathcal{H} \subset S_{p}$, by Theorem~\ref{thm-admissibility-test}, so every $\mathfrak{S}_{p}^{(\alpha)}(\mathcal{H}; \cdot)$ vanishes, and $\mathfrak{S}(\mathcal{H}; u) = 0$. If $\mathcal{H}$ is admissible at $p$, then by Theorem~\ref{thm-admissibility-test} and Lemma~\ref{lem-a-residue-class-in-the-local-set} there is a residue class $n_{0} \bmod p^{E_{p}}$ with $n + h \in S_{p}$ and $\nu_{p}(n + h) = \nu_{p}(n_{0} + h) < E_{p}$ for every $n$ in it and every $h$; for $\alpha \ge E_{p} + 2$ these $n$ contribute to $\mathfrak{S}_{p}^{(\alpha)}(\mathcal{H}; u)$ a fixed positive amount, so $\mathfrak{S}_{p}(\mathcal{H}; u) > 0$. The factors at the odd primes $p$ that divide no difference and have $p^{-1 + \eta} \le 1/(4k)$ are positive and $1 + O_{k}(p^{-2 + 2\eta})$, so the series of their logarithms converges and their product is positive; the finitely many other factors are positive too.

\proofstep{(iv)} For nonzero $m \in S_{p}$ and $u$ near $0$, where $c_{p}(u) \ne 0$,
\begin{equation*}
\frac{\partial w_{p}(m; u)}{\partial u} = w_{p}(m; u) \left(\nu_{p}(m) \log p + \frac{c_{p}'(u)}{c_{p}(u)}\right),
\end{equation*}
and the other weights vanish identically. Hence
\begin{equation*}
\frac{\partial \mathfrak{S}_{p}^{(\alpha)}}{\partial u_{j}}(\mathcal{H}; 0) = \frac{1}{\delta_{p}^{k} p^{\alpha}} \sum_{a \, \in \, T_{p}^{(\alpha)}(\mathcal{H})} \left(\nu_{p}(a + h_{j}) \log p + \frac{c_{p}'(0)}{c_{p}(0)}\right),
\end{equation*}
and $\mathfrak{S}_{p}^{(\alpha)}(\mathcal{H}; 0)$, given by~\eqref{eq-average-at-zero}, is positive for large $\alpha$ by the proof of (iii). By (i) and the uniform convergence, the derivatives of $\mathfrak{S}_{p}^{(\alpha)}(\mathcal{H}; \cdot)$ converge to those of $\mathfrak{S}_{p}(\mathcal{H}; \cdot)$, so the mean of $\nu_{p}(a + h_{j})$ over $T_{p}^{(\alpha)}(\mathcal{H})$ converges, and
\begin{equation*}
\frac{\partial}{\partial u_{j}} \left. \log \mathfrak{S}_{p}(\mathcal{H}; u) \right|_{u = 0} = \mu_{p}(\mathcal{H}; h_{j}) \log p + \frac{c_{p}'(0)}{c_{p}(0)}.
\end{equation*}
For $\mathcal{H} = \{0\}$ the left-hand side is $0$, by (i), so $c_{p}'(0)/c_{p}(0) = -\mu_{p}(\{0\}; 0) \log p$, which gives the formula.

Finally, let $p \equiv 1 \bmod 4$. Then $S_{p} = \mathbb{Z}$, the residues outside $T_{p}^{(\alpha)}(\mathcal{H})$ have $\nu_{p}(a + h) \ge \alpha - 1$ for some $h$, and there are at most $k p^{\alpha - (\alpha - 1)} = kp$ of them. On $T_{p}^{(\alpha)}(\mathcal{H})$ we have
\begin{equation*}
\nu_{p}(a + h_{j}) = \min(\nu_{p}(a + h_{j}), \alpha),
\end{equation*}
which depends only on $a \bmod p^{\alpha}$, and each of the other residues contributes at most $\alpha$ to the sum of the $\min(\nu_{p}(a + h_{j}), \alpha)$ over all $a \bmod p^{\alpha}$. So adding them changes the sum by at most $kp\alpha$ and the number of terms by at most $kp$, and $\mu_{p}(\mathcal{H}; h_{j})$ is the limit as $\alpha \to \infty$ of
\begin{equation*}
\frac{1}{p^{\alpha}} \sum_{a \bmod p^{\alpha}} \min(\nu_{p}(a + h_{j}), \alpha),
\end{equation*}
which does not depend on $h_{j}$; hence $\mu_{p}(\mathcal{H}; h_{j}) = \mu_{p}(\{0\}; 0)$.

\proofstep{(v)} Let $u \in [0, 1/2)^{k}$, and let $p \ge 2k$ be odd and divide none of the differences. Put $r_{j} := r_{p}(u_{j})$, so that $0 < r_{j} \le p^{-1/2}$ and $c_{p}(u_{j}) = (1 - r_{j})/(1 - 1/p)$, and
\begin{equation*}
P_{0} := \prod_{j \, = \, 1}^{k} (1 - r_{j}), \qquad P_{1} := \sum_{j \, = \, 1}^{k} r_{j} \prod_{i \, \ne \, j} (1 - r_{i}).
\end{equation*}
If independent events have probabilities $r_{1}, \ldots, r_{k}$, then $P_{0} + P_{1}$ is the probability that at most one of them occurs, so $P_{0} + P_{1} \le 1$; and $P_{0}$ is at least $1 - (r_{1} + \cdots + r_{k})$, hence at least $1 - k p^{-1/2}$. By (ii), then,
\begin{equation*}
\left(1 - \frac{1}{p}\right)^{k} \mathfrak{S}_{p}(\mathcal{H}; u) = \left(1 - \frac{k}{p}\right) P_{0} + \left(1 - \frac{1}{p}\right) P_{1} \le 1 - \frac{k}{p} P_{0} \le 1 - \frac{k}{p} + \frac{k^{2}}{p^{3/2}}.
\end{equation*}
As $(1 - 1/p)^{k} \ge 1 - k/p \ge 1/2$, this gives $\mathfrak{S}_{p}(\mathcal{H}; u) \le 1 + 2k^{2} p^{-3/2}$, and the factor is positive by the proof of (iii). The other primes are finitely many, and by (i) the factor at each of them is continuous, hence bounded, on $[0, 1/2]^{k}$. So the partial products of $\mathfrak{S}(\mathcal{H}; u)$ are bounded independently of $u \in [0, 1/2)^{k}$, and so is their limit $\mathfrak{S}(\mathcal{H}; u)$, which is nonnegative by (iii).
\end{proof}

The corollary rests on Watson's lemma in several variables and on an expansion of the integral of a negative power of $\log t$.

\begin{lemma}
\label{lem-watson-in-several-variables}
Let $\Theta$ be three times continuously differentiable on $[0, 1/3]^{k}$, and write $\Theta_{j}$ and $\Theta_{ij}$ for its first and second partial derivatives at $0$. For $t \ge 3$, with $L := \log t$,
\begin{equation*}
\begin{split}
& \int_{[0, 1/3]^{k}} \Theta(u) \, t^{-u_{1} - \cdots - u_{k}} \prod_{j \, = \, 1}^{k} u_{j}^{-1/2} \, du \\
& \qquad = \left(\frac{\pi}{L}\right)^{k/2} \left(\Theta(0) + \frac{1}{2L} \sum_{j} \Theta_{j} + \frac{1}{8L^{2}} \left(2 \sum_{j} \Theta_{jj} + \sum_{i, j} \Theta_{ij}\right) + O_{\Theta}\left(\frac{1}{L^{3}}\right)\right).
\end{split}
\end{equation*}
\end{lemma}

\begin{proof}
By Taylor's theorem,
\begin{equation*}
\Theta(u) = \Theta(0) + \sum_{j} \Theta_{j} u_{j} + \frac{1}{2} \sum_{i, j} \Theta_{ij} u_{i} u_{j} + R(u), \qquad |R(u)| \ll_{\Theta} (u_{1} + \cdots + u_{k})^{3} \le k^{2} \sum_{j} u_{j}^{3}.
\end{equation*}
The integral of a monomial factors into one-variable integrals, and Lemma~\ref{lem-watson}, divided by $t$, gives
\begin{equation*}
\int_{0}^{1/3} t^{-u} u^{n - 1/2} \, du = \frac{\Gamma(n + 1/2)}{L^{n + 1/2}} + O_{n}(t^{-1/6}),
\end{equation*}
with the integral at most $\Gamma(n + 1/2) L^{-n - 1/2}$. Since $\Gamma(3/2) = \sqrt{\pi}/2$ and $\Gamma(5/2) = 3\sqrt{\pi}/4$, the monomials $1$, $u_{j}$, $u_{j}^{2}$ and $u_{i} u_{j}$ with $i \ne j$ give $(\pi/L)^{k/2}$ times $1$, $1/(2L)$, $3/(4L^{2})$ and $1/(4L^{2})$, up to $O_{k}(t^{-1/6})$. The quadratic terms therefore give
\begin{equation*}
\left(\frac{\pi}{L}\right)^{k/2} \frac{1}{8L^{2}} \left(3 \sum_{j} \Theta_{jj} + \sum_{i \, \ne \, j} \Theta_{ij}\right),
\end{equation*}
which is the stated term, and $R$ gives $O_{\Theta}(L^{-k/2 - 3})$ by the bound for the integrals. Finally $t^{-1/6} \ll_{k} L^{-k/2 - 3}$.
\end{proof}

\begin{lemma}
\label{lem-integral-of-a-power-of-the-logarithm}
Let $a > 0$. For $x \ge 3$, with $X := \log x$,
\begin{equation*}
\int_{2}^{x} \frac{dt}{(\log t)^{a}} = \frac{x}{X^{a}} \left(1 + \frac{a}{X} + \frac{a(a + 1)}{X^{2}} + O_{a}\left(\frac{1}{X^{3}}\right)\right).
\end{equation*}
\end{lemma}

\begin{proof}
Integrating by parts three times gives the main terms, up to $O_{a}(1)$ from the endpoint $2$, plus
\begin{equation*}
a(a + 1)(a + 2) \int_{2}^{x} \frac{dt}{(\log t)^{a + 3}}.
\end{equation*}
For $x \ge 4$ the last integral is $O_{a}(\sqrt{x})$ over $[2, \sqrt{x}]$ and at most $2^{a + 3} x X^{-a - 3}$ over $[\sqrt{x}, x]$; for $3 \le x < 4$ it is $O_{a}(1)$.
\end{proof}

\begin{proof}[Proof of Corollary~\ref{cor-expansion-of-the-refined-main-term}]
Throughout, $X := \log x$ and $L := \log t$. By Lemma~\ref{lem-the-function-g}, the function $\psi(u) := (1 - u) \phi(u)$ is analytic on a neighborhood of $[0, 1/3]$, and $(1 - u) g(u) = \psi(u) u^{-1/2}$. Here $c_{0}$, $c_{1}$ and $c_{2}$ are Landau's coefficients $c_{n}$ of Corollary~\ref{cor-landau-expansion}, not the $c_{p}(u)$ of Definition~\ref{def-local-weights}. By Corollary~\ref{cor-landau-expansion},
\begin{equation*}
\sqrt{\pi} \psi(0) = \sqrt{\pi} \phi(0) = c_{0} = K, \qquad \frac{\phi'(0)}{\phi(0)} = \frac{2c_{1}}{c_{0}} = 1 + \beta,
\end{equation*}
so $\psi'(0)/\psi(0) = \beta$.

\proofstep{The integral of $\rho^{k}$} By Corollary~\ref{cor-properties-of-rho}(iii) with $N = 3$, and since $d_{0} = K$,
\begin{equation*}
\rho(t) = \frac{K}{L^{1/2}} \left(1 + \frac{d_{1}/K}{L} + \frac{d_{2}/K}{L^{2}} + O\left(\frac{1}{L^{3}}\right)\right) \qquad (t \ge 3),
\end{equation*}
with $d_{1}/K = \beta/2$. Raising this to the power $k$ and integrating over $3 \le t \le x$ with Lemma~\ref{lem-integral-of-a-power-of-the-logarithm} (the range $2 \le t \le 3$ contributes $O_{k}(1)$) gives
\begin{equation*}
\begin{split}
\int_{2}^{x} \rho(t)^{k} \, dt = \frac{K^{k} x}{X^{k/2}} \biggl(1 & + \frac{k/2 + k d_{1}/K}{X} \\
& + \frac{(k/2)(k/2 + 1) + (k d_{1}/K)(k/2 + 1) + k d_{2}/K + \binom{k}{2} (d_{1}/K)^{2}}{X^{2}} \\
& + O_{k}\left(\frac{1}{X^{3}}\right)\biggr).
\end{split}
\end{equation*}
For $k = 1$, Corollary~\ref{cor-properties-of-rho}(ii) identifies this with the expansion of $B(x)$ in Corollary~\ref{cor-landau-expansion}, so that, since $c_{0} = K$,
\begin{equation*}
c_{1} = \frac{K}{2} + d_{1}, \qquad c_{2} = \frac{3K}{4} + \frac{3d_{1}}{2} + d_{2},
\end{equation*}
and
\begin{equation*}
\left(\frac{B(x)}{x}\right)^{k} = \frac{K^{k}}{X^{k/2}} \left(1 + \frac{k c_{1}/K}{X} + \frac{k c_{2}/K + \binom{k}{2} (c_{1}/K)^{2}}{X^{2}} + O_{k}\left(\frac{1}{X^{3}}\right)\right).
\end{equation*}
The coefficients of $1/X$ agree. In the coefficients of $1/X^{2}$ the terms in $d_{2}$ agree, and so do the terms in $d_{1}$ and $d_{1}^{2}$, as
\begin{equation*}
k\left(\frac{k}{2} + 1\right) = \frac{3k}{2} + \binom{k}{2} \qquad \text{and} \qquad \left(\frac{c_{1}}{K}\right)^{2} = \frac{1}{4} + \frac{d_{1}}{K} + \left(\frac{d_{1}}{K}\right)^{2},
\end{equation*}
and the remaining terms differ by
\begin{equation*}
\frac{k}{2} \left(\frac{k}{2} + 1\right) - \frac{3k}{4} - \frac{1}{4} \binom{k}{2} = \frac{k(k - 1)}{8}.
\end{equation*}
This proves~\eqref{eq-integral-of-rho-to-the-k}.

\proofstep{The tilt} Write $\mathfrak{S} := \mathfrak{S}(\mathcal{H})$. When $\rho(t)^{k}$ is written as a $k$-fold integral by Definition~\ref{def-density-of-s}, the difference between $I_{\mathcal{H}}(x)$ and $\mathfrak{S}$ times the integral of $\rho(t)^{k}$ over $[2, x]$ is the integral over $2 \le t \le x$ and $u \in [0, 1/2)^{k}$ of $\mathfrak{S} (V(u) - 1) t^{-u_{1} - \cdots - u_{k}}$ times the product of the $(1 - u_{j}) g(u_{j})$. Where some $u_{j}$ exceeds $1/3$ we have $t^{-u_{1} - \cdots - u_{k}} \le t^{-1/3}$, $V$ is bounded by Proposition~\ref{prop-tilted-singular-series}(v), and the product of the $(1 - u_{j}) g(u_{j})$ is integrable by Lemma~\ref{lem-the-function-g}, so this part contributes $O_{\mathcal{H}}(x^{2/3})$, which is $O_{\mathcal{H}}(x X^{-k/2 - 3})$. Hence
\begin{equation*}
I_{\mathcal{H}}(x) - \mathfrak{S} \int_{2}^{x} \rho(t)^{k} \, dt = \int_{2}^{x} \int_{[0, 1/3]^{k}} \Theta(u) \, t^{-u_{1} - \cdots - u_{k}} \prod_{j \, = \, 1}^{k} u_{j}^{-1/2} \, du \, dt + O_{\mathcal{H}}\left(\frac{x}{X^{k/2 + 3}}\right),
\end{equation*}
where $\Theta(u)$ is $\mathfrak{S} (V(u) - 1)$ times the product of the $\psi(u_{j})$. By Proposition~\ref{prop-tilted-singular-series}(iii), $\Theta$ is analytic on a neighborhood of $[0, 1/3]^{k}$. Since $V(0) = 1$, we have $\Theta(0) = 0$ and
\begin{equation*}
\Theta_{j} = \mathfrak{S} \psi(0)^{k} V_{j}, \qquad \Theta_{ij} = \mathfrak{S} \psi(0)^{k} \left(V_{ij} + \beta(V_{i} + V_{j})\right).
\end{equation*}
The $V_{j}$ sum to $2D_{\mathcal{H}}$, so the $V_{i} + V_{j}$ with $1 \le i, j \le k$ sum to $4kD_{\mathcal{H}}$, and Lemma~\ref{lem-watson-in-several-variables} gives, for $t \ge 3$, the inner integral
\begin{equation*}
\frac{\mathfrak{S} K^{k}}{L^{k/2}} \left(\frac{D_{\mathcal{H}}}{L} + \frac{(2 \sum_{j} V_{jj} + \sum_{i, j} V_{ij})/8 + \beta (k + 2) D_{\mathcal{H}}/2}{L^{2}} + O_{\mathcal{H}}\left(\frac{1}{L^{3}}\right)\right).
\end{equation*}
Integrating over $3 \le t \le x$ with Lemma~\ref{lem-integral-of-a-power-of-the-logarithm} (the range $2 \le t \le 3$ contributes $O_{\mathcal{H}}(1)$), we obtain
\begin{equation*}
\begin{split}
I_{\mathcal{H}}(x) - \mathfrak{S} \int_{2}^{x} \rho(t)^{k} \, dt = \frac{\mathfrak{S} K^{k} x}{X^{k/2}} \biggl(\frac{D_{\mathcal{H}}}{X} & + \frac{(2 \sum_{j} V_{jj} + \sum_{i, j} V_{ij})/8 + (1 + \beta)(k + 2) D_{\mathcal{H}}/2}{X^{2}} \\
& + O_{\mathcal{H}}\left(\frac{1}{X^{3}}\right)\biggr).
\end{split}
\end{equation*}
Since $c_{1}/K = (1 + \beta)/2$, the expansion of $x \mathfrak{S} (B(x)/x)^{k}$ begins
\begin{equation*}
\frac{\mathfrak{S} K^{k} x}{X^{k/2}} \left(1 + \frac{k(1 + \beta)}{2X}\right),
\end{equation*}
and dividing the difference by it gives, by the definition of $E_{\mathcal{H}}$,
\begin{equation*}
\frac{D_{\mathcal{H}}}{X} + \frac{E_{\mathcal{H}} - k(k - 1)/8}{X^{2}} + O_{\mathcal{H}}\left(\frac{1}{X^{3}}\right).
\end{equation*}
Adding~\eqref{eq-integral-of-rho-to-the-k} gives~\eqref{eq-expansion-of-the-refined-main-term}.

\proofstep{The coefficient $D_{\mathcal{H}}$} Since $\mathfrak{S}(\mathcal{H}; 0) > 0$, by Proposition~\ref{prop-tilted-singular-series}(iii), the holomorphic function $\mathfrak{S}(\mathcal{H}; \cdot)$ has no zero in a neighborhood of $0$, where the product converges uniformly; so
\begin{equation*}
V_{j} = \frac{\partial}{\partial u_{j}} \left. \log \mathfrak{S}(\mathcal{H}; u) \right|_{u = 0} = \sum_{p} \frac{\partial}{\partial u_{j}} \left. \log \mathfrak{S}_{p}(\mathcal{H}; u) \right|_{u = 0},
\end{equation*}
and Proposition~\ref{prop-tilted-singular-series}(iv) gives~\eqref{eq-d-as-excess-valuation}. The primes $p \equiv 1 \bmod 4$ are left out of the sum there because their terms vanish, by the last assertion of part (iv).
\end{proof}

\section{Numerical evidence}
\label{sec-numerical-evidence}

We counted $B(x)$ and $B_{\mathcal{H}}(x)$ exactly for every $x = j \cdot 10^{m} \le 10^{12}$ with integers $1 \le j \le 9$ and $m \ge 0$, for $167$ sets: $\{0\}$, the pairs $\{0, h\}$ with $1 \le h \le 100$, and every set of three integers in $[0, 12]$ that contains $0$, among them $\{0, 1, 2\}$, $\{0, 1, 4\}$ and $\{0, 3, 4\}$. The programs, and the files of counts on which this section rests, are published as~\cite{FRE2026f}. In this section we report the counts, test the singular series against them through ratios of counts in which the integral in the main term of Conjecture~\ref{conj-quantitative} cancels, compare the counts with the refined main term of Conjecture~\ref{conj-refined}, and test Conjecture~\ref{conj-a-bias-at-one-half} on a further count of $B(x)$ at about $10^{4}$ values of $x$.

\subsection{The counts}
\label{subsec-the-counts}

The counts come from a segmented sieve. By Proposition~\ref{prop-tests-up-to-the-square-root}, an integer $n \ge 4$ is in $\mathbb{B}$ if and only if it is in $S_{p}$ for every prime $p \le \sqrt{n}$, so a sieve by the primes $p \equiv 3 \bmod 4$ up to $10^{6}$, together with the $2$-free part of $n$ modulo $4$, decides membership for every $n \le 10^{12} + 100$ without factorizing. For $x \le 5 \cdot 10^{7}$, every count was checked against an independent sieve. Table~\ref{tab-counts} gives some of them.

\begin{table}
\centering
\begin{tabular}{lrrrr}
\toprule
$\mathcal{H}$ & $x = 10^{9}$ & $10^{10}$ & $10^{11}$ & $10^{12}$ \\
\midrule
$\{0\}$ & $173\,229\,058$ & $1\,637\,624\,156$ & $15\,570\,512\,744$ & $148\,736\,628\,858$ \\
$\{0, 1\}$ & $25\,927\,010$ & $231\,444\,218$ & $2\,090\,429\,448$ & $19\,061\,825\,499$ \\
$\{0, 2\}$ & $13\,450\,845$ & $119\,584\,161$ & $1\,076\,554\,284$ & $9\,790\,591\,566$ \\
$\{0, 1, 2\}$ & $1\,490\,690$ & $12\,459\,137$ & $106\,199\,040$ & $919\,534\,207$ \\
$\{0, 1, 4\}$ & $6\,754\,468$ & $57\,089\,501$ & $490\,882\,889$ & $4\,280\,953\,999$ \\
$\{0, 3, 4\}$ & $4\,523\,829$ & $38\,228\,217$ & $328\,629\,117$ & $2\,865\,290\,399$ \\
\bottomrule
\end{tabular}
\caption{The counts $B_{\mathcal{H}}(x)$ of the $n$ with $1 \le n \le x$ and $n + \mathcal{H} \subset \mathbb{B}$; the first row is $B(x) = B_{\{0\}}(x)$.}
\label{tab-counts}
\end{table}

Freiberg, Kurlberg and Rosenzweig~\cite{FKR2017} and David, Devin, Nam and Schlitt~\cite{DDNS2022} count $n$ from $0$, and since $0 \in \mathbb{B}$ their counts exceed ours by $1$ whenever $\mathcal{H} \subset \mathbb{B}$. With this allowance, we have compared $B(x)$ at $x = 10^{9}, \ldots, 10^{12}$~\cite[Table~2]{DDNS2022}, the counts of $\{0, 1\}$ and $\{0, 1, 2\}$ at $x = 10^{9}, 2 \cdot 10^{9}, \ldots, 9 \cdot 10^{9}$~\cite[Figures~2 and~3]{FKR2017}, and the counts in residue classes modulo $5$~\cite[Tables~3 and~4]{DDNS2022}, and our counts agree with all of theirs but two. For the integers $n \le 10^{12}$ with $n \equiv 0 \bmod 5$, David, Devin, Nam and Schlitt print $3\,906\,419\,030$ for $\{0, 1\}$ and $4\,062\,607\,000$ for $\{0, 5\}$~\cite[Table~4]{DDNS2022}, where we find $3\,906\,418\,942$ and $4\,062\,607\,214$; the differences, $88$ and $-214$, are not explained by the convention on $n = 0$.

\subsection{Ratios of counts}
\label{subsec-ratios-of-counts}

For two admissible sets $\mathcal{H}$ and $\mathcal{H}'$ of the same size $k$, Conjecture~\ref{conj-quantitative} predicts that
\begin{equation*}
\frac{B_{\mathcal{H}}(x)}{B_{\mathcal{H}'}(x)} \to \frac{\mathfrak{S}(\mathcal{H})}{\mathfrak{S}(\mathcal{H}')} \qquad (x \to \infty),
\end{equation*}
since the two main terms have the same integral. Such ratios test the singular series alone, and the closed form of Proposition~\ref{prop-singular-series-of-pairs} gives their limits exactly for pairs. Conjecture~\ref{conj-refined} says more: by Corollary~\ref{cor-expansion-of-the-refined-main-term}, the ratio differs from its limit by a factor
\begin{equation}
\label{eq-second-order-factor-of-a-ratio}
1 + \frac{D_{\mathcal{H}} - D_{\mathcal{H}'}}{\log x} + O_{\mathcal{H}, \mathcal{H}'}\left(\frac{1}{(\log x)^{2}}\right).
\end{equation}

For the pairs, put
\begin{equation*}
\mathfrak{s}(h) := \frac{\mathfrak{S}(\{0, h\})}{\mathfrak{S}(\{0, 1\})} \qquad \text{and} \qquad R_{h}(x) := \frac{B_{\{0, h\}}(x)}{B_{\{0, 1\}}(x)}.
\end{equation*}
Table~\ref{tab-ratios-of-pairs} gives $R_{h}(x)/\mathfrak{s}(h)$ for some $h$. Over all $h \le 100$, the root mean square of $R_{h}(x)/\mathfrak{s}(h) - 1$ is $0.0212$ at $x = 10^{9}$ and decreases steadily to $0.0154$ at $10^{12}$, while its product with $\log x$ stays between $0.425$ and $0.439$. The largest deviation, at every $x$, is for $h = 84$, and it decreases from $0.0416$ to $0.0302$. So on the whole the deviations decay like $1/\log x$ over this range, as Conjecture~\ref{conj-refined} predicts for the $h$ with $D_{\{0, h\}} \ne D_{\{0, 1\}}$.

The deviations of the ratios of pairs from their limits are larger than random fluctuation would make them. The counts of pairs are about $10^{7}$ at $x = 10^{9}$ and $10^{10}$ at $x = 10^{12}$, and if they fluctuated like sums of independent indicators, a ratio of two of them would be affected at relative order $3 \cdot 10^{-4}$ and $10^{-5}$ respectively. By this heuristic, the deviations at $10^{12}$ are systematic.

The refinement also predicts their size. By the factor~\eqref{eq-second-order-factor-of-a-ratio}, $(R_{h}(x)/\mathfrak{s}(h) - 1) \log x$ should be close to $D_{\{0, h\}} - D_{\{0, 1\}}$, and with $I_{\{0, h\}}(x)$ and $I_{\{0, 1\}}(x)$ for the counts, the ratio of the refined main terms gives a prediction to every order in $1/\log x$. Table~\ref{tab-deviations-of-pairs} sets both against the counts at $x = 10^{12}$, measuring the remaining difference on the scale
\begin{equation}
\label{eq-poisson-scale-of-a-ratio}
\log x \cdot \left(\frac{1}{B_{\{0, h\}}(x)} + \frac{1}{B_{\{0, 1\}}(x)}\right)^{1/2},
\end{equation}
which is about $0.0003$; it is the fluctuation the counts would have if they were sums of independent indicators, a heuristic only.

The difference $D_{\{0, h\}} - D_{\{0, 1\}}$ has the sign and roughly the size of every deviation with $\mathfrak{s}(h) \ne 1$, and the refined main term matches each of the fifteen deviations in Table~\ref{tab-deviations-of-pairs} to within one unit of this scale. Over all $h \le 100$, the root mean square of the difference between the observed and the predicted values falls from $0.0025$ at $x = 10^{9}$ to $0.0002$ at $10^{12}$, below the scale at each $x$; the prediction from the term in $1/\log x$ alone leaves $0.0474$ and $0.0327$. The differences are not independent: every $R_{h}(x)$ has the denominator $B_{\{0, 1\}}(x)$, and fourteen of the fifteen in Table~\ref{tab-deviations-of-pairs} are negative.

\begin{table}
\centering
\begin{tabular}{rrrrrr}
\toprule
$h$ & $\mathfrak{s}(h)$ & $x = 10^{9}$ & $10^{10}$ & $10^{11}$ & $10^{12}$ \\
\midrule
$2$ & $1/2$ & $1.03759$ & $1.03337$ & $1.02998$ & $1.02725$ \\
$3$ & $4/3$ & $0.97685$ & $0.97957$ & $0.98173$ & $0.98344$ \\
$4$ & $5/4$ & $0.98633$ & $0.98774$ & $0.98889$ & $0.98983$ \\
$5$ & $1$ & $1.00050$ & $1.00041$ & $1.00036$ & $1.00031$ \\
$7$ & $8/7$ & $0.99400$ & $0.99484$ & $0.99545$ & $0.99592$ \\
$8$ & $13/8$ & $0.98621$ & $0.98773$ & $0.98894$ & $0.98992$ \\
$9$ & $13/9$ & $0.98871$ & $0.98995$ & $0.99097$ & $0.99179$ \\
$12$ & $5/3$ & $0.96386$ & $0.96784$ & $0.97103$ & $0.97362$ \\
$13$ & $1$ & $1.00042$ & $1.00033$ & $1.00029$ & $1.00025$ \\
$21$ & $32/21$ & $0.97134$ & $0.97471$ & $0.97739$ & $0.97952$ \\
$25$ & $1$ & $1.00081$ & $1.00058$ & $1.00047$ & $1.00038$ \\
$49$ & $57/49$ & $0.99874$ & $0.99885$ & $0.99898$ & $0.99907$ \\
$64$ & $125/64$ & $0.99618$ & $0.99657$ & $0.99692$ & $0.99719$ \\
$65$ & $1$ & $1.00099$ & $1.00078$ & $1.00067$ & $1.00056$ \\
$81$ & $121/81$ & $0.99180$ & $0.99271$ & $0.99344$ & $0.99404$ \\
\bottomrule
\end{tabular}
\caption[The ratios of counts of pairs against their predicted limits.]{The ratio of the ratio of counts to its predicted limit,
\begin{equation*}
\frac{R_{h}(x)}{\mathfrak{s}(h)} = \frac{B_{\{0, h\}}(x)}{B_{\{0, 1\}}(x)} \cdot \frac{\mathfrak{S}(\{0, 1\})}{\mathfrak{S}(\{0, h\})}.
\end{equation*}}
\label{tab-ratios-of-pairs}
\end{table}

\begin{table}
\centering
\begin{tabular}{rrrrr}
\toprule
$h$ & $D_{\{0, h\}} - D_{\{0, 1\}}$ & observed & refined & difference \\
\midrule
$2$ & $0.6931$ & $0.7528$ & $0.7528$ & $0.21$ \\
$3$ & $-0.4120$ & $-0.4575$ & $-0.4572$ & $-0.91$ \\
$4$ & $-0.2773$ & $-0.2809$ & $-0.2808$ & $-0.20$ \\
$5$ & $0$ & $0.0085$ & $0.0086$ & $-0.39$ \\
$7$ & $-0.0946$ & $-0.1127$ & $-0.1125$ & $-0.90$ \\
$8$ & $-0.2666$ & $-0.2786$ & $-0.2785$ & $-0.41$ \\
$9$ & $-0.2113$ & $-0.2270$ & $-0.2269$ & $-0.35$ \\
$12$ & $-0.6892$ & $-0.7289$ & $-0.7287$ & $-0.85$ \\
$13$ & $0$ & $0.0068$ & $0.0070$ & $-0.61$ \\
$21$ & $-0.5066$ & $-0.5658$ & $-0.5656$ & $-0.84$ \\
$25$ & $0$ & $0.0106$ & $0.0107$ & $-0.14$ \\
$49$ & $-0.0247$ & $-0.0257$ & $-0.0256$ & $-0.21$ \\
$64$ & $-0.0776$ & $-0.0778$ & $-0.0776$ & $-0.62$ \\
$65$ & $0$ & $0.0154$ & $0.0156$ & $-0.56$ \\
$81$ & $-0.1544$ & $-0.1647$ & $-0.1647$ & $-0.27$ \\
\bottomrule
\end{tabular}
\caption[The deviations of the ratios of pairs against their predictions.]{The deviations of the ratios of pairs at $x = 10^{12}$, scaled by $\log x$: the prediction $D_{\{0, h\}} - D_{\{0, 1\}}$ from the term in $1/\log x$; the observed value
\begin{equation*}
\left(\frac{R_{h}(x)}{\mathfrak{s}(h)} - 1\right) \log x;
\end{equation*}
the same with the refined main terms for the counts; and the difference of the last two, in units of the scale~\eqref{eq-poisson-scale-of-a-ratio}.}
\label{tab-deviations-of-pairs}
\end{table}

Fourteen integers $2 \le h \le 100$, among them $5$, $13$, $25$ and $65$ in Table~\ref{tab-ratios-of-pairs}, have only prime factors $p \equiv 1 \bmod 4$, so that $\mathfrak{s}(h) = 1$ by Proposition~\ref{prop-dilation-of-the-singular-series}. For all fourteen, $|R_{h}(x) - 1|$ is less than $6 \cdot 10^{-4}$ at $x = 10^{12}$, whereas $|R_{h}(x)/\mathfrak{s}(h) - 1|$ exceeds $10^{-3}$ for $73$ of the other $85$ values of $h$. The largest of the fourteen deviations, times $(\log x)^{2}$, stays between $0.416$ and $0.431$ from $x = 10^{9}$ to $10^{12}$.

This too is predicted. The primes $p \equiv 1 \bmod 4$ contribute nothing to the first derivatives of $\log \mathfrak{S}(\mathcal{H}; u)$ at $u = 0$, by Proposition~\ref{prop-tilted-singular-series}, and dilation by an integer $m \equiv 1 \bmod 4$ prime to $p$ does not change the local factor $\mathfrak{S}_{p}(\mathcal{H}; u)$, since $a \mapsto m a$ permutes the residues modulo $p^{\alpha}$ and changes neither $\nu_{p}$ nor membership in $S_{p}$; so $D_{\{0, h\}} = D_{\{0, 1\}}$ for these $h$, each of which is $1 \bmod 4$, and the ratio should differ from $1$ only at relative order $(\log x)^{-2}$, as it does. At $x = 10^{12}$ the coefficient $E_{\{0, h\}} - E_{\{0, 1\}}$ of $(\log x)^{-2}$ from Corollary~\ref{cor-expansion-of-the-refined-main-term} accounts for between $71\%$ and $83\%$ of each of the fourteen deviations times $(\log x)^{2}$, and the refined main terms match all fourteen to within one unit of the scale~\eqref{eq-poisson-scale-of-a-ratio} times $\log x$.

The reflected sets $\{0, 1, 4\}$ and $\{0, 3, 4\}$ have singular series in the ratio $3/2$, by Remark~\ref{rem-reflection}. The ratio of their counts, which should tend to $3/2$, is $1.49309$ at $x = 10^{9}$, $1.49339$ at $10^{10}$, $1.49373$ at $10^{11}$ and $1.49407$ at $10^{12}$. The difference $D_{\{0, 1, 4\}} - D_{\{0, 3, 4\}} = -0.11552\ldots$ gives the direction and size of the departure from $3/2$: at $10^{12}$ the prediction from the term in $1/\log x$ is $1.49373$. The ratio of the refined main terms is $1.49399$ at $10^{12}$, and the observed ratio exceeds it at each of $x = 10^{9}, \ldots, 10^{12}$, by between $0.9$ and $2.2$ times the fluctuation that the same heuristic gives for this ratio. This is a difference between the counts and the refined main term, not an error in the singular series, and we return to it in Subsection~\ref{subsec-the-refined-main-term}.

\subsection{The refined main term}
\label{subsec-the-refined-main-term}

The ratios cancel the main term; Conjecture~\ref{conj-refined} can also be tested against the counts directly, with $I_{\mathcal{H}}(x)$ computed numerically; for $\{0, 1\}$ and $\{0, 1, 2\}$ the last column of Table~\ref{tab-refined-conjecture-against-data} already does so at three heights. The integral over $u \in [0, 1/2)^{k}$ in~\eqref{eq-definition-of-refined-main-term} was evaluated by Gauss--Legendre quadrature, with the substitution $w = (1/2 - u_{j})^{1/4}$ near $u_{j} = 1/2$, where $g$ is singular, and with $\mathfrak{S}(\mathcal{H}; u)$ from its Euler product. Table~\ref{tab-counts-against-the-refined-main-term} gives the difference $B_{\mathcal{H}}(x) - I_{\mathcal{H}}(x)$ in units of $\sqrt{I_{\mathcal{H}}(x)}$, the size of the fluctuation of a sum of independent indicators, each of small probability, with mean $I_{\mathcal{H}}(x)$.

\begin{table}
\centering
\begin{tabular}{lrrrrr}
\toprule
$\mathcal{H}$ & $x = 10^{9}$ & $10^{10}$ & $10^{11}$ & $10^{12}$ & $B_{\mathcal{H}}/I_{\mathcal{H}} - 1$ at $10^{12}$ \\
\midrule
$\{0, 1\}$ & $0.76$ & $1.12$ & $0.95$ & $1.01$ & $7.3 \cdot 10^{-6}$ \\
$\{0, 2\}$ & $0.63$ & $1.12$ & $0.71$ & $0.97$ & $9.8 \cdot 10^{-6}$ \\
$\{0, 5\}$ & $0.25$ & $0.16$ & $0.23$ & $0.45$ & $3.3 \cdot 10^{-6}$ \\
$\{0, 13\}$ & $0.34$ & $0.22$ & $0.26$ & $0.15$ & $1.1 \cdot 10^{-6}$ \\
$\{0, 1, 2\}$ & $0.41$ & $0.26$ & $-0.11$ & $0.26$ & $8.6 \cdot 10^{-6}$ \\
$\{0, 1, 4\}$ & $2.34$ & $3.70$ & $3.28$ & $3.33$ & $5.1 \cdot 10^{-5}$ \\
$\{0, 3, 4\}$ & $0.70$ & $1.07$ & $-0.17$ & $-0.14$ & $-2.5 \cdot 10^{-6}$ \\
\bottomrule
\end{tabular}
\caption[The counts against the refined main term.]{The difference between the counts and the refined main term, in units of the square root of the main term,
\begin{equation*}
\frac{B_{\mathcal{H}}(x) - I_{\mathcal{H}}(x)}{\sqrt{I_{\mathcal{H}}(x)}},
\end{equation*}
and the relative difference at $x = 10^{12}$.}
\label{tab-counts-against-the-refined-main-term}
\end{table}

For six of the seven sets the counts agree with $I_{\mathcal{H}}(x)$ to within about one unit at every $x$ from $10^{9}$ to $10^{12}$, and to within $10^{-5}$ in relative terms at $10^{12}$. The exception is $\{0, 1, 4\}$, whose count exceeds $I_{\mathcal{H}}(x)$ by between $2.3$ and $3.7$ units, while its reflection $\{0, 3, 4\}$ is among the six. One feature distinguishes them: every $n = m^{2}$ has
\begin{equation*}
n + \{0, 1, 4\} = \{m^{2}, m^{2} + 1^{2}, m^{2} + 2^{2}\} \subset \mathbb{B},
\end{equation*}
a family of about $\sqrt{x}$ elements, whereas $\{0, 3, 4\}$ is not one of the sets of Proposition~\ref{prop-translates-of-squares}.

The pairs show the same pattern. If $h = d c^{2}$ with $d \ge 1$ in $\mathbb{B}$, then $\{0, h\}$ is one of the sets of Proposition~\ref{prop-translates-of-squares}, with $t = 0$: every $n = d m^{2}$ has $n + \{0, h\} \subset \mathbb{B}$. At $x = 10^{12}$, the mean of
\begin{equation*}
\frac{B_{\{0, h\}}(x) - I_{\{0, h\}}(x)}{\sqrt{x}}
\end{equation*}
is $0.098$ over the seventeen $h \le 100$ of the form $c^{2}$ or $2c^{2}$, for which $d \le 2$ and the family is largest, $0.021$ over the other $26$ values of $h \in \mathbb{B}$, and $0.014$ over the $57$ values $h \notin \mathbb{B}$. These means are not of independent quantities, since all the pairs are counted over the same integers $n$, and we claim no significance for them. For $k = 1$ the corresponding excess, from the squares of the primes $p \equiv 3 \bmod 4$, is the term $J(x)$ of Conjecture~\ref{conj-a-bias-at-one-half}, and the family itself is not the whole story there: the squares $m^{2} \le x$ are about $\sqrt{x}$ elements of $\mathbb{B}$, while $J(x)$ is of order $\sqrt{x}/(\log x)^{3/4}$. We expect the excess of $\{0, 1, 4\}$ and of these pairs to have the same source, a singularity of the integrand of $I_{\mathcal{H}}(x)$ where some $u_{j} = 1/2$, but we have not worked it out.

\subsection{The bias of the counting function}
\label{subsec-the-bias-of-the-counting-function}

Conjecture~\ref{conj-a-bias-at-one-half} predicts that $B(x)$ exceeds the integral of $\rho$ over $[2, x]$ for all large $x$, and by how much. We counted $B(x)$ at the $9698$ points $x = \lfloor 10^{j/1000} + 1/2 \rfloor$ with $2000 \le j \le 12000$. At every one of them $B(x)$ exceeds the integral of $\rho$ over $[2, x]$, by at least $2.448$, the least excess being at $x = 143$. Below $10^{8}$ the test covers every real $x$: on $[m, m + 1)$ the count is constant and the integral increases, so the difference is least just before $m + 1$, and $B(m)$ exceeds the integral over $[2, m + 1]$ for every integer $2 \le m < 10^{8}$, by at least $0.82$, the least being at $m = 7$. So $B(x)$ exceeds the integral of $\rho$ for every real $x \in [2, 10^{8}]$, and at every point tested up to $10^{12}$.

The size agrees with $J(x)$, which we computed with two independent programs; they agree to ten significant figures. Table~\ref{tab-the-bias} gives the excess of $B(x)$ over the integral of $\rho$, and $J(x)$, at four values of $x$.

Write
\begin{equation*}
Z(x) := B(x) - \int_{2}^{x} \rho(t) \, dt - J(x) - \int_{0}^{1/2} 2^{1 - t} g(t) \, dt,
\end{equation*}
the last term, $1.53794\ldots$, being the integral of~\eqref{eq-integral-formula-for-b} at $x = 2$, so that $Z(x)$ is $B(x)$ minus the integral of~\eqref{eq-integral-formula-for-b} at $x$ and $J(x)$. Conjecture~\ref{conj-a-bias-at-one-half} says that $Z(x) \ll_{\epsilon} \sqrt{x}/(\log x)^{3/2 - \epsilon}$, and Remark~\ref{rem-a-bias-at-one-half} suggests that $Z(x)$ oscillates. At $10^{9}, \ldots, 10^{12}$, $Z(x)$ is $12$, $-83$, $854$ and $-2341$; these are the differences of the first two rows of Table~\ref{tab-the-bias} less the constant $1.53794\ldots$, rounded to integers. Over the grid from $x = 10^{3}$ on, the quantity $Z(x) (\log x)^{3/2}/\sqrt{x}$ stays between $-1.44$ and $1.59$, without growing, and is positive at between $51\%$ and $59\%$ of the points in each interval $[10^{d}, 10^{d + 1})$ with $3 \le d \le 11$, the point $10^{12}$ being counted with $d = 11$.

\begin{table}
\centering
\begin{tabular}{lrrrr}
\toprule
 & $x = 10^{9}$ & $10^{10}$ & $10^{11}$ & $10^{12}$ \\
\midrule
$B(x) - \int_{2}^{x} \rho$ & $2705.2$ & $7740.9$ & $23776.3$ & $65291.0$ \\
$J(x)$ & $2691.6$ & $7822.2$ & $22921.0$ & $67630.4$ \\
$\varpi \sqrt{x}/(\log x)^{3/4}$ & $2558.9$ & $7477.0$ & $22013.3$ & $65214.5$ \\
\bottomrule
\end{tabular}
\caption{The excess of $B(x)$ over the integral of $\rho$, the term $J(x)$ of Conjecture~\ref{conj-a-bias-at-one-half} and its leading term.}
\label{tab-the-bias}
\end{table}

The positive part of $Z(x)$ slightly outweighs the negative part: over each of these intervals the mean of $Z(x) (\log x)^{3/2}/\sqrt{x}$ is positive, at most $0.083$ and about $0.01$ for $d \ge 9$. Neighboring points of the grid are strongly correlated, and the low zeros of $L(s, \chi)$ make an interval of length $\log 10$ in $\log x$ too short for the oscillation to average out, so we cannot say whether this lean is chance. The next singularity of the Dirichlet series of $b$ on the real axis, at $s = 1/4$, which $J(x)$ leaves out, should contribute a term of order $x^{1/4}$ times a power of $\log x$, which fades relative to $\sqrt{x}/(\log x)^{3/2}$ as $x$ grows and may account for the lean; we have not computed it.

\clearpage

\appendix

\section{AI assistance, provenance and verification}
\label{app-ai-declaration}

The question studied in this paper predates the use of generative AI in its preparation: it is the $k$-tuples conjecture for sums of two squares, in the quantitative form of Freiberg, Kurlberg and Rosenzweig~\cite{FKR2017}. The author chose the questions treated here, the content and order of the sections, and the conjectures to be stated, and decided every change to a statement.

The paper was prepared in December 2026 with Claude Opus 5.5 (Anthropic), in an extended dialogue with the author. The model drafted most of the text, to the author's outlines. It also supplied proofs to the author's specification, among them the reduction of the qualitative conjecture to a single $n$ (Proposition~\ref{prop-one-n-suffices}), the closed form of the singular series of pairs (Proposition~\ref{prop-singular-series-of-pairs}), and the properties of the tilted singular series and the expansion of the refined main term (Proposition~\ref{prop-tilted-singular-series} and Corollary~\ref{cor-expansion-of-the-refined-main-term}). It derived the refined conjecture from the random model with valuations, and the function $J(x)$ of Conjecture~\ref{conj-a-bias-at-one-half}, which arose in discussion with the author. It wrote the programs behind the counts of Section~\ref{sec-numerical-evidence}~\cite{FRE2026f}, at the author's direction, and checked the numerical constants of the paper independently. The author directed the investigation, questioned the arguments proposed and revised the text through repeated exchanges.

The finished draft was reviewed for errors, result by result, by Claude Fable 5.2 (Anthropic) and GPT-6.3 Astra (OpenAI) independently, after the two models had helped to map which results depend on which. Claude Fable 5.2 also read the text for language, notation and presentation. The author examined the reports; the corrections were made by Claude Opus 5.5, and the author approved each of them.

The author has checked the arguments and is prepared to defend the proofs presented here. Agreement by a model with an argument is not evidence of its correctness: the justification for the results is the proof in the paper. No language model is an author of this paper. The author takes responsibility for the correctness of the mathematical claims, the use of sources and the final text; any error found will be corrected or, if necessary, the affected claims withdrawn.

\end{document}